\documentclass[12pt,reqno]{amsart}
\usepackage{amsmath,amsthm,amssymb,mathrsfs}
\usepackage{thmtools,thm-restate}
\usepackage{enumerate}
\usepackage{slashed}
\usepackage[bookmarksnumbered, colorlinks, plainpages]{hyperref}
\usepackage{mathrsfs}

\usepackage[capitalize,nameinlink,noabbrev]{cleveref}

\makeatletter
\def\th@plain{%
	\thm@notefont{}
	\itshape 
}
\def\th@definition{%
	\thm@notefont{}
	\normalfont 
}
\makeatother

\usepackage[a4paper,left=2.8cm,right=2.8cm,top=2.5cm,bottom=2.5cm]{geometry}

\usepackage[T1]{fontenc}
\usepackage{lmodern}
\usepackage{amsmath,amssymb,amsthm,mathtools}
\usepackage{esint}

\numberwithin{equation}{section}
\newtheorem{theorem}{Theorem}[section]
\newtheorem{proposition}[theorem]{Proposition}
\newtheorem{lemma}[theorem]{Lemma}
\newtheorem{corollary}[theorem]{Corollary}
\newtheorem{definition}[theorem]{Definition}

\newcommand{\D}{\nabla}

\newcommand{\loc}{\mathrm{loc}}
\providecommand{\mathscr}[1]{\mathcal{#1}}
\DeclareMathOperator{\Ric}{Ric}
\DeclareMathOperator{\Div}{div}
\DeclareMathOperator{\Vol}{Vol}
\DeclareMathOperator{\Id}{Id}

\makeatletter

\begin{document}

\title{Rigidity for the critical $p$-Laplace equation on Riemannian manifolds}

\author[J. He]{Jie He}
\address{College of Mathematics and Physics, Beijing University of Chemical Technology, Beijing 100029, China}
\email{hejie@amss.ac.cn}

\author[L. Sun]{Linlin Sun}
\address{School of Mathematics and Computational Science, Xiangtan University, Xiangtan 411105, China}
\email{sunll@xtu.edu.cn}

\author[Y. Wang]{Youde Wang}
\address{School of Mathematics and Information Sciences, Guangzhou University, Guangzhou 510006, China}
\address{State Key Laboratory of Mathematical Sciences (SKLMS), Academy of Mathematics and Systems Science, Chinese Academy of Sciences, Beijing 100190, China}
\address{School of Mathematical Sciences, University of Chinese Academy of Sciences, Beijing 100049, China}
\email{wyd@math.ac.cn}

\thanks{Corresponding author: Youde Wang.}

\begin{abstract}
Let \((M^n,g)\) be a complete, noncompact Riemannian manifold
without boundary and with nonnegative Ricci curvature. For \(1<p<n\),
suppose that \(u\in W^{1,p}_{\mathrm{loc}}(M)\) is a entire positive weak
solution of
\[
 -\Delta_p u=u^{\frac{np}{n-p}-1} \quad \text{on} \quad M.
\]
Then \(M\) is isometric to \(\mathbb R^n\), and \(u\) is an
Aubin--Talenti bubble in these coordinates.
\end{abstract}

\maketitle

\section{Introduction}

Let \((M^n,g)\) be a complete, noncompact Riemannian manifold, and let \(1<p<n\). Throughout the paper, a manifold is always assumed to be connected and without boundary. We consider positive solutions of the Lane–Emden equation
\begin{align}\label{eq:1}
	-\Delta_p u=u^q
\end{align}
on $M$,
where
$\Delta_p u=\operatorname{div}_g (|\nabla u|^{p-2}\nabla u )$.
The Sobolev exponent
\[
p^*=\frac{np}{n-p}
\]
marks a fundamental threshold to the exponent $q$ for the existence and non-existence of entire solutions to \eqref{eq:1}. There are three main questions about the Lane-Emden equation
\begin{enumerate}
	\item When $q<p^*-1$, Liouville type theorems for the equation on $\mathbb{R}^n$ and $M$ ;
	\item When $q=p^*-1$, classification of positive solutions for the equation on $\mathbb{R}^n$.
	\item When $q=p^*-1$, rigidity of the manifold $M$ if \eqref{eq:1} admits positive entire solution on $M$.
\end{enumerate}

For \(p=2<n\), Gidas and Spruck \cite[Theorem~1.2]{MR615628} proved in 1981
that on a complete noncompact Riemannian manifold \((M,g)\) with nonnegative
Ricci curvature, if \(1\leq q<(n+2)/(n-2)\), then every nonnegative entire
\(C^2\) solution of the semilinear equation
\begin{align*}
	\Delta u+u^q=0
\end{align*}
must be 0. In 2002, Serrin-Zou\cite{MR1946918} developed its quasilinear counterpart in Euclidean space, which says that, for \(1<p<n\),  equation \eqref{eq:1} admits no positive entire solution on $\mathbb R^n$ when
\[
0<q<p^*-1.
\]
In 2024, the authors \cite{Hesunwang} proved the corresponding
nonexistence on complete noncompact manifolds with nonnegative Ricci
curvature for every $q<p^*-1$.

At the critical exponent $q=p^*-1$, positive Euclidean solutions exist.
The critical equation is
\begin{align}\label{critical-equation}
	-\Delta_p u=u^{p^*-1}.
\end{align}
\begin{samepage}
On \(\mathbb R^n\), the Aubin--Talenti bubbles have the form
\cite{MR448404,MR463908}
\[
u(x)=\bigl(a+b|x-x_0|^{p/(p-1)}\bigr)^{-(n-p)/p},
\]
with \(a,b>0\), \(x_0\in\mathbb R^n\), and
\[
n\left(\frac{n-p}{p-1}\right)^{p-1}ab^{p-1}=1.
\]
\end{samepage}
These functions solve \eqref{critical-equation} and, after normalization,
are extremals for the sharp Sobolev inequality \cite{MR463908}
\begin{align*}
\Big(\int_{\mathbb{R}^n}|f|^p\Big)^{\frac{1}{p}}\leq C_{n,p} \Big(\int_M|\nabla f|^q\Big)^{\frac{1}{q}},
\end{align*}
where $1<p<n$ and $q=\frac{np}{n-p}$.
The question at the critical exponent is whether every positive entire
solution on \(\mathbb R^n\) is one of these bubbles. When \(p=2\),
Caffarelli, Gidas and Spruck \cite{MR982351} answered this question
without imposing finite energy or decay at infinity. For general \(p\),
the classification was first completed under the finite-energy conditions
\[
u\in L^{p^*}(\mathbb R^n),\qquad
\nabla u\in L^p(\mathbb R^n)
\]
through the works of Damascelli, Merchán, Montoro and Sciunzi \cite{MR3255462}, Vétois\cite{MR3411668}, and Sciunzi\cite{MR3459013}. Together, these results cover the full interval \(1<p<n\). Ciraolo, Figalli and Roncoroni \cite{MR4135671} subsequently developed an integral approach to the finite-energy classification in anisotropic settings and convex cones.

Several earlier results beyond the energy setting imposed additional control of the solution at infinity.
Catino, Monticelli and Roncoroni\cite{MR4649289} removed the energy
assumption when \(n=2\), and when \(n=3\) with \(3/2<p<2\), and obtained
further cases under energy-growth or asymptotic assumptions.
They also obtained Riemannian versions under their
Sobolev regularity assumptions, using nonnegative Ricci curvature
for \(1<p<2\) and nonnegative sectional curvature for \(p>2\).
Ou \cite{MR4906307} classified positive entire solutions for
\(p\geq(n+1)/3\), and Vétois \cite{MR4747988} lowered this threshold in
dimensions \(n\geq4\). Ciraolo and Gatti \cite{MR5080997} treated
solutions under a decay condition on the infimum over balls, with
additional hypotheses on boundedness, integrability, or growth at
infinity.
Zhang \cite{zhangyi2026} proved the Euclidean classification and a
local Schoen-type sup--inf estimate for \(1<p<n\).
Le \cite{le2026critical} obtained corresponding results for critical
anisotropic equations associated with Minkowski norms \(H\) that are
\(C^2\) off the origin and whose \(D^2(H^2/2)\) is uniformly positive
definite there.

On a complete Riemannian manifold with nonnegative Ricci curvature,
does the existence of a positive solution of \eqref{critical-equation}
imply that \(M\) is isometric to \(\mathbb R^n\) and that \(u\) is an
Aubin--Talenti bubble in these coordinates?

Ledoux \cite{MR1685586} proved that a complete manifold with
nonnegative Ricci curvature is Euclidean if it supports the Sobolev
inequality with the optimal Euclidean constant.

Several works have established this rigidity under additional hypotheses or in restricted dimensions. In the semilinear case, Catino and Monticelli \cite{MR5031419} proved rigidity under finite-energy and asymptotic assumptions, as well as rigidity in dimension three without a finite-energy or decay assumption. Fogagnolo, Malchiodi and Mazzieri \cite{MR4567579} developed a level-set method under decay and volume-growth conditions. Ciraolo, Farina and Polvara \cite{CiraoloFarinaPolvara2025} proved rigidity without a decay or integrability assumption in dimensions \(3,4,5\), together with results under decay or integrability assumptions in higher dimensions. For the quasilinear equation, Catino, Monticelli and Roncoroni\cite{MR4649289} also obtained Riemannian extensions under their Sobolev regularity and curvature hypotheses.

Sun and Wang \cite{sunwang2025} posed this question and proved rigidity
for positive weak solutions in
\(W^{1,p}_{\mathrm{loc}}\cap L^\infty_{\mathrm{loc}}\) in the range
\[
p_n<p<n,
\qquad
p_n=
\begin{cases}
	\dfrac{n^2}{3n-2},&n=2,3,4,\\[6pt]
	\dfrac{n^2+2}{3n},&n\geq5.
\end{cases}
\]
They also obtained rigidity throughout \(1<p<n\) under integral or
decay conditions. Their proof uses covariant identities and a nonlinear Kato inequality. Since \(p_2=1\), the first result covers all
\(1<p<2\) in dimension two. The theorem below treats the full range
\(1<p<n\) without a condition at infinity.

In this paper, we establish this rigidity for the full interval \(1<p<n\).
\begin{theorem}\label{thm:t1}
	Let \((M^n,g)\), \(n\geq2\), be a complete, noncompact Riemannian manifold, with \(\operatorname{Ric}_g\geq0\). Let \(1<p<n\). If
	\[
	-\Delta_p u=u^{p^*-1}
	\]
	admits a positive weak solution \(u\in W_{\mathrm{loc}}^{1,p}(M)\), then \((M,g)\) is isometric to \(\mathbb R^n\). Under this isometry, \(u\) is an Aubin–Talenti bubble of the form displayed above.
\end{theorem}
No global boundedness, finite-energy, or decay assumption is imposed. \cref{thm:t1} answers the positive-solution part of Problem 2(B) of Sun and Wang \cite{sunwang2025}. In particular, on every non-Euclidean manifold satisfying the geometric hypotheses, positive-solution nonexistence extends to the critical exponent.

The main estimate is a local sup--inf inequality. Its constant depends only on \(n\) and \(p\), and requires no lower bound on the volume of the ball.

\begin{theorem}\label{thm:t2}
	Let \((M^n,g)\), \(n\geq2\), be a complete, noncompact Riemannian manifold, with \(\operatorname{Ric}_g\geq0\). Let $1<p<n$ and  $u$ be a positive weak solution of
	\[
	-\Delta_p u=u^{p^*-1}
	\]
	on \(B_{3D}(o)\), where \(D>0\). Then
	\begin{equation}\label{eq:III-local-sup-inf}
		D^{n-p}
		\left(\sup_{B_D(o)}u\right)
		\left(\inf_{B_{2D}(o)}u\right)^{p-1}
		\leq C(n,p).
	\end{equation}
\end{theorem}

To outline the proof, we introduce
\[
w=\left(\frac{n-p}{p}\right)^{\frac{p-1}{p}}
u^{-\frac{p}{n-p}},\qquad
W=|\nabla w|^{p-2}\nabla w,\qquad
E=\nabla W-\frac{\operatorname{div}W}{n}\Id.
\]
Our main goal is to show that $E=0$. In
\cref{sec:submission:reduction}, we collect the pointwise tensor
identities and establish the regularity and weak identities needed
to use them. In \cref{iii:pressure:section,sec:submission:radial,sec:III-contact},
we establish the estimates, radial comparison, and contact argument
needed for the local sup--inf estimate.

In \cref{sec:III-local-sup-inf}, we combine the local estimate with
a lower bound from radial comparison to prove that $u$ is bounded on $M$. An upper bound for $\operatorname{div}W$ and suitable
integral bounds then make the integral involving the cutoff gradient in
\eqref{eq:III-stress-bound} tend to zero, so that \(E=0\).
In the proof of \cref{thm:t1}, we deduce that \(\operatorname{div}W\)
is constant and that \(\nabla W=\lambda\Id\) for some \(\lambda>0\).
We use this identity to prove that \(M\) is isometric to \(\mathbb R^n\)
and that \(u\) is an Aubin--Talenti bubble.

\section{Preliminaries}
\label{sec:submission:reduction}\label{iii:prelim:section}
Throughout the rest of the paper, \(M\) is complete and noncompact,
 and \(\Ric_g\geq0\). In this section, \(1<p<n\) and
\(\Omega\subset M\) is open.
We use the Riemannian volume measure \(d\mu=d\Vol_g\)
and write \(\fint\) for its average. For a vector field \(X\), we view
\(\nabla X\) as the endomorphism \(v\mapsto\nabla_v X\).
Constants \(c,C>0\) may change from line to line and depend only on
\(n,p\) unless stated otherwise.

\begin{definition}
A function \(u\in W^{1,p}_{\mathrm{loc}}(\Omega)\) is a positive weak
solution of \eqref{critical-equation} if \(u>0\) almost everywhere and
\[
 \int_\Omega |\nabla u|^{p-2}\langle\nabla u,\nabla\varphi\rangle\,d\mu
 =\int_\Omega u^{p^*-1}\varphi\,d\mu
 \qquad\bigl(\varphi\in C_0^\infty(\Omega)\bigr).
\]
\end{definition}

\begin{lemma}\label{iii:prelim:solution-regularity}
A positive weak solution $u$ on \(\Omega\) has a positive
\(C^{1,\alpha}_{\mathrm{loc}}(\Omega)\) representative for some
\(0<\alpha<1\), smooth on \(\Omega\setminus\Omega_{cr}\), where
\(\Omega_{cr}=\{\nabla u=0\}\).
\end{lemma}

We use this representative throughout. The proof is given in
\cref{app:local-regularity}.

Put \(A_p(\xi)=|\xi|^{p-2}\xi\) for \(\xi\ne0\) and \(A_p(0)=0\).
With the normalization of \cite{sunwang2025}, set
\[
 \begin{gathered}
 w=\left(\frac{n-p}{p}\right)^{(p-1)/p}u^{-\frac{p}{n-p}},
 \qquad f=\frac{n(p-1)}p\frac{|\nabla w|^p}{w}+\frac1w,\\
 W=A_p(\nabla w),\qquad E=\nabla W-\frac fn\Id.
 \end{gathered}
\]
Since \(w\) is a strictly decreasing smooth function of \(u>0\),
\(\Omega_{cr}=\{\nabla w=0\}\). In the definition of \(E\), \(\nabla W\)
is classical off \(\Omega_{cr}\) and is taken weakly on \(\Omega\) by
\cref{iii:prelim:regularity}. That lemma gives \(\Div W=f\), so this is
the tensor \(E\) defined in the introduction. Adjoints and
Hilbert--Schmidt norms are taken with respect to \(g\).

\subsection{Pointwise tensor identities}
\label{sec:prelim:pointwise-tensors}

\begin{lemma}\label{lem:prelim:pointwise-algebra}
Let \(\Omega\) be an open subset of a smooth Riemannian \(n\)-manifold $M$,
and let \(X\in C^2(\Omega;T\Omega)\). Pointwise on \(\Omega\),
\begin{equation}\label{eq:prelim:null-lagrangian}
 \Div\bigl((\Div X)X-\nabla_X X\bigr)
 =(\Div X)^2-\operatorname{tr}((\nabla X)^2)-\Ric(X,X).
\end{equation}
At a point of \(\Omega\), suppose \(\mathcal A\) is a positive self-adjoint
endomorphism of the tangent space with
\(0<\lambda_{\mathcal A}\leq\Lambda_{\mathcal A}\) and
\(\lambda_{\mathcal A}\Id\leq\mathsf A
\leq\Lambda_{\mathcal A}\Id\),
and \(\mathcal B\) is a self-adjoint endomorphism of the same tangent space.
With \(|\cdot|\) denoting the Hilbert--Schmidt norm,
\begin{equation}\label{eq:prelim:matrix-coercivity}
 \operatorname{tr}\bigl((\mathcal A\mathcal B)^2\bigr)
 =|\mathcal A^{1/2}\mathcal B\mathcal A^{1/2}|^2
 \geq\frac{\lambda_{\mathcal A}}{\Lambda_{\mathcal A}}
        |\mathcal A\mathcal B|^2.
\end{equation}
\end{lemma}

\begin{proof}
In a normal orthonormal frame, the product rule and the Ricci identity
give (cf.\ \cite[(3.2)]{Hesunwang})
\[
 \begin{aligned}
  \Div(\nabla_X X)-X(\Div X)
  &=\operatorname{tr}((\nabla X)^2)
    +\sum_{i,j}X^j(\nabla_i\nabla_j-\nabla_j\nabla_i)X^i\\
  &=\operatorname{tr}((\nabla X)^2)+\Ric(X,X).
 \end{aligned}
\]
Since \(\Div((\Div X)X)=X(\Div X)+(\Div X)^2\), this gives
\eqref{eq:prelim:null-lagrangian}.

For \eqref{eq:prelim:matrix-coercivity}, cyclicity of the trace and
symmetry of \(\mathcal A^{1/2}\mathcal B\mathcal A^{1/2}\) give the equality,
as in \cite[proof of Lemma~6.3]{MR1946918}. Taking operator norms of the
outer factors gives
\[
 |\mathcal A\mathcal B|
 =\bigl|\mathcal A^{1/2}(\mathcal A^{1/2}\mathcal B\mathcal A^{1/2})
          \mathcal A^{-1/2}\bigr|
 \leq \sqrt{\frac{\Lambda_{\mathcal A}}{\lambda_{\mathcal A}}}\,
        |\mathcal A^{1/2}\mathcal B\mathcal A^{1/2}|.
\]
This proves the inequality in \eqref{eq:prelim:matrix-coercivity}
(see also \cite[Lemma~3.1]{GuarnottaMosconi2023}).
\end{proof}

\begin{lemma}\label{lem:prelim:pointwise-pressure}
Let \(\Omega\subset M\) be open, \(1<p<n\), and let
\(w\in C^3(\Omega)\) be positive, with \(f,W,E\) as defined above in terms
of \(w\). On \(\{\nabla w\ne0\}\), assume \(\Delta_p w=f\) and set
\begin{equation}\label{eq:prelim:pressure-matrix}
 \mathcal A_w=\Id+(p-2)
 \frac{\nabla w}{|\nabla w|}\otimes\frac{\nabla w}{|\nabla w|}.
\end{equation}

All the following identities and inequalities hold pointwise on
\(\{\nabla w\ne0\}\):
\begin{align}
 \nabla f&=\frac nwE^*\nabla w,\label{iii:prelim:gradient}\\
 E(W)&=\frac{w|\nabla w|^{p-2}}{n(p-1)}\mathcal A_w\nabla f.
 \label{iii:prelim:flux}
\end{align}
Moreover,
\begin{equation}\label{eq:prelim:pointwise-directional}
 \operatorname{tr}(E^2)\geq
 \frac{w^2}{n(n-1)(p-1)|\nabla w|^2}
 \langle\mathcal A_w\nabla f,\nabla f\rangle,
\end{equation}
and
\begin{equation}\label{eq:prelim:pointwise-stress}
 \operatorname{tr}(E^2)\geq
 \frac{2(p-1)}{(p-1)^2+1}|E|^2.
\end{equation}
\end{lemma}

\begin{proof}
Differentiating \(W\) where \(\nabla w\ne0\) gives
\begin{equation}\label{eq:prelim:linearization}
 \nabla W=|\nabla w|^{p-2}\mathcal A_w\nabla^2 w,
\end{equation}
with the Hessian viewed as an endomorphism. Since
\(\mathcal A_w\nabla w=(p-1)\nabla w\), differentiating \(f\) yields
\[
 \nabla f=\frac{n(p-1)}{w}|\nabla w|^{p-2}\nabla^2w(\nabla w)
                -\frac fw\nabla w=\frac nw E^*\nabla w.
\]
The symmetry of \(\mathcal A_w\nabla^2w\,\mathcal A_w\) implies
\(\mathcal A_w E^*=E\mathcal A_w\). Thus
\[
 E(W)=\frac{|\nabla w|^{p-2}}{p-1}E\mathcal A_w\nabla w
      =\frac{w|\nabla w|^{p-2}}{n(p-1)}\mathcal A_w\nabla f,
\]
which is \eqref{iii:prelim:flux} (see \cite[(2.13)]{sunwang2025}).

The estimate \eqref{eq:prelim:pointwise-directional} is the nonlinear
Kato inequality of \cite[(2.4)]{sunwang2025} expressed in terms of
\(\nabla f\). The trace estimate \eqref{eq:prelim:pointwise-stress}
is the case \(b=0\) of \cite[Lemma~3.3 and Remark~3.4]{Hesunwang}.
Choose an orthonormal frame with \(e_1=\nabla w/|\nabla w|\) and write
\(E_{ij}=\langle E(e_j),e_i\rangle\). Since
\(\mathcal A_w=\operatorname{diag}(p-1,1,\ldots,1)\), we have
\(E_{1i}=(p-1)E_{i1}\) for \(i>1\) and \(E_{ij}=E_{ji}\) for \(i,j>1\).
Consequently,
\[
 \begin{aligned}
  \operatorname{tr}(E^2)
  &=E_{11}^2+\sum_{i,j>1}E_{ij}^2+\frac{2}{p-1}\sum_{i>1}E_{1i}^2,\\
  |E|^2-\operatorname{tr}(E^2)
  &=\sum_{i>1}(E_{1i}-E_{i1})^2
    =\left(\frac{p-2}{p-1}\right)^2\sum_{i>1}E_{1i}^2.
 \end{aligned}
\]
The two lines give
\(|E|^2\leq [1+(p-2)^2/(2(p-1))]\operatorname{tr}(E^2)\),
which is \eqref{eq:prelim:pointwise-stress}.
Since \(\operatorname{tr}E=0\), Cauchy--Schwarz gives
\(\sum_{i,j>1}E_{ij}^2\geq E_{11}^2/(n-1)\).
Using \(n/(n-1)\leq2\) and \eqref{iii:prelim:gradient} now yields
\[
 \operatorname{tr}(E^2)\geq
 \frac{n}{n-1}\left(E_{11}^2+\frac{1}{p-1}\sum_{i>1}E_{1i}^2\right)
 =\frac{w^2\langle\mathcal A_w\nabla f,\nabla f\rangle}
        {n(n-1)(p-1)|\nabla w|^2}.
\]
This proves \eqref{eq:prelim:pointwise-directional}.
\end{proof}

\subsection{Regularity and weak identities}
\label{sec:prelim:solution-regularity}\label{sec:prelim:weak-current}

\begin{lemma}\label{iii:prelim:regularity}
Let \(u\) be a positive weak solution on $\Omega\subset M$. Then
\(w\in C^{1,\alpha}_{\mathrm{loc}}(\Omega)\) and
\[
 W\in C^0(T\Omega)\cap W^{1,2}_{\mathrm{loc}}(T\Omega),\qquad
 f\in C^0(\Omega)\cap W^{1,2}_{\mathrm{loc}}(\Omega).
\]
Moreover, \(\Div W=f>0\) holds weakly on \(\Omega\), and
\(\Omega_{cr}\) has zero volume.
\end{lemma}

\begin{proof}
The regularity of \(u\) gives \(w\in C^{1,\alpha}_{\mathrm{loc}}\) and
continuity of \(W,f\). For \(\varphi\in C_0^\infty(\Omega)\),
\(\varphi(w/u)^{p-1}\) is compactly supported and \(C^1\), hence an
admissible test by density since \(A_p(\nabla u),u^{p^*-1}\) are locally
bounded. From \(\nabla w=-\frac{p}{n-p}\frac wu\nabla u\) we have
\(W=-\bigl(\frac{p}{n-p}\frac wu\bigr)^{p-1}A_p(\nabla u)\).
Differentiating the multiplier \((w/u)^{p-1}\), proportional to
\(u^{-n(p-1)/(n-p)}\), gives in distributions
\[
 \Div W
 =\left(\frac{p}{n-p}\frac wu\right)^{p-1}
    \left(u^{p^*-1}+\frac{n(p-1)}{n-p}\frac{|\nabla u|^p}{u}\right)
 =f.
\]
The last equality uses \(\bigl(\frac{p}{n-p}\bigr)^{p-1}w^pu^{p^*-p}=1\).

Off \(\Omega_{cr}\), \eqref{eq:prelim:null-lagrangian} and
\eqref{iii:prelim:gradient} give
\[
 \begin{aligned}
 \Div(\nabla_W W)&=\operatorname{tr}((\nabla W)^2)
      +\Ric(W,W)+\frac nw\langle E(W),\nabla w\rangle\\
 &\geq c_p|\nabla W|^2-C_p f^2 .
 \end{aligned}
\]
For the lower bound, use \(\Ric\geq0\),
\eqref{eq:prelim:linearization} and \eqref{eq:prelim:matrix-coercivity}.
Since \(n|\nabla w|^p/w\leq C_p f\) and
\(|E|\leq |\nabla W|+f/\sqrt n\), Young's inequality absorbs
the term involving \(E(W)\).

Take a smooth nondecreasing \(\zeta_\varepsilon\) equal to zero for
\(t\leq\varepsilon\) and one for \(t\geq2\varepsilon\), with
\(t\zeta_\varepsilon'(t)\leq C\). For \(\eta\in C_0^\infty(\Omega)\),
test this lower bound with \(\eta^2\zeta_\varepsilon(|W|)\), which is
smooth with compact support in \(\Omega\setminus\Omega_{cr}\).
By \eqref{eq:prelim:linearization},
\(\nabla_W W=\frac{|W|}{p-1}\mathcal A_w\nabla|W|\)
(cf.\ \cite[(2.14)]{sunwang2025}). Differentiating
\(\zeta_\varepsilon(|W|)\) in the test gives the term
\[
 -\eta^2\zeta_\varepsilon'(|W|)\langle\nabla_W W,\nabla|W|\rangle\leq0.
\]
Using \(|\nabla_W W|\leq|W||\nabla W|\) and Young's inequality on the
term with \(\nabla\eta\) gives
\[
 \int_{\Omega\setminus\Omega_{cr}}\eta^2\zeta_\varepsilon(|W|)
             |\nabla W|^2\,d\mu
 \leq C_p\int_\Omega\bigl(\eta^2 f^2+|\nabla\eta|^2|W|^2\bigr)\,d\mu.
\]
Fatou's lemma gives local square integrability of the classical
\(\nabla W\) off \(\Omega_{cr}\). The smooth fields
\(\zeta_\varepsilon(|W|)W\) differ from \(W\) by at most \(2\varepsilon\).
Their derivatives vanish on \(\Omega_{cr}\) and are bounded elsewhere
by \(C|\nabla W|\), since \(|W|\zeta_\varepsilon'(|W|)\leq C\) and
\(|\nabla|W||\leq|\nabla W|\). At each noncritical point the fields
agree with \(W\) in a neighborhood for sufficiently small \(\varepsilon\).
By dominated convergence they converge strongly in
\(W^{1,2}_{\mathrm{loc}}(T\Omega)\), with weak derivative \(\nabla W\)
given by the classical derivative extended by zero. Its trace is
\(f>0\) almost everywhere, so \(\Omega_{cr}\) has zero volume.
Finally \(f\in W^{1,2}_{\mathrm{loc}}\) by the chain and product rules,
using \(|\nabla w|^p=|W|^{p/(p-1)}\), local boundedness of \(W\), and
\(1/w\in C^1_{\mathrm{loc}}\).
\end{proof}

For related estimates on manifolds see \cite[Lemma~3.2]{Hesunwang}.
In Euclidean domains, \cite[Theorem~1.1 and Corollary~1.7]{MR4657436}
give interior \(W^{1,2}\) regularity and nullity of the critical set
for nonvanishing data, and
\cite[Theorems~1.1 and~1.2]{MiaoPengZhou2023} give boundary-value estimates.

\begin{lemma}
\label{iii:prelim:current}
Let \(u\) be a positive weak solution of \eqref{critical-equation} on \(\Omega\subset M\). On
\(\Omega\setminus\Omega_{cr}\), set \(K=w^{2-n}|\nabla w|^{p-2}\mathcal A_w\).
The vector field \(K\nabla f\) extends to \(L^2_{\mathrm{loc}}(T\Omega)\) as
\begin{equation}\label{iii:prelim:full-flux}
 K\nabla f=n(p-1)w^{1-n}E(W).
\end{equation}
In distribution sense, we have
\begin{equation}\label{iii:prelim:current-identity}
 \Div\bigl(w^{1-n}E(W)\bigr)
 =w^{1-n}\bigl[\operatorname{tr}(E^2)+\Ric(W,W)\bigr]
\end{equation}
and
\begin{equation}\label{iii:prelim:directional}
 n(p-1)\Div\bigl(w^{1-n}E(W)\bigr)\geq
 \frac{w}{(n-1)|\nabla w|^p}\langle K\D f,\D f\rangle.
\end{equation}
The density in \eqref{iii:prelim:directional}, extended by zero on
\(\Omega_{cr}\), is locally integrable. Both distributional
statements admit continuous compactly supported \(W^{1,2}\) tests,
nonnegative for the inequality. For every
Lipschitz function $\eta$ with compact support, we have
\begin{equation}\label{eq:III-stress-bound}
 \int w^{1-n}|E|^2\eta^2 d\mu
 \leq C_{n,p}\int w^{1-n}|\nabla w|^{2p-2}|\D\eta|^2 d\mu.
\end{equation}
\end{lemma}

\begin{proof}
The smooth formula is given in \cite[(2.15)]{sunwang2025}.
For an identity with general nonlinearities, see \cite[Lemma~3.6]{Hesunwang}.
Take \(\zeta_\varepsilon\) from the proof of \cref{iii:prelim:regularity}
and apply \eqref{eq:prelim:null-lagrangian} to \(\zeta_\varepsilon(|W|)W\).
These fields converge to \(W\) locally uniformly and strongly in \(W^{1,2}_{\mathrm{loc}}\).
This gives \(L^2_{\mathrm{loc}}\) convergence of the fields inside the divergence and
\(L^1_{\mathrm{loc}}\) convergence of the quadratic terms, so
\eqref{eq:prelim:null-lagrangian} holds for \(W\) on all of \(\Omega\).
Since \(E(W)=\frac{n-1}{n}fW-(fW-\nabla_W W)\), we obtain
\[
 \begin{aligned}
 \Div E(W)&=\frac{n-1}{n}\bigl(f^2+\langle W,\nabla f\rangle\bigr)
               -f^2+\operatorname{tr}((\nabla W)^2)+\Ric(W,W)\\
 &=\operatorname{tr}(E^2)+\Ric(W,W)
               +\frac{n-1}{n}\langle W,\nabla f\rangle.
 \end{aligned}
\]
Here the product rule for \(fW\) holds because \(f\) and \(W\) are
locally bounded and in \(W^{1,2}_{\mathrm{loc}}\).
The identities extend to continuous compactly supported \(W^{1,2}\)
tests by coordinate mollification with nonnegative kernels after a
nonnegative partition of unity. The smooth approximants have common
compact support and preserve nonnegativity. Their uniform convergence
controls the \(L^1_{\mathrm{loc}}\) density terms, and strong
\(W^{1,2}\) convergence controls the gradient pairings with
\(L^2_{\mathrm{loc}}\) fields.
For \(\varphi\in C_0^\infty(\Omega)\), \(w^{1-n}\varphi\) is a
compactly supported \(C^1\) test for the formula for \(\Div E(W)\).
The term \((1-n)w^{-n}\langle E(W),\nabla w\rangle\) cancels
\(\frac{n-1}{n}w^{1-n}\langle W,\nabla f\rangle\) by
\eqref{iii:prelim:gradient}, valid almost everywhere since
\(\Omega_{cr}\) is null. This gives \eqref{iii:prelim:current-identity}.

By \eqref{iii:prelim:flux}, \eqref{iii:prelim:full-flux} holds off
\(\Omega_{cr}\) and gives the \(L^2_{\mathrm{loc}}\) extension since
\(W,w^{1-n}\) are locally bounded and \(E\in L^2_{\mathrm{loc}}\).
By \eqref{eq:prelim:pointwise-directional}, the density in
\eqref{iii:prelim:directional} is bounded by
\(n(p-1)w^{1-n}\operatorname{tr}(E^2)\in L^1_{\mathrm{loc}}\).
As \(\Ric\geq0\), this proves \eqref{iii:prelim:directional}.
Use the compactly supported Lipschitz test \(\eta^2\) in
\eqref{iii:prelim:current-identity} (cf.\ \cite[(3.3)]{sunwang2025}).
Dropping the nonnegative Ricci term and using
\eqref{eq:prelim:pointwise-stress} and \(|E(W)|\leq|E||W|\) gives
\[
 c_p\int w^{1-n}|E|^2\eta^2\,d\mu
 \leq 2\int w^{1-n}|E||W||\eta||\nabla\eta|\,d\mu.
\]
Young's inequality gives \eqref{eq:III-stress-bound}.
\end{proof}

\subsection{Sobolev and Poincar\'e inequalities}
\label{sec:prelim:local-tools}

Denote \(N_0=\max\{n,3\}\) and \(\chi=N_0/(N_0-2)\).

\begin{lemma}
\label{iii:prelim:ball-tools}
Let \((M^n,g)\) be a complete \(n\)-manifold with \(n\geq2\) and
\(\Ric\geq0\), and let \(x\in M\), \(r>0\). Relative
Bishop--Gromov comparison and the local \((1,1)\) and quadratic Poincar\'e
inequalities have constants and fixed dilation factors depending only on
\(n\). If
\(F\in W^{1,2}_0(B_r(x))\), the normalized Sobolev inequality is
\begin{equation}\label{iii:prelim:sobolev}
 \left(\fint_{B_r(x)} |F|^{2\chi} d\mu\right)^{1/\chi}
 \leq C_n\left(r^2\fint_{B_r(x)}|\D F|^2 d\mu
                        +\fint_{B_r(x)}|F|^2 d\mu\right).
\end{equation}
For \(1<p<n\), \(p^*=np/(n-p)\), and
\(F\in W^{1,p}_0(B_r(x))\), one also has
\begin{equation}\label{iii:prelim:p-sobolev}
 \left(\fint_{B_r(x)}|F|^{p^*} d\mu\right)^{1/p^*}
 \leq C_{n,p}\left[
 r\left(\fint_{B_r(x)}|\D F|^p d\mu\right)^{1/p}
 +\left(\fint_{B_r(x)}|F|^p d\mu\right)^{1/p}\right].
\end{equation}
Here \(W^{1,p}_0\) denotes closure of compactly supported smooth
functions in the open ball. When applying a ball inequality with a
larger averaging radius, we extend the function by zero and use volume
doubling to bound the ratio of the volumes. The constants are independent
of \(r\) and require no lower bound on \(\operatorname{Vol}(B_r(x))/r^n\).
\end{lemma}

The proof and the other estimates on balls used below are given in
\cref{app:ball-inequalities}.

\section{Estimates for \texorpdfstring{$f$}{f}}
\label{iii:pressure:section}

Suppose \(w\geq A>0\). We first bound \((f-1/A)_+\) where \(w/A\)
is bounded. If \(w\) is also bounded above on the original ball, we
bound \((f-1/A)_+\) throughout a smaller ball. For an entire solution
with \(w\geq A\) on \(M\), we obtain \(f\leq1/A\) on \(M\).
The local bounds are used in the radial comparison and in the proof
of the local sup--inf estimate.

Both local estimates use the following iteration. Let \((M^n,g)\),
\(n\geq2\), be a complete Riemannian manifold without boundary with
\(\operatorname{Ric}_g\geq0\), and let \(B_r\subset B_s\) be concentric
geodesic balls with \(0<r<s\). Let \(U\geq0\) be locally Lipschitz on
\(B_s\) and belong to \(L^{q_0}(B_s)\) for some \(q_0\geq2\).
Suppose there is a constant \(C_0\geq1\) such that
\begin{equation}\label{iii:pressure:power-energy}
	\int_{B_s}|\D(\eta U^{q/2})|^2\,d\mu
	\leq C_0\int_{B_s}U^q|\D\eta|^2\,d\mu
\end{equation}
for every \(q\geq q_0\) and every nonnegative Lipschitz function
\(\eta\) compactly supported in \(B_s\). Then
\begin{equation}\label{iii:pressure:iteration}
	\sup_{B_r}U
	\leq C C_0^{\chi/[q_0(\chi-1)]}
	\left(\fint_{B_s}U^{q_0}\,d\mu\right)^{1/q_0},
	\qquad C=C(n,q_0,r/s),
\end{equation}
where \(\chi\) is the exponent in \eqref{iii:prelim:sobolev}.

Indeed, set \(r_j=r+2^{-j}(s-r)\) and \(q_j=q_0\chi^j\).
Choose \(0\leq\eta_j\leq1\) compactly supported in \(B_{r_j}\),
with \(\eta_j=1\) on \(B_{r_{j+1}}\) and
\(|\D\eta_j|\leq C2^j/(s-r)\).
The function \(\eta_j U^{q_j/2}\) belongs to \(W^{1,2}_0(B_s)\).
Applying \eqref{iii:prelim:sobolev} on \(B_s\) to this function
and using \eqref{iii:pressure:power-energy} gives
\[
\left(\frac{1}{\operatorname{Vol}(B_s)}
\int_{B_{r_{j+1}}}U^{q_{j+1}}\,d\mu\right)^{1/q_{j+1}}
\leq (C C_0 4^j)^{1/q_j}
\left(\frac{1}{\operatorname{Vol}(B_s)}
\int_{B_{r_j}}U^{q_j}\,d\mu\right)^{1/q_j},
\]
where \(C\) depends only on \(n\) and \(r/s\).
Since \(\sum_{j\geq0}q_j^{-1}=\chi/[q_0(\chi-1)]\) and
\(\sum_{j\geq0}j/q_j<\infty\), the product of the factors is bounded
by \(C C_0^{\chi/[q_0(\chi-1)]}\).
After iterating, restrict the integral on the left to \(B_r\)
and let \(j\to\infty\) to obtain \eqref{iii:pressure:iteration}.
\begin{lemma}
\label{iii:pressure:lowband}\label{lem:III-low-band}
Let \((M^n,g)\) be complete, with \(\Ric\geq0\), and let \(1<p<n\).
Fix \(o\in M\) and \(R>0\), and let \(u\in W^{1,p}_{\mathrm{loc}}(B_{4R}(o))\)
be a positive weak solution of \eqref{critical-equation} on
\(B_{4R}(o)\), with \(w,f\) as in \cref{iii:prelim:section}.
Suppose that
\[
 w\geq A\quad\hbox{on }B_{4R}(o),\qquad A>0,\qquad R\geq4A.
\]
There is \(\varepsilon=\varepsilon(n,p)\in(0,1)\) such that, for every fixed \(W_*>1\),
\begin{equation*}
 \sup_{B_R(o)\cap\{w\leq W_*A\}}(f-1/A)_+
 \leq C_{n,p,W_*}A^{-1}(A/R)^{\varepsilon}.
\end{equation*}
No upper bound on \(w\) is assumed.
\end{lemma}

\begin{proof}
Write \(B_r=B_r(o)\) in this proof. For each \(y\in B_{2R}(o)\),
the condition \(R\geq4A\) gives \(B_{4A}(y)\subset B_{3R}(o)\subset B_{4R}(o)\).
On \(B_{4A}(y)\), the bound \(w\geq A\) gives \(u^{p/(n-p)}\leq C_{n,p}/A\).
By \cref{iii:prelim:solution-regularity}, \(u\) is a positive locally
bounded weak solution on \(B_{4A}(y)\). The gradient estimate
of Sun and Wang \cite[Theorem~4.1]{sunwang2025} gives
\begin{equation}\label{iii:prelim:log-gradient}
 \sup_{B_{A/2}(y)}|\nabla\log u|
 \leq C_{n,p}\left(\frac1{2A}+\sup_{B_{2A}(y)}u^{\frac p{n-p}}\right)
 \leq \frac{C_{n,p}}{A}.
\end{equation}
Evaluating at the center gives \(|\D\log u|(y)\leq C_{n,p}/A\).
Since \(y\) ranges over \(B_{2R}(o)\), this bound holds throughout
\(B_{2R}(o)\). By the definition of \(w\),
\begin{equation}\label{iii:pressure:rough}
 |\nabla w|=\frac{p}{n-p}w|\nabla\log u|\leq Cw/A
 \qquad\text{on } B_{2R}.
\end{equation}
Substituting in the definition of \(f\) and using \(w/A\geq1\) gives
\begin{equation}
 f\leq C_{n,p}\frac{w^{p-1}}{A^p}+\frac1w
   \leq CA^{-1}(w/A)^{p-1}\qquad\text{on }B_{2R}.
\end{equation}
Set
\[
 a=\frac{n-p}{p},\qquad b=\frac{n(p-1)}p,\qquad
 \gamma=\frac{a}{n-1}.
\]
Then \(a+b=n-1\) and \(wf=1+b|\nabla w|^p\). Off \(\Omega_{cr}\),
\eqref{iii:prelim:full-flux} and \eqref{iii:prelim:directional} give
\[
 \begin{aligned}
 \Div(K\D f^\gamma)
 &\geq \gamma f^{\gamma-2}
   \left(\frac{wf}{(n-1)|\nabla w|^p}+\gamma-1\right)
   \langle K\D f,\D f\rangle\\
 &=\gamma f^{\gamma-2}\frac{b}{(n-1)(wf-1)}
   \langle K\D f,\D f\rangle\geq0.
 \end{aligned}
\]

Fix \(0<\delta<1/4\) and define \(\psi:[1,\infty)\to\mathbb R\) by
\[
 \psi(1)=1,\qquad
 \psi'(s)=s^{a-1}\left(\frac{s}{s-1+\delta}\right)^{2b}.
\]
Since \(1\leq s/(s-1+\delta)\leq\delta^{-1}\), integration gives
\(cs^a\leq\psi(s)\leq C\delta^{-2b}s^a\). On \(B_{2R}\), set
\[
 G=(Af)^\gamma-(1+\delta)^\gamma-\delta^{2b+1}\psi(w/A).
\]

According to \(K\D w=(p-1)w^{2-n}W\) and
\(\Div W=f\) off \(\Omega_{cr}\), we obtain
\[
 \begin{aligned}
 \Div(K\D w)&=(p-1)w^{1-n}\bigl[wf+(2-n)|\nabla w|^p\bigr],\\
 \langle K\D w,\D w\rangle&=(p-1)w^{2-n}|\nabla w|^p .
 \end{aligned}
\]
On $B_{2R}\setminus\Omega_{cr}$, direct computation gives
\[
 \Div(K\D[\psi(w/A)])
 =\frac{\psi'(w/A)}{A}\Div(K\D w)
  +\frac{\psi''(w/A)}{A^2}\langle K\D w,\D w\rangle.
\]
Since \(s\psi''(s)/\psi'(s)=a-1-2b(1-\delta)/(s-1+\delta)\) and
\(a+b=n-1\), substitution gives
\[
 \Div(K\D[\psi(w/A)])
 =\frac{p-1}{A}w^{1-n}\psi'(w/A)
   \left[1-\frac{2b(1-\delta)}{w/A-1+\delta}|\nabla w|^p\right].
\]
On \(\{G\geq0\}\), we have \(Af\geq1+\delta\), so
\[
 b|\nabla w|^p=wf-1\geq (1+\delta)w/A-1
                \geq w/A-1+\delta\geq\delta.
\]
The expression in brackets is therefore at most
\(1-2(1-\delta)\leq-1/2\). Combining this with
\(\Div(K\D f^\gamma)\geq0\) gives
\[
 \Div(K\D G)
 \geq \frac{p-1}{2A}w^{1-n}\delta^{2b+1}\psi'(w/A)
 \geq cA^{-n}\delta^{2b+1}(w/A)^{a-n}
 \quad\text{on }\{G\geq0\}.
\]
On \(B_{2R}\cap\{G\geq0\}\), the upper bound for \(f\) and the lower
bound for \(\psi(w/A)\) give
\[
 \delta^{2b+1}(w/A)^a\leq C(w/A)^{\gamma(p-1)}.
\]
Since \(a-\gamma(p-1)=\gamma(n-p)>0\), we have \(w/A\leq C\delta^{-C}\)
and \(G_+\leq C\delta^{-C}\). Using \(c\delta^{1/p}\leq|\nabla w|\leq Cw/A\),
the eigenvalues \(1,p-1\) of \(\mathcal A_w\), and the divergence bound
above, we obtain on $B_{2R}\cap\{G\geq0\}$, for some \(N=N(n,p)\geq1\),
\begin{align*}
 cA^{2-n}\delta^N\Id\leq K\leq CA^{2-n}\delta^{-N}\Id,\qquad
 \Div(K\D G)\geq cA^{-n}\delta^N G_+
\end{align*}
and
\begin{align*}
 \|G_+\|_{L^\infty(B_{2R})}\leq C\delta^{-N}.
\end{align*}

Let \(q\geq2\) and let \(\eta\) be a nonnegative compactly supported
Lipschitz function on \(B_{2R}\). The support of \(\eta^2 G_+^{q-1}\)
is contained in \(\operatorname{supp}\eta\cap\{G\geq0\}\),
a compact subset of \(B_{2R}\setminus\Omega_{cr}\) by the lower bound
on \(|\nabla w|\). The function \(G_+\) is locally Lipschitz off
\(\Omega_{cr}\) and vanishes near every point of \(\Omega_{cr}\).
In particular the test belongs to \(W^{1,2}\), with
\(\D G_+=\mathbf 1_{\{G>0\}}\D G\).
We may integrate the classical divergence of \(K\D G\) against
this test by smooth approximation within \(B_{2R}\setminus\Omega_{cr}\).
The test vanishes where \(G\leq0\), so the divergence lower bound
applies in the resulting integral. Integration by parts and Young's
inequality give
\[
 \begin{aligned}
 &\frac{q-1}{2}\int_{\{G>0\}}\eta^2 G_+^{q-2}
           \langle K\D G_+,\D G_+\rangle
        +c A^{-n}\delta^N\int_{B_{2R}}\eta^2 G_+^q\\
 &\hspace{4em}\leq \frac{C A^{2-n}\delta^{-N}}{q-1}
                  \int_{B_{2R}} G_+^q|\D\eta|^2 .
 \end{aligned}
\]
Taking \(q=2\), choose \(\eta=1\) on \(B_{3R/2}\) with
\(|\D\eta|\leq C/R\). The second term and volume comparison give
\[
 \left(\fint_{B_{3R/2}}G_+^2\right)^{1/2}
 \leq C(A/R)\delta^{-N}\|G_+\|_{L^\infty(B_{2R})}
 \leq C(A/R)\delta^{-2N}.
\]
The first term, the lower bound on \(K\) and \(q/(q-1)\leq2\) give
\[
 \int_{B_{2R}}|\D(\eta G_+^{q/2})|^2
 \leq C\delta^{-2N}\int_{B_{2R}} G_+^q|\D\eta|^2.
\]
This is \eqref{iii:pressure:power-energy} for \(U=G_+\), \(q_0=2\)
and \(C_0=C\delta^{-2N}\). Apply \eqref{iii:pressure:iteration}
from \(B_{3R/2}\) to \(B_R\) and use the \(L^2\) estimate above.
After increasing \(N\) we obtain
\[
 \sup_{B_R}G_+\leq C(A/R)\delta^{-N}.
\]
Choose \(\varepsilon=1/(N+1)\) and \(\delta=(A/R)^{\varepsilon}\) when \(R/A\) is large
enough that \(\delta<1/4\). Then \(\sup_{B_R}G_+\leq C\delta\).
On \(B_R\cap\{w\leq W_*A\}\), we have
\(\delta^{2b+1}\psi(w/A)\leq C_{W_*}\delta\), so
\((Af)^\gamma\leq 1+C_{W_*}\delta\). This gives
\((f-1/A)_+\leq C_{n,p,W_*}A^{-1}(A/R)^{\varepsilon}\) on the stated set.
For the remaining bounded range of \(R/A\), the same bound follows
from the crude upper bound for \(f\) with \(w\leq W_* A\),
since \((A/R)^{\varepsilon}\) is bounded below in this case.
\end{proof}

Fix once and for all an exponent $\varepsilon=\varepsilon(n,p)>0$ supplied by
 \cref{iii:pressure:lowband}.

\begin{proposition}
\label{iii:pressure:finitecap}\label{prop:III-raw-cap}
Let \((M^n,g)\) be complete with \(\Ric\geq0\), let \(1<p<n\), and
fix \(o\in M\) and \(R>0\). Let \(u\in W^{1,p}_{\mathrm{loc}}(B_{4R}(o))\) be a
positive weak solution of \eqref{critical-equation} on \(B_{4R}(o)\).
With \(w,f\) defined above, suppose that
\[
 A\leq w\leq w_{\max}<\infty\quad\text{on }B_{4R}(o),\qquad
 A>0,\quad R\geq4A.
\]
Here and below \(B_r=B_r(o)\), and \(\varepsilon=\varepsilon(n,p)\in(0,1)\) is the
exponent from \cref{iii:pressure:lowband}. For each fixed
\[
 0<\kappa<\min\{\frac{n-p}p,p-1,\varepsilon(p-1)/p\},
\]
one has
\begin{equation}\label{iii:pressure:finitecap-estimate}
 \sup_{B_{R/4}}(f-1/A)_+
 \leq C_{n,p,\kappa}
 \left[w_{\max}^{p-1}R^{-p}
       +A^{\varepsilon-\kappa-1}R^{-\varepsilon}w_{\max}^{\kappa}\right].
\end{equation}
For \(\kappa=\tfrac12\min\{\frac{n-p}p,p-1,\frac{\varepsilon(p-1)}p \}\),
the constant depends only on \(n,p\). The restriction
\(\kappa<\varepsilon(p-1)/p\) is used in  \cref{sec:III-local-sup-inf}.
\end{proposition}

\begin{proof}
Set \(v=w^{-\kappa}(f-1/A)\) and choose
\[
 W_*=\frac{2(n-1-\kappa)}{(n-p)/p -\kappa}>2.
\]
Apply \cref{iii:pressure:lowband} with this \(W_*\).
Since \(w\geq A\), we can choose
\(A_0=C_{n,p,\kappa}A^{\varepsilon-\kappa-1}R^{-\varepsilon}>0\) so that
\(v\leq A_0/2\) on \(B_R\cap\{w\leq W_*A\}\).
Set \(Y=(v-A_0)_+\) on \(B_R\). By continuity, \(v\geq A_0\)
on the closure of \(\{Y>0\}\) relative to \(B_R\).
This closure therefore lies where \(w>W_*A\) and \(f>1/A\).
In that region \(wf>2\), so \(wf-1=n(p-1)|\D w|^p/p>0\)
and the region is noncritical.

On \(B_R\cap\{w>W_*A,\ f>1/A\}\), the product rule gives
\[
 w^{2\kappa}K\D v=w^\kappa K\D f-(f-1/A)K\D(w^\kappa).
\]
Since \(K\) is symmetric, the cross terms cancel on taking the divergence,
and hence
\[
 \Div(w^{2\kappa}K\D v)
 =w^\kappa\Div(K\D f)-(f-1/A)\Div(K\D(w^\kappa)).
\]
The first term is nonnegative by \eqref{iii:prelim:full-flux} and
\eqref{iii:prelim:current-identity}. From
\(K\D(w^\kappa)=\kappa(p-1)w^{\kappa+1-n}W\) and \(\Div W=f\),
we have
\[
 \Div(K\D(w^\kappa))
 =\kappa(p-1)w^{\kappa-n}
       \bigl[wf-(n-1-\kappa)|\D w|^p\bigr].
\]
The choice of \(W_*\) gives
\[
 (n-1-\kappa)|\D w|^p-wf
 =\frac{p}{n(p-1)}
    \left[\left(\frac{n-p}{p}-\kappa\right)wf-(n-1-\kappa)\right]
 \geq c_{n,p,\kappa}wf.
\]
Writing \(H=w^{2\kappa+2-n}|\D w|^{p-2}\), so that
\(w^{2\kappa}K=H\mathcal A_w\), we obtain
\[
 \Div(H\mathcal A_w\D v)
 \geq c_{n,p,\kappa}v w^{2\kappa+1-n}f
 \geq c_{n,p,\kappa}Hv|\D\log w|^2.
\]
In the last inequality we used \(wf\geq n(p-1)|\D w|^p/p\).

The identity \(wf-1=w/A-1+w^{\kappa+1}v\) gives
\[
 \D(wf-1)
 =w^{\kappa+1}\D v+
   \bigl[w/A+(\kappa+1)w^{\kappa+1}v\bigr]\D\log w .
\]
Since \(wf>2\) and \(wf-1\geq w^{\kappa+1}v\), logarithmic
differentiation of \(H\) using
\(|\D w|^{p-2}=[p(wf-1)/(n(p-1))]^{(p-2)/p}\) gives
\[
 |\D\log H|\leq C_{n,p,\kappa}
    \left(|\D\log w|+\frac{|\D v|}{v}\right).
\]

Let \(q\geq2\) and let \(\eta\) be a nonnegative compactly supported
Lipschitz function on \(B_R\). Test the divergence inequality for \(v\)
with \(\eta^2Y^{q-1}/H\).
The set \(\operatorname{supp}\eta\cap\overline{\{Y>0\}}\), with closure
relative to \(B_R\), is compact in the region where \(H\) is smooth
and positive. Form the test there in a neighborhood of this set
and extend it by zero. The function \(Y\) is locally Lipschitz in
this neighborhood and vanishes near critical points.
Thus the test is compactly supported and Lipschitz, and smooth
approximation within the noncritical region justifies integration
by parts. On \(\{Y>0\}\) we have \(\D Y=\D v\) and \(0<Y/v\leq1\).
The derivative of \(1/H\) contributes
\(\int\eta^2Y^{q-1}\langle\mathcal A_w\D Y,\D\log H\rangle\,d\mu\)
to the right side, and the derivative of \(\eta^2\) contributes
\(-2\int\eta Y^{q-1}\langle\mathcal A_w\D Y,\D\eta\rangle\,d\mu\).
Using the eigenvalues \(1,p-1\) of \(\mathcal A_w\) and \(v\geq Y\),
we get
\[
 \begin{aligned}
 &c(q-1)\int\eta^2Y^{q-2}|\D Y|^2\,d\mu
   +c\int\eta^2Y^q|\D\log w|^2\,d\mu\\
 &\quad\leq C\int\eta^2Y^{q-2}|\D Y|^2\,d\mu
       +C\int\eta^2Y^{q-1}|\D Y|\,|\D\log w|\,d\mu\\
 &\qquad\quad+C\int\eta Y^{q-1}|\D Y|\,|\D\eta|\,d\mu .
 \end{aligned}
\]
The gradient terms are integrated over \(\{Y>0\}\).
Young's inequality bounds the middle term on the right by half the
second term on the left plus \(C\int\eta^2Y^{q-2}|\D Y|^2\,d\mu\).
Bound the last term by a quarter of the first term on the left plus
\(\frac{C}{q}\int Y^q|\D\eta|^2\,d\mu\).
Taking \(q_0=q_0(n,p,\kappa)>2\) large enough to absorb the remaining
gradient terms gives, for all \(q\geq q_0\),
\[
 \begin{aligned}
 cq\int\eta^2Y^{q-2}|\D Y|^2\,d\mu
    +c\int\eta^2Y^q|\D\log w|^2\,d\mu
 &\leq \frac Cq\int Y^q|\D\eta|^2\,d\mu.
 \end{aligned}
\]
Here \(c,C\) depend only on \(n,p,\kappa\).
The first term and the product rule give \eqref{iii:pressure:power-energy}
for \(U=Y\) with \(C_0=C(n,p,\kappa)\).

Since \(wf-1\geq w^{\kappa+1}Y\) on \(\{Y>0\}\) and \(\kappa<p-1\),
\[
 |\D\log w|^2
 \geq c_{n,p} w^{-2(p-1-\kappa)/p}Y^{2/p}
 \geq c_{n,p} w_{\max}^{-2(p-1-\kappa)/p}Y^{2/p}.
\]
Take a compactly supported Lipschitz cutoff \(0\leq\zeta\leq1\)
in \(B_R\), equal to one on \(B_{R/2}\), with \(|\D\zeta|\leq C/R\).
In the energy estimate take \(q=q_0\) and \(\eta=\zeta^{1+pq_0/2}\).
The powers on both sides match those of \(\zeta^pY\), giving
\[
 w_{\max}^{-2(p-1-\kappa)/p}
   \fint_{B_R}(\zeta^pY)^{q_0+2/p}\,d\mu
 \leq CR^{-2}\fint_{B_R}(\zeta^pY)^{q_0}\,d\mu .
\]
H\"older's inequality and division when the left-hand integral
is nonzero now give
\[
 \left(\fint_{B_R}(\zeta^pY)^{q_0+2/p}\,d\mu\right)^{1/(q_0+2/p)}
 \leq C w_{\max}^{p-1-\kappa}R^{-p}.
\]
Volume comparison and H\"older's inequality give the same bound
for the normalized \(L^{q_0}\) mean of \(Y\) on \(B_{R/2}\).
Applying \eqref{iii:pressure:iteration} from \(B_{R/2}\) to \(B_{R/4}\)
we obtain \(\sup_{B_{R/4}}Y\leq Cw_{\max}^{p-1-\kappa}R^{-p}\).
Finally, \((f-1/A)_+\leq w^\kappa(Y+A_0)\), so substituting the
value of \(A_0\) proves \eqref{iii:pressure:finitecap-estimate}.
\end{proof}

\begin{corollary}
\label{iii:pressure:bounded-global}
Let \((M^n,g)\) be complete, noncompact and Ricci-nonnegative,
let \(1<p<n\), and let \(u\in W^{1,p}_{\mathrm{loc}}(M)\) be a positive
weak solution of \eqref{critical-equation} on \(M\).
If \(w\geq A>0\) on \(M\) for some constant \(A\), then \(f\leq 1/A\) on \(M\).
\end{corollary}

\begin{proof}
Fix \(x\in M\). For \(R\geq4A\), apply \cref{iii:pressure:lowband}
on \(B_{4R}(x)\), taking the supremum over \(B_R(x)\cap\{w\leq2w(x)\}\).
The ratio \(2w(x)/A>1\) is fixed independently of \(R\), so
the estimate at \(x\) gives \(f(x)\leq 1/A\) as \(R\to\infty\).
\end{proof}

\section{Radial comparison and a monotonicity formula}
\label{sec:submission:radial}
In this section, we deduce a pointwise comparison between \(u\) and a Euclidean radial
solution near \(x\), together with estimates for ball volumes and the
integrals of \(u^{p^*-1}\) over those balls. We then establish level-set
estimates for \(w^{(p-1)/p}\), which are used in \cref{sec:III-contact}
to rule out first contact.

Fix \(x\) and write \(r=d(x,\cdot)\). Throughout this section,
\(B_s\) denotes \(B_s(x)\) if the center is omitted.
Laplacian comparison gives the nonnegative measure
\begin{equation*}
	\mathcal D_x=\frac{n-1}{r}\,d\mu-\Delta r\geq0.
\end{equation*}
This identity is distributional and includes the cut-locus measure.
Since \(n\geq2\), \(r^{-1}\) is locally integrable at \(x\).
We use right-continuous traces for radial area densities.

For \(1<p<n\) and \(h>0\), set
\[
L=(nh)^{-1/p}\left(\frac{p-1}{p}\right)^{(p-1)/p},
\qquad
\ell=\frac{h^{(p-1)/p}}{L}
=n^{1/p}\left(\frac{p}{p-1}\right)^{(p-1)/p}h.
\]
Define
\begin{equation}\label{iii:core:physical-constants}
	V(s)=\left(\frac{n-p}{p}\right)^{(n-p)(p-1)/p^2}
	\left[h+(Ls)^{p/(p-1)}\right]^{-(n-p)/p},
	\qquad s\geq0.
\end{equation}
In expressions on \(M\), \(V\) and \(V'\) stand for \(V(r)\) and
\(V'(r)\), where \(V'\) is the ordinary derivative.
We use the positive continuous representative of \(u\) and the
continuous representative of \(f\) given by
\cref{iii:prelim:solution-regularity,iii:prelim:regularity}.

\begin{proposition}
	\label{iii:core:calibration}\label{prop:III-finite-core}
	Let \((M^n,g)\), \(n\geq2\), be a complete, noncompact Riemannian manifold and with \(\operatorname{Ric}_g\geq0\).
	Fix \(x\in M\), \(T>0\), and \(1<p<n\).
	Suppose \(u\) is a positive weak solution of \eqref{critical-equation}
	on \(B_{8T}(x)\) and \(f\leq 1/h\) on \(B_{2T}(x)\) for some \(h>0\).

	Since \(wf\geq1\), we have \(w(x)\geq h\). Set
	\(\delta=(w(x)-h)^{(p-1)/p}/L\).
	If \(T\geq4\ell\) and \(0\leq\delta\leq\ell\), then
	\begin{equation}\label{iii:core:absolute-budget}
		\begin{split}
			&\int_{B_T}\left[|\D V|^p-A_p(\D u)\cdot\D(V^p/u^{p-1})
			+V^p|u^{p^*-p}-V^{p^*-p}|\right]\,d\mu\\
			&\qquad+\int_{B_T}V|V'|^{p-1}\,d\mathcal D_x
			\leq C_{n,p}\epsilon h^{-n}\operatorname{Vol}(B_{\ell}(x)),
		\end{split}
	\end{equation}
	where
	\[
	\epsilon=C_{n,p}\left[
	\frac{\delta}{\ell}
	+\left(\frac{\ell}{T}\right)^{\frac{n-p}{p(p-1)}}\right].
	\]
	The constants are uniform as
	\(\operatorname{Vol}(B_\ell(x))/\ell^n\) decreases to zero.
\end{proposition}

\begin{proof}
	Young's inequality gives Picone's inequality
	\[
	|\D V|^p-A_p(\D u)\cdot\D(V^p/u^{p-1})\geq0.
	\]
	The bound \(f\leq1/h\) implies
	\(w\geq h\), \(u\leq V(0)\), and
	\(\frac{n(p-1)}p|\D w|^p\leq(w-h)/h\) on \(B_{2T}\).
	Thus for every \(\tau>0\),
	\[
	|\D[(w-h+\tau)^{\frac{p-1}p}]|
	=\frac{p-1}{p}(w-h+\tau)^{-1/p}|\D w|\leq L
	\qquad\text{on }B_{2T}.
	\]
	Integrate along a minimizing geodesic from \(x\) to \(y\in B_{2T}\),
	which stays inside \(B_{2T}\). Letting \(\tau\downarrow0\) gives
	\((w(y)-h)^{(p-1)/p}\leq L(r(y)+\delta)\), or equivalently
	\begin{equation}\label{iii:core:lower-envelope}
		u(y)\geq V(r(y)+\delta),\qquad r(y)<2T.
	\end{equation}
	The constants in \eqref{iii:core:physical-constants} satisfy
	\begin{equation*}
		n\left(\frac p{p-1}\right)^{p-1}hL^p=1.
	\end{equation*}
	With the factor in \eqref{iii:core:physical-constants}, this gives
	\(-\Delta_p[V(|z|)]=V(|z|)^{p^*-1}\) in \(\mathbb R^n\).
	On \(M\), \(\D[V(r)]=V'(r)\D r\) almost everywhere. Apply the
	distributional product rule to \(A_p(\D[V(r)])=-|V'(r)|^{p-1}\D r\) to obtain
	\begin{equation}\label{iii:core:whole-profile-equation}
		-\Delta_p[V(r)]=V(r)^{p^*-1}\,d\mu-|V'(r)|^{p-1}\mathcal D_x.
	\end{equation}
	The weight \(|V'(r)|^{p-1}\) is continuous, including on the cut locus.
	At \(x\) it is \(O(r)\), so the integral of the normal component of
	\(A_p(\D[V(r)])\) over a shrinking sphere tends to zero. Moreover,
	\begin{equation}\label{iii:core:exact-weight}
		V|V'|^{p-1}
		=\frac{1}{n}\left(\frac{n-p}{p}\right)^{n(p-1)/p}
		h^{-n}r\left[1+(r/\ell)^{\frac p{p-1}}\right]^{-(n-1)}.
	\end{equation}

	Since \(\delta\leq\ell\), the quotient \(V(s+\delta)/V(s)\) is
	bounded below by a positive constant depending only on \(n,p\) for
	\(s\geq0\). Integrating \(V'\) over \([s,s+\delta]\) gives
	\[
	V(s)-V(s+\delta)
	\leq C_{n,p}\frac{\delta}{\ell}V(0)
	(1+s/\ell)^{-\frac{n-p}{p-1}-1}.
	\]
	Evaluate at \(s=r(y)\) and apply the mean-value theorem to the power
	\(p^*-p\) on \([V(r+\delta)/V(r),1]\), where its derivative is bounded
	uniformly.
	Using \(\frac{n-p}{p-1}p^*=n\frac p{p-1}\) gives
	\begin{equation*}
		V^p(V^{p^*-p}-u^{p^*-p})_+
		\leq C_{n,p}\frac{\delta}{\ell}h^{-n}
		(1+r/\ell)^{-n\frac p{p-1}-1}.
	\end{equation*}
	On \(B_{\ell}\) use only its volume. On each annulus with inner
	radius \(2^j\ell\), relative Bishop--Gromov gives
	\(\operatorname{Vol}(B_{2^{j+1}\ell})
	\leq2^{(j+1)n}\operatorname{Vol}(B_{\ell}(x))\).
	Since \(np/(p-1)+1>n\), summing the annuli gives
	\begin{equation}\label{iii:core:negative-budget}
		\int_{B_{2T}}V^p(V^{p^*-p}-u^{p^*-p})_+\,d\mu
		\leq C_{n,p}\frac{\delta}{\ell}h^{-n}\operatorname{Vol}(B_\ell(x)).
	\end{equation}

	Choose a compact Lipschitz cutoff \(\eta\), equal to one on \(B_T\),
	zero outside \(B_{2T}\), and with \(|\D\eta|\leq C/T\).
	Test the equation by \(\eta^pV^p/u^{p-1}\) and
	\eqref{iii:core:whole-profile-equation} by \(\eta^pV\). Both tests are
	compactly supported and Lipschitz, since \(u\) is locally \(C^1\) and
	has a positive lower bound on their support, and \(V\) is locally
	Lipschitz. Smooth approximations converge uniformly and in \(W^{1,p}\).
	Uniform convergence justifies passage to the limit against the locally
	finite measure in \eqref{iii:core:whole-profile-equation}.
	Subtracting gives
	\begin{align}
		&\int\eta^p[|\D V|^p-A_p(\D u)\cdot\D(V^p/u^{p-1})
		+V^p(u^{p^*-p}-V^{p^*-p})]\,d\mu
		+\int\eta^pV|V'|^{p-1}\,d\mathcal D_x\notag\\
		&=p\int\eta^{p-1}
		\left[(V^p/u^{p-1})A_p(\D u)-VA_p(\D V)\right]
		\cdot\D\eta\,d\mu.
		\label{iii:core:picone-identity}
	\end{align}
	On \(B_{2T}\setminus B_T\),
	\(V^p/u^{p-1}\leq C_{n,p}V\) and
	\(V\leq C_{n,p}V(0)(\ell/T)^{\frac{n-p}{p-1}}\).
	Apply \eqref{eq:III-sharp-flux} on \(B_{2T}\). The equation on
	\(B_{8T}\) supplies the domain required for this estimate, and hence
	\[
	\int_{B_{2T}}|\D u|^{p-1}\,d\mu
	\leq C_{n,p}\operatorname{Vol}(B_{4T})
	T^{-\frac{n(p-1)}p}.
	\]
	Relative volume comparison bounds
	\(\operatorname{Vol}(B_{4T})\leq
	C_{n,p}\operatorname{Vol}(B_{\ell}(x))(T/\ell)^n\).
	The term containing \(A_p(\D u)\) in
	\eqref{iii:core:picone-identity} is therefore bounded by
	\[
	C_{n,p}h^{-n}\operatorname{Vol}(B_{\ell}(x))
	(\ell/T)^{\frac{n-p}{p(p-1)}},
	\]
	using \(n-1-\frac{n(p-1)}p=\frac{n-p}p\) and \(\ell=C_{n,p}h\).
	The radial term is at most
	\[
	C_{n,p}h^{-n}\operatorname{Vol}(B_{\ell}(x))
	(\ell/T)^{\frac{n-p}{p-1}},
	\]
	because \(p(\frac{n-p}{p-1}+1)-n=\frac{n-p}{p-1}\).
	Since \(T\geq4\ell\) and \(p>1\), the bound for the radial term is
	controlled by the bound displayed for the term containing \(A_p(\D u)\),
	after enlarging \(C_{n,p}\).
	Using \eqref{iii:core:negative-budget} in
	\eqref{iii:core:picone-identity} and increasing the fixed constant in
	\(\epsilon\) gives
	\begin{equation}\label{iii:core:positive-budget}
		\begin{split}
			&\int_{B_T}\left[|\D V|^p-A_p(\D u)\cdot\D(V^p/u^{p-1})
			+V^p(u^{p^*-p}-V^{p^*-p})_+\right]\,d\mu\\
			&\qquad+\int_{B_T}V|V'|^{p-1}\,d\mathcal D_x
			\leq\epsilon h^{-n}\operatorname{Vol}(B_\ell(x)).
		\end{split}
	\end{equation}
	Combining this with \eqref{iii:core:negative-budget} proves
	\eqref{iii:core:absolute-budget}.
\end{proof}

\begin{lemma}
\label{iii:core:radial-volume}
Under the hypotheses of \cref{iii:core:calibration}, for every
\(1\leq s\leq T/(2\ell)\) one has
\begin{equation}\label{iii:core:volume-rate}
 1-C_{n,p}\epsilon s^{\frac{n-p}{p-1}}
 \leq\frac{\operatorname{Vol}(B_{s\ell})}{s^n\operatorname{Vol}(B_{\ell}(x))}
 \leq1.
\end{equation}
With the constants
\[
 \rho_\ell=\frac{\operatorname{Vol}(B_\ell(x))}{\ell^n},\qquad
 M_\infty=n\rho_\ell\int_0^\infty V(s)^{p^*-1}s^{n-1}\,ds,
\]
one has
\begin{equation}\label{iii:core:source-charge}
 \left|\frac{\int_{B_{s\ell}}u^{p^*-1} d\mu}{M_\infty}-1\right|
 \leq C_{n,p}\left[\epsilon s^{\frac{p(n-p)}{p-1}}+s^{-\frac p{p-1}}\right].
\end{equation}
The constants are independent of \(\operatorname{Vol}(B_\ell(x))\).
\end{lemma}

\begin{proof}
Put \(v(R)=\operatorname{Vol}(B_R)\) and
\(a(R)=R^{1-n}v'(R)\) wherever the derivative exists. The radial
identities are
\begin{equation}\label{iii:core:radial-measures}
\begin{gathered}
 \Div(r\D r)=n\,d\mu-r\mathcal D_x,\qquad
 Rv'(R)=nv(R)-\int_{B_R}r\,d\mathcal D_x,\\
 -da(R)=R^{1-n}r_*\mathcal D_x(dR).
\end{gathered}
\end{equation}
The first equality is distributional, and the second follows by
Gauss--Green at almost every radius. The function $a$, initially
defined at those radii, has a nonincreasing right-continuous
representative. The third equality is the Stieltjes identity for this
representative on $(0,\infty)$. Thus, for \(0<s<t\),
\[
 a(s+)-a(t+)=\int_{(s,t]}\tau^{1-n}\,r_*\mathcal D_x(d\tau).
\]
In particular, a possible atom at \(t\) is included, and its mass
accounts for the jump at \(t\). In the middle identity of
\eqref{iii:core:radial-measures}, let admissible radii decrease to
\(R>0\). Since \(v\) is continuous and \(Rv'(R)=R^n a(R)\) at
admissible radii, the limit gives
\[
 R^n a(R+)=nv(R)-\int_{\overline{B_R(x)}}r\,d\mathcal D_x.
\]
The closed ball includes any atom on the sphere at radius \(R\).

On \(B_{2\ell}\), \eqref{iii:core:exact-weight} and the comparison
estimate give
\(\int_{B_{2\ell}}r\,d\mathcal D_x
 \leq C_{n,p}\epsilon \operatorname{Vol}(B_{\ell}(x))\).
Take admissible radii decreasing to \(\ell\) in the middle identity
of \eqref{iii:core:radial-measures}. This includes a possible atom
at \(\ell\) and gives
\[
 a(\ell+)\geq(n-C_{n,p}\epsilon)\rho_{\ell}.
\]
For \(\ell\leq r\leq s\ell\),
\[
 \frac{r^{1-n}}{r[1+(r/\ell)^{\frac p{p-1}}]^{-(n-1)}}
 =r^{-n}[1+(r/\ell)^{\frac p{p-1}}]^{n-1}
 \leq C_{n,p}\ell^{-n}s^{\frac{n-p}{p-1}},
\]
since \(\frac p{p-1}(n-1)-n=\frac{n-p}{p-1}\). Thus \(a(\ell+)-a(s\ell+)\) is at most \(C_{n,p}\epsilon s^{\frac{n-p}{p-1}}\rho_{\ell}\). The inequality
\(2s\ell\leq T\) allows us to take the right limit at \(s\ell\) within the region of comparison.
The upper bound follows from \(Rv'(R)\leq nv(R)\) and Bishop--Gromov;
thus
\begin{equation}\label{iii:core:area-rate}
 n\rho_\ell-C_{n,p}\epsilon s^{\frac{n-p}{p-1}}\rho_\ell
 \leq a(s\ell+)\leq n\rho_\ell.
\end{equation}
Integrating the lower
monotone density from zero to \(s\ell\), and using the same volume
comparison for the upper bound, proves
\eqref{iii:core:volume-rate}.

On \(B_{s\ell}(x)\), we have \(0<u,V(r)\leq V(0)\). The mean-value
theorem gives
\[
 |u^{p^*-1}-V(r)^{p^*-1}|
 \leq\frac{p^*-1}{p^*-p}V(0)^{p-1}|u^{p^*-p}-V(r)^{p^*-p}|.
\]
On \(B_{s\ell}\) one has
\(V^p\geq C_{n,p}V(0)^p s^{-\frac{p(n-p)}{p-1}}\). Applying
\eqref{iii:core:absolute-budget} gives
\begin{equation}\label{iii:core:absolute-source-rate}
 \int_{B_{s\ell}}|u^{p^*-1}-V^{p^*-1}|\,d\mu
 \leq C_{n,p}\epsilon s^{\frac{p(n-p)}{p-1}}
 h^{\frac{n-p}p-n}\operatorname{Vol}(B_\ell(x)).
\end{equation}

For almost every \(R\), distributional Gauss--Green applied to
\eqref{iii:core:whole-profile-equation} gives
\begin{equation}\label{iii:core:whole-source-Gauss}
 \int_{B_R}V^{p^*-1} d\mu
 =|V'(R)|^{p-1}v'(R)+\int_{B_R}|V'|^{p-1}\,d\mathcal D_x.
\end{equation}
For $R=s\ell$, the last term of \eqref{iii:core:whole-source-Gauss} satisfies
\[
 \int_{B_R}|V'|^{p-1}\,d\mathcal D_x
 \leq V(R)^{-1}\int_{B_R}V|V'|^{p-1}\,d\mathcal D_x
 \leq C_{n,p}\epsilon s^{\frac{n-p}{p-1}} h^{\frac{n-p}p-n}\operatorname{Vol}(B_{\ell}(x)).
\]
The same error bounds the discrepancy in the first term of
\eqref{iii:core:whole-source-Gauss}, by
\eqref{iii:core:area-rate}. Replacing \(v'(R)\) in the first term by
\(n\rho_\ell R^{n-1}\) gives
\[
 n|V'(R)|^{p-1}\rho_{\ell}R^{n-1}
 =M_\infty(1+s^{-\frac p{p-1}})^{-\frac{n(p-1)}p}.
\]
The quantities \(M_\infty\) and \(h^{\frac{n-p}p-n}\operatorname{Vol}(B_{\ell}(x))\) differ only
by a factor depending on \(n,p\), because \(\ell=C_{n,p}h\).
Together with \eqref{iii:core:absolute-source-rate} this proves
\eqref{iii:core:source-charge} for admissible radii. For any
\(s\in[1,T/(2\ell)]\), take admissible radii in \([\ell,T/2]\)
converging to \(s\ell\), from above at \(\ell\) and from below at \(T/2\).
The integral of \(u^{p^*-1}\) over \(B_{s\ell}(x)\) is continuous in
\(s\) because geodesic spheres have zero Riemannian volume. Both
sides of the estimate therefore pass to the limit.
\end{proof}

\begin{lemma}
\label{iii:core:values}
For each fixed \(s\geq1\) with \(2s\ell<T\), the hypotheses of
 \cref{iii:core:calibration} imply
\begin{align}
 \sup_{B_{s\ell}}\frac{|u-V|}{V(0)}
 &\leq C_{n,p,s}\epsilon^{1/(n+1)}.
 \label{iii:core:value-rate}
\end{align}
\end{lemma}

\begin{proof}
On \(B_{2s\ell}\), \eqref{iii:core:lower-envelope} and \(f\leq1/h\) give
\(c_sV(0)\leq u,V\leq V(0)\). By the definition of \(f\),
\begin{equation}\label{iii:core:inverse-pressure}
 f=n\left(\frac p{p-1}\right)^{p-1}
     \left|\D\bigl(w^{(p-1)/p}\bigr)\right|^p+\frac1w,
 \qquad \left|\D\bigl(w^{(p-1)/p}\bigr)\right|\leq L
 \quad\text{where } f\leq1/h.
\end{equation}
Consequently \(|\D u|\leq\frac{n-p}{p-1}V(0)h^{-\frac{p-1}p}L
 \leq C_{n,p}V(0)/\ell\), and \(|\D V|\) has the same bound.
On \(B_{2s\ell}\),
\(V^p\geq c_{n,p,s}V(0)^p\). The mean-value theorem therefore gives
\[
 V^p|u^{p^*-p}-V^{p^*-p}|\geq c_{n,p,s}V(0)^{p^*-1}|u-V|.
\]
Since \(V(0)\asymp h^{-(n-p)/p}\), \(\ell\asymp h\), and
\(h^{-n}\asymp V(0)^{p^*}\), \eqref{iii:core:absolute-budget} gives
\[
 \int_{B_{2s\ell}}\frac{|u-V|}{V(0)}\,d\mu
 \leq C_{n,p,s}\epsilon \operatorname{Vol}(B_{\ell}(x)).
 \label{eq:III-value-L1}
\]
Moreover \(|\D u|+|\D V|\leq C_{n,p,s}V(0)/\ell\) there. For
\(y\in B_{s\ell}\) and \(0<\rho\leq1\), relative volume comparison at
\(y\) gives \(\operatorname{Vol}(B_{\rho\ell}(y))\geq c_s \rho^n\operatorname{Vol}(B_{\ell}(x))\). Indeed,
\(B_{\ell}(x)\subset B_{(s+1)\ell}(y)\subset B_{(2s+1)\ell}(x)\), so
\[
\frac{\operatorname{Vol}(B_{\rho\ell}(y))}{(\rho\ell)^n}\geq
\frac{\operatorname{Vol}(B_{(s+1)\ell}(y))}{((s+1)\ell)^n}
\geq\frac{\operatorname{Vol}(B_{\ell}(x))}{((s+1)\ell)^n}.
\]
If \(d_y=|u(y)-V(r(y))|/V(0)>0\), choose \(c_s\leq1\) small.
Since \(d_y\leq1\) and \(s\geq1\), \(B_{c_s d_y\ell}(y)\subset B_{2s\ell}(x)\).
A minimizing segment from \(y\) to any point in this smaller ball
stays in the ball. Along the segment we use the gradient bound for
\(u\) and the bound for \(V'\), since \(r\) is \(1\)-Lipschitz.
Thus \(|u-V|/V(0)\geq d_y/2\) there for a sufficiently small \(c_s\).
The volume and integral bounds then give
\(d_y^{n+1}\leq C_s\epsilon\), proving \eqref{iii:core:value-rate}.

\end{proof}

\subsection{Estimates on level sets}
\label{iii:coarea:section}

The estimates below extend the comparison near \(x\) to the levels
used in the contact argument. The constants are independent of
the normalized volume \(\rho_\ell\) from  \cref{iii:core:radial-volume}.

Throughout this subsection, retain the assumptions and notation of
 \cref{iii:core:calibration}, in particular the same $x,h,T$,
$T\geq4\ell$ and $0\leq\delta\leq\ell$. We also assume that there are a
finite radius $R_c>0$ and a fixed $0<k_*<1$ such that the equation and
the bound $f\leq1/h$ hold on a neighborhood of
$\overline{B_{R_c}(x)}$ and, in addition,
\begin{equation}\label{iii:coarea:before-contact}
 w^{(p-1)/p}\geq k_*Lr\qquad(0<r<R_c).
\end{equation}
The distance lower bound \eqref{iii:coarea:before-contact} is an
additional hypothesis. In \cref{sec:III-local-sup-inf} it follows on
the contact ball from the choice of the first contact radius.
The first two bounds below follow from \eqref{iii:core:inverse-pressure}.
The third follows by integrating along a minimizing geodesic from
\(x\) to \(y\) that stays inside \(B_{R_c}(x)\). The last follows
from the definition of \(\delta\).
\begin{equation}\label{iii:coarea:inverse-bounds}
 \begin{gathered}
  w^{(p-1)/p}\geq h^{(p-1)/p},\qquad|\D(w^{(p-1)/p})|\leq L
       \qquad\text{on }B_{R_c}(x),\\
  w(y)^{(p-1)/p}\leq w(x)^{(p-1)/p}+Lr(y)\quad(y\in B_{R_c}(x)),\\
  \left(\frac{w(x)}h\right)^{(p-1)/p}
        =[1+(\delta/\ell)^{p/(p-1)}]^{(p-1)/p}.
 \end{gathered}
\end{equation}
Choose fixed \(0<\rho_0<\rho_1<1\) and a Lipschitz cutoff
\(0\leq\xi\leq1\), equal to one on \(B_{\rho_0R_c}\) and zero outside
\(B_{\rho_1R_c}\). We use level cutoffs that vanish for levels at or
above \(t_{\max}\), where
\begin{equation}\label{iii:coarea:allowed-levels}
 t_{\max}<k_*L\rho_0R_c.
\end{equation}
On the support of \(\D\xi\), \eqref{iii:coarea:before-contact} gives
\(w^{(p-1)/p}\geq k_*L\rho_0R_c>t_{\max}\). Thus the level cutoffs and
their derivatives vanish there. After multiplication by \(\xi\),
their supports lie in \(\overline{B_{t_{\max}/(k_*L)}(x)}\),
a compact subset of \(B_{\rho_0R_c}(x)\).
For \(t<t_{\max}\), put
$\Omega_t=\{w^{(p-1)/p}<t\}\cap B_{\rho_1R_c}$; then
$\overline{\Omega_t}\subset B_{\rho_0R_c}$ is compact.
The function $w^{(p-1)/p}$ is locally Lipschitz. Hence $\Omega_t$
has finite perimeter for almost every $t<t_{\max}$ by coarea.
All level integrals below are taken over its reduced boundary,
with respect to $(n-1)$-dimensional Hausdorff measure. We denote
this measure by $d\operatorname{Per}$. For almost every \(t\), coarea
identifies these integrals with integrals over the localized level
\(\{w^{(p-1)/p}=t\}\cap B_{\rho_1R_c}(x)\).
Because the derivative of \(w\mapsto w^{(p-1)/p}\) is positive for \(w>0\),
$\{\D(w^{(p-1)/p})=0\}=\Omega_{cr}$ in the solution domain, and
 \cref{iii:prelim:regularity} gives $\mu(\Omega_{cr})=0$ there.
The gradient of a locally Lipschitz function vanishes almost everywhere
on each fixed level set. Consequently every level $\{w^{(p-1)/p}=t\}$
has zero $d\mu$-measure in the localized ball. In particular,
the Lipschitz level cutoffs used below converge to
\(\mathbf1_{\{w^{(p-1)/p}<t\}}\) in \(L^1\) on the ball. Coarea identities below hold for almost every level; once their
monotonicity is established, we choose right-continuous representatives
without changing those almost-everywhere identities. Set
$F_\infty=n\rho_\ell L^{p-n}$.

\begin{lemma}
\label{iii:coarea:source-flux}
For \(A_*\geq1\), \(A_*\ell<R_c\),
\begin{equation}\label{iii:coarea:source-tail}
 \int_{A_*\ell<r<R_c}u^{p^*-1} d\mu
 \leq C_{n,p,k_*}A_*^{-\frac p{p-1}}M_\infty.
\end{equation}
For almost every \(0<t<t_{\max}\), the following identity
\begin{equation}\label{iii:coarea:exact-flux}
 F(t):=t^{1-n}\int_{\{w^{(p-1)/p}=t\}}\xi
                          |\D(w^{(p-1)/p})|^{p-1}\,d\operatorname{Per}
      =\frac{F_\infty}{M_\infty}\int_{\Omega_t}u^{p^*-1} d\mu
\end{equation}
holds. In particular \(F\) has a nondecreasing representative.
Fix \(0<\alpha_1<\alpha_2<k_*\rho_0\), put
\(t_i=\alpha_iLR_c\), and suppose
\begin{equation}\label{iii:coarea:source-band-separation}
 2A_*\ell<T,\qquad
 w(x)^{(p-1)/p}+A_*L\ell<\alpha_1LR_c,\qquad
 t_2<t_{\max}.
\end{equation}
Then, uniformly for almost every \(t\in[t_1,t_2]\),
\begin{equation}\label{iii:coarea:source-band}
 |F(t)/F_\infty-1|\leq d_F,
 \qquad d_F=C_{n,p,k_*}[\epsilon A_*^{\frac{p(n-p)}{p-1}}+A_*^{-\frac p{p-1}}].
\end{equation}
\end{lemma}

\begin{proof}
By \eqref{iii:coarea:before-contact},
\(u^{p^*-1}\leq C_{n,p}k_*^{-\frac{n(p-1)+p}{p-1}}L^{-n-\frac p{p-1}}r^{-n-\frac p{p-1}}\), because
\(\frac{n(p-1)+p}{p-1}=n+\frac p{p-1}\). On the dyadic annulus with inner radius
\(2^jA_*\ell\), Bishop--Gromov gives volume at most
\(C_n\rho_{\ell}(2^jA_*\ell)^n\). The integral of \(u^{p^*-1}\) over
the part of the annulus with \(r<R_c\) is at most
\(C_{n,p,k_*}\rho_{\ell}L^{-n-\frac p{p-1}}(A_*\ell)^{-\frac p{p-1}}2^{-j \frac p{p-1}}\).
The geometric series is bounded independently of the number of annuli.
The resulting coefficient of \(A_*^{-p/(p-1)}\) is bounded by
\(C_{n,p,k_*}M_\infty\). Indeed, integrating the radial equation for \(V\)
gives \(M_\infty=n\rho_\ell\lim_{s\to\infty}s^{n-1}|V'(s)|^{p-1}\).
From \eqref{iii:core:physical-constants}, this is a positive multiple of
\(\rho_\ell L^{p-n}\) depending only on \(n,p\). Also,
\[
 L^{-p-\frac p{p-1}}=n\left(\frac p{p-1}\right)^{p-1}
 \ell^{\frac p{p-1}}.
\]
This proves \eqref{iii:coarea:source-tail}.

The vector field $A_p(\D u)$ can be written as
\begin{equation}\label{iii:coarea:original-flux}
 \begin{aligned}
 A_p(\D u)&=-\frac{M_\infty}{F_\infty}
   w^{(1-n)(p-1)/p} A_p\bigl(\D(w^{(p-1)/p})\bigr),\\
 \frac{M_\infty}{F_\infty}
 &=\left[\frac{n-p}{p-1}\left(\frac{n-p}{p}\right)^{(n-p)(p-1)/p^2}\right]^{p-1}.
 \end{aligned}
\end{equation}
Fix \(0<t<t_{\max}\) and \(0<\varepsilon<t\), and set
\[
 \lambda_\varepsilon(s)=
 \begin{cases}
  1,&s\leq t-\varepsilon,\\
  (t-s)/\varepsilon,&t-\varepsilon<s<t,\\
  0,&s\geq t.
 \end{cases}
\]
The Lipschitz test \(\xi\lambda_\varepsilon(w^{(p-1)/p})\) is supported
in \(\operatorname{supp}\xi\cap\{w^{(p-1)/p}\leq t\}\), a compact subset
of \(B_{\rho_0R_c}(x)\cap\{w^{(p-1)/p}<t_{\max}\}\).
The chain rule and compactly supported \(W^{1,p}\) approximation
justify the test since \(A_p(\D u)\) and \(u^{p^*-1}\) are locally bounded.
The term with \(\D\xi\) vanishes by \eqref{iii:coarea:allowed-levels}.
The derivative \(\lambda_\varepsilon'\) equals \(-1/\varepsilon\)
on \((t-\varepsilon,t)\) and is zero outside this interval, almost
everywhere. The levels at the two endpoints have zero volume. By
\eqref{iii:coarea:original-flux} and coarea,
\begin{align*}
 \int\xi\lambda_\varepsilon(w^{(p-1)/p})u^{p^*-1}\,d\mu
 &=\frac{M_\infty}{\varepsilon F_\infty}
   \int_{\{t-\varepsilon<w^{(p-1)/p}<t\}}\xi w^{(1-n)(p-1)/p}|\D(w^{(p-1)/p})|^p\,d\mu\\
 &=\frac{M_\infty}{\varepsilon F_\infty}\int_{t-\varepsilon}^{t}F(s)\,ds.
\end{align*}
As \(\varepsilon\downarrow0\), the test converges pointwise to
\(\mathbf 1_{\Omega_t}\), since it is zero on \(\{w^{(p-1)/p}=t\}\) and
\(\xi=1\) on \(\Omega_t\). Dominated convergence on the left and Lebesgue
differentiation on the right give \eqref{iii:coarea:exact-flux} for
almost every \(t\). The source integral over \(\Omega_t\) is
nondecreasing in \(t\) and gives the asserted representative of \(F\)
after taking its right-continuous version.

By \eqref{iii:coarea:inverse-bounds} and
\eqref{iii:coarea:source-band-separation}, \(B_{A_*\ell}\subset
\Omega_t\) for \(t\in[t_1,t_2]\). Moreover,
\(\Omega_t\setminus B_{A_*\ell}\subset\{A_*\ell\leq r<R_c\}\), because
\(\Omega_t\subset B_{\rho_0R_c}\subset B_{R_c}\). The sphere
\(r=A_*\ell\) has zero volume. The integral of \(u^{p^*-1}\) over \(B_{A_*\ell}\) is within
\(C[\epsilon A_*^{\frac{p(n-p)}{p-1}}+A_*^{-\frac p{p-1}}]M_\infty\) of \(M_\infty\), by
\eqref{iii:core:source-charge}. The integral of \(u^{p^*-1}\) over
\(\Omega_t\setminus B_{A_*\ell}\) is bounded by
\eqref{iii:coarea:source-tail}. These two inequalities and
\eqref{iii:coarea:exact-flux} prove
\eqref{iii:coarea:source-band}.
\end{proof}

For the remaining level-set estimates in this section, write \(p'=p/(p-1)\).

\begin{lemma}
\label{iii:coarea:scalar-current}
Put \(k=2-p'(n-1)\). Let \(\psi:(0,\infty)\to[0,\infty)\)
be a smooth nonincreasing cutoff, constant below the support of its
derivative and zero for \(t\geq t_{\max}\). With \(\xi\) as above, define
\[
 I(\psi):=\int \xi\psi(w^{1/p'})w^{1-n}
       \bigl[\operatorname{tr}(E^2)+\Ric(W,W)\bigr]\,d\mu.
\]
The trace bound \eqref{eq:prelim:pointwise-stress} and \(\Ric\geq0\)
give \(I(\psi)\geq0\).
\begin{align}
 I(\psi)
 &=(p')^{2p-3}\int\xi|\D(w^{1/p'})|^{2p}
        \bigl[w^{k/p'}\psi''(w^{1/p'})
            +(k+n-1)w^{(k-1)/p'}\psi'(w^{1/p'})\bigr]\,d\mu\notag\\
 &\quad+(p')^{p-2}\left(1+p'/n\right)
       \int\xi w^{(k-p'-1)/p'}\psi'(w^{1/p'})|\D(w^{1/p'})|^p\,d\mu
 \geq0.
 \label{iii:coarea:scalar-formula}
\end{align}
Consequently the function
\begin{equation*}
 \mathcal J(t)=t^{1-n}\int_{\{w^{1/p'}=t\}}\xi
                         |\D(w^{1/p'})|^{2p-1}\,d\operatorname{Per}
\end{equation*}
satisfies the distributional inequality
\begin{equation}\label{iii:coarea:source-monotonicity}
 \mathcal J'\geq (p')^{1-p}
 \left(1+p'/n\right)t^{-p'-1}F(t)\,dt.
\end{equation}
In particular, \(\mathcal J\) is nondecreasing. Subtracting a primitive
of the density on the right of \eqref{iii:coarea:source-monotonicity}
also gives a nondecreasing function on each compact allowed
positive-level interval.
\end{lemma}

\begin{proof}
The chain rule gives
\(W=(p')^{p-1}w^{1/p'} A_p\bigl(\D(w^{1/p'})\bigr)\). The weak product rule
in \(\Div W=f\), together with \eqref{iii:core:inverse-pressure}, gives
\begin{equation}\label{iii:coarea:inverse-equation}
 \Delta_p(w^{1/p'})=(n-1)w^{-1/p'}|\D(w^{1/p'})|^p
                      +(p')^{1-p}w^{-1-1/p'}.
\end{equation}
The test \(\xi\psi(w^{1/p'})\) is Lipschitz and compactly supported in
\(B_{\rho_0R_c}(x)\). Both \(\psi(w^{1/p'})\) and \(\psi'(w^{1/p'})\)
vanish on the support of \(\D\xi\) by \eqref{iii:coarea:allowed-levels}.
Using \eqref{iii:prelim:gradient} and
\(\D(w^{1/p'})=(p')^{-1}w^{-1/p}\D w\) gives
\(E(W)\cdot\D(w^{1/p'})=(np')^{-1}w^{1/p'}W\cdot\D f\) almost
everywhere. Thus testing the weak identity \eqref{iii:prelim:current-identity}
gives
\[
 I(\psi)=-\frac{(p')^{p-2}}{n}\int
       \xi w^{k/p'}\psi'(w^{1/p'}) A_p\bigl(\D(w^{1/p'})\bigr)\cdot\D f\,d\mu .
\]
To integrate by parts, use \(f\xi w^{k/p'}\psi'(w^{1/p'})\)
in \eqref{iii:coarea:inverse-equation}. It has compact support,
is continuous, and belongs to \(W^{1,2}\) since \(f\) has this regularity
locally and the other factors are locally Lipschitz. Both \(A_p\bigl(\D(w^{1/p'})\bigr)\)
and the right-hand side of \eqref{iii:coarea:inverse-equation} are locally
bounded, so compactly supported Sobolev approximation justifies this test.
The weak identities apply across \(\Omega_{cr}\). The product rule gives
\begin{equation}\label{iii:coarea:first-order-current}
 \begin{aligned}
 I(\psi)=\frac{(p')^{p-2}}{n}\int \xi f\bigl[
   &\bigl(w^{k/p'}\psi''(w^{1/p'})
     +(k+n-1)w^{(k-1)/p'}\psi'(w^{1/p'})\bigr)|\D(w^{1/p'})|^p\\
   &+(p')^{1-p}w^{(k-p'-1)/p'}\psi'(w^{1/p'})\bigr]\,d\mu .
 \end{aligned}
\end{equation}
Substitute \(f=n(p')^{p-1}|\D(w^{1/p'})|^p+w^{-1}\)
from \eqref{iii:core:inverse-pressure}. The terms with \(|\D(w^{1/p'})|^{2p}\)
give the first line of \eqref{iii:coarea:scalar-formula}. By
\eqref{iii:coarea:inverse-equation} and the product rule, the other terms
are \((p')^{p-2}/n\) times the integral of
\[
 \xi\Bigl[
   \Div\Bigl(w^{(k-p')/p'}\psi'(w^{1/p'})A_p\bigl(\D(w^{1/p'})\bigr)\Bigr)
   +(n+p')w^{(k-p'-1)/p'}\psi'(w^{1/p'})|\D(w^{1/p'})|^p
 \Bigr].
\]
Indeed, the coefficient of \(w^{(k-p'-1)/p'}\psi'(w^{1/p'})
|\D(w^{1/p'})|^p\) before taking out the divergence is \(k+2n-1\).
The divergence contributes \(k-p'+n-1\) to this coefficient, and
contains the remaining terms with \(\psi''(w^{1/p'})\) and with
\(w^{(k-2p'-1)/p'}\psi'(w^{1/p'})\).
The divergence integrates to zero against \(\xi\), since
\(\psi'(w^{1/p'})\D\xi=0\). The remaining coefficient is
\((p')^{p-2}(1+p'/n)\), giving the second line of
\eqref{iii:coarea:scalar-formula}.

Set \(\varphi(t)=-t^{k+n-1}\psi'(t)\geq0\). By coarea,
\begin{align*}
 I(\psi)
 &=-(p')^{2p-3}\int\mathcal J(t)\varphi'(t)\,dt\\
 &\quad-(p')^{p-2}(1+p'/n)\int t^{-p'-1}F(t)\varphi(t)\,dt.
\end{align*}
For any nonnegative \(\varphi\in C_0^\infty((0,t_{\max}))\), obtain
\(\psi\) by integrating \(\psi'(t)=-t^{-(k+n-1)}\varphi(t)\) with
\(\psi(t_{\max})=0\). It follows that
\[
 (p')^{2p-3}\langle \mathcal J',\varphi\rangle
 \geq (p')^{p-2}\left(1+p'/n\right)\int t^{-p'-1}F(t)\varphi(t)\,dt,
\]
which is \eqref{iii:coarea:source-monotonicity}.
Coarea and local boundedness of $w^{1/p'}$ and its gradient
give \(\mathcal J,F\in L^1_{\loc}((0,t_{\max}))\).
By the last inequality, subtracting a primitive of the right-hand
density gives a function with nonnegative distributional derivative.
Since \(F\geq0\), \(\mathcal J\) also has nonnegative distributional
derivative. Both derivatives are nonnegative Radon measures, so the
functions have nondecreasing locally BV representatives.
We use the right-continuous versions;
the coarea identities continue to hold at almost every level.
\end{proof}

Put \(\mathcal J_\infty=L^pF_\infty=n\rho_\ell L^{2p-n}\).
For almost every \(0<t<t_{\max}\),
\begin{equation}\label{iii:coarea:level-deficit}
 L^pF(t)-\mathcal J(t)
 =t^{1-n}\int_{\{w^{1/p'}=t\}}\xi
   |\nabla(w^{1/p'})|^{p-1}
   \bigl(L^p-|\nabla(w^{1/p'})|^p\bigr)\,d\operatorname{Per}\geq0.
\end{equation}
Here the sign follows from \eqref{iii:coarea:inverse-bounds}. Thus if
\(F(t)\) and \(\mathcal J(t)\) are close to \(F_\infty\) and
\(\mathcal J_\infty=L^pF_\infty\), respectively, the integral on the right is
small. The next lemma bounds \(\mathcal J(t_+)\) from below.
Monotonicity gives the same lower bound for \(t\geq t_+\) in
\((0,t_{\max})\).

\begin{lemma}
\label{iii:core:seed}
Assume the common hypotheses at the beginning of
\cref{iii:coarea:section}, including  \cref{iii:core:calibration}
for the same $x,h,T$, the distance lower bound
\eqref{iii:coarea:before-contact}, and the restrictions on the cutoff and the levels
\eqref{iii:coarea:allowed-levels}. Fix $A_*\geq1$ and set
$s_-=2(A_*+2)$, $s_+=2s_-$, and $t_\pm=h^{1/p'}s_\pm$.
Choose a fixed $A_s>(s_++2)/k_*$ with $2A_s\ell<T$, and suppose
$t_+<t_{\max}$. Let $d_F$ be the error in
\eqref{iii:coarea:source-band}, with its constant enlarged if needed.
If $d_F\leq1/2$ and $\epsilon$ is sufficiently small in terms of the
fixed parameters, the right-continuous nondecreasing representative of $\mathcal J$ satisfies
\begin{equation}\label{iii:core:seed-rate}
 \mathcal J(t_+)\geq \mathcal J_\infty\left[1-2d_F-C_{n,p}s_-^{-p'}
                  -C_{n,p,k_*,A_s}\epsilon^{1/(n+1)}\right].
\end{equation}
\end{lemma}

\begin{proof}
Since \(\delta\leq\ell\), \eqref{iii:coarea:inverse-bounds} gives
\(w(x)^{1/p'}/(L\ell)\leq2^{1/p'}<2\). Thus
\(w(x)^{1/p'}+A_*L\ell<s_-L\ell=t_-\).
The same bounds put \(B_{A_*\ell}\) inside \(\Omega_t\)
for \(t\in[t_-,t_+]\), with \(t_+<t_{\max}\) giving the localization.
The condition \(2A_s\ell<T\), with \(A_s>A_*\), permits the use of the radial source estimate at $A_*\ell$. The estimates
\eqref{iii:core:source-charge} and \eqref{iii:coarea:exact-flux} give
$F(t)\geq(1-d_F)F_\infty$ for almost every such $t$.

The same change of variables applied to $V$ gives
$h^{1/p'}(1+(r/\ell)^{p'})^{1/p'}$. Put
$\delta_1=C_{n,p,A_s}\epsilon^{1/(n+1)}$. The value comparison and
the lower bounds for $u,V$ on $B_{A_s\ell}$ imply there
\[
 \left|w^{1/p'}-h^{1/p'}(1+(r/\ell)^{p'})^{1/p'}\right|
 \leq\delta_1h^{1/p'}.
\]
Take
$\epsilon$ so small that $\delta_1\leq1$, and put
$r_\pm(s)=\ell((s\pm\delta_1)^{p'}-1)^{1/p'}$ for $s=s_-,s_+$. Since
$t_+<k_*L\rho_0R_c$, the inner radius satisfies
\[
 r_-(s)\leq s\ell\leq s_+\ell<k_*\rho_0R_c<\rho_0R_c.
\]
By \eqref{iii:coarea:before-contact},
$\Omega_{t_+}\subset B_{s_+\ell/k_*}\subset B_{A_s\ell}$, while
\(r_+(s)<(s_++1)\ell<A_s\ell\). We can thus use
\eqref{iii:core:value-rate} on \(B_{A_s\ell}\), and
\(B_{r_-(s)}\subset B_{\rho_0R_c}\). Consequently, for \(s=s_-,s_+\),
\[
 B_{r_-(s)}\subset\Omega_{h^{1/p'}s}\subset B_{r_+(s)}.
\]
These radii lie between $\ell$ and $A_s\ell$. The radial volume
estimates, $s_+=2s_-$, and $s_-\geq4$ give
\begin{equation}\label{iii:core:seed-volume}
\begin{split}
 \operatorname{Vol}(\Omega_{t_+}\setminus\Omega_{t_-})
 &\leq\rho_\ell L^{-n}(t_+^n-t_-^n)\bigl[1+C_{n,p}s_-^{-p'}\\
 &\hspace{7em}+C_{n,p,k_*,A_s}\epsilon^{1/(n+1)}\bigr].
\end{split}
\end{equation}
Indeed, Bishop--Gromov at $r_+(s_+)$ and the lower volume
estimate \eqref{iii:core:volume-rate} at $r_-(s_-)$ give
\[
\begin{aligned}
 \operatorname{Vol}(\Omega_{t_+}\setminus\Omega_{t_-})
 &\leq\rho_\ell\bigg[r_+(s_+)^n-r_-(s_-)^n\\
 &\qquad{}+C_{n,p}\epsilon\,r_-(s_-)^n
             \bigl(r_-(s_-)/\ell\bigr)^{\frac{n-p}{p-1}}\bigg].
\end{aligned}
\]
The displayed bound follows by inserting the definitions of $r_\pm$,
using $s_+=2s_-$ and $(1-s^{-p'})^{n/p'}=1+O_{n,p}(s^{-p'})$.
The constants in the $\delta_1$ and $\epsilon$ errors may
depend on the fixed containing radius $A_s$.

Since $\Omega_{t_-}\subset\Omega_{t_+}$ and each level set has zero
volume, $\Omega_{t_+}\setminus\Omega_{t_-}$ agrees up to a null set
with $\{t_-<w^{1/p'}<t_+\}\cap B_{\rho_1R_c}$. This set lies where
$\xi=1$. Coarea and Cauchy--Schwarz give
\[
\begin{aligned}
 \left(\int_{t_-}^{t_+}t^{n-1}F(t)\,dt\right)^2
 &=\left(\int_{\Omega_{t_+}\setminus\Omega_{t_-}}|\D(w^{1/p'})|^p\,d\mu\right)^2\\
 &\leq[\operatorname{Vol}(\Omega_{t_+}\setminus\Omega_{t_-})]
       \int_{t_-}^{t_+}t^{n-1}\mathcal J(t)\,dt.
\end{aligned}
\]
Combining this with \eqref{iii:core:seed-volume}, the lower bound for
\(F\), and $F_\infty^2/(n\rho_\ell L^{-n})=\mathcal J_\infty$ gives
the stated lower bound for the $t^{n-1}dt$-weighted mean of $\mathcal J$
on $(t_-,t_+)$. Its right-continuous representative is nondecreasing,
so the same lower bound holds at $t_+$.
\end{proof}

\begin{proposition}
\label{iii:coarea:propagation}\label{prop:III-coarea}
Assume the common hypotheses at the beginning of
\cref{iii:coarea:section}, including the radial comparison, the
distance lower bound \eqref{iii:coarea:before-contact}, and the
restrictions on the cutoff and the levels \eqref{iii:coarea:allowed-levels}.
Fix $A_*$, the interval $[t_-,t_+]$ and the radius
$A_s$ from Lemma~\ref{iii:core:seed}, and an interval \([t_1,t_2]\) as in
\eqref{iii:coarea:source-band-separation}, with $t_1>t_+$.
Assume $d_F\leq1/2$ and $\epsilon$ is sufficiently small for that
lemma. Set
\begin{equation}\label{eq:combined-level-error}
 \mathfrak d=3d_F+C_{n,p}s_-^{-p'}
              +C_{n,p,k_*,A_s}\epsilon^{1/(n+1)}.
\end{equation}
Then for almost every \(t\in[t_1,t_2]\),
\begin{equation}\label{iii:coarea:moment-band}
 0\leq\frac{L^pF(t)-\mathcal J(t)}{\mathcal J_\infty}\leq \mathfrak d.
\end{equation}
Moreover, coarea gives
\[
 \begin{aligned}
 &\int_{\Omega_{t_2}\setminus\Omega_{t_1}}
 w^{(1-n)(p-1)/p}|\D(w^{1/p'})|^p
 \bigl(L^p-|\D(w^{1/p'})|^p\bigr)\,d\mu\\
 &\qquad=\int_{t_1}^{t_2}[L^pF(t)-\mathcal J(t)]\,dt
 \leq \mathcal J_\infty(t_2-t_1)\mathfrak d.
 \end{aligned}
\]
Each constant depends only on the displayed fixed intervals and
fractions, \(n,p,k_*\). In particular the error contains no positive
power of \(R_c/\ell\).
\end{proposition}

\begin{proof}
By Lemma~\ref{iii:core:seed} and monotonicity, for every allowed level $t\geq t_+$,
\begin{equation}\label{iii:coarea:seed-lower}
 \mathcal J(t)\geq \mathcal J_\infty(1+d_F-\mathfrak d).
\end{equation}
The bound \(f\leq1/h\) gives \(\mathcal J(t)\leq L^pF(t)\), and more precisely
\(\mathcal J(t)\leq L^p(1-ht^{-p'})F(t)\). Combine this with
\eqref{iii:coarea:source-band} and
\eqref{iii:coarea:seed-lower} to obtain
\eqref{iii:coarea:moment-band}.

For a prescribed bound on $\mathfrak d$, first take
$A_*$ large; this makes both $s_-^{-p'}$ and the
second term of \(d_F\) small. Then fix \(A_s\) and take \(\epsilon\)
small, keeping the stated restrictions on the radii and the levels.
The choices of \(A_*,A_s,\epsilon\) are independent of \(R_c/\ell\).
\end{proof}

\begin{lemma}
\label{iii:coarea:volume}
Under the common hypotheses of \cref{iii:coarea:section}, choose
$A_*\geq1$ and assume $2A_*\ell<T$. Suppose that
\[
 \int_{B_{A_*\ell}}u^{p^*-1}\,d\mu\geq M_\infty/2.
\]
The preceding lower bound follows from \eqref{iii:core:source-charge}
by choosing \(A_*\) large and then \(\epsilon\) small, provided
\(2A_*\ell<T\). Fix
\(0<\vartheta<k_*\rho_0\). If
\begin{equation}\label{iii:coarea:volume-separation}
 2\bigl(w(x)^{1/p'}+A_*L\ell\bigr)<\vartheta LR_c,
 \qquad \vartheta LR_c<t_{\max},
\end{equation}
then
\begin{equation}\label{iii:coarea:contact-volume}
 c_{n,p,k_*,\rho_0,\vartheta}\rho_{\ell}R_c^n
 \leq\operatorname{Vol}(B_{\rho_0R_c})
 \leq\operatorname{Vol}(B_{R_c})\leq\rho_{\ell}R_c^n,
\end{equation}
where one may, for example, fix \(\vartheta=k_*\rho_0/2\).
For each fixed \(C_y\), \(y\in B_{C_yR_c}(x)\), and \(0<s\leq R_c\),
\begin{equation}\label{iii:coarea:moving-volume}
 \operatorname{Vol}(B_s(y))
       \geq c_{n,p,k_*,\rho_0,\vartheta,C_y}\rho_{\ell}s^n.
\end{equation}
For \(z>0\), the upper volume bound at \(x\) is
\begin{equation}\label{iii:coarea:pole-volume}
 \operatorname{Vol}(B_{zR_c}(x))
 \leq\rho_{\ell}R_c^n[z^n+(\ell/R_c)^n].
\end{equation}
\end{lemma}

\begin{proof}
Let \(t_*=w(x)^{1/p'}+A_*L\ell\) and
\(t_c=\vartheta LR_c\). The separation assumptions give \(t_*<t_c/2<t_c<t_{\max}\) and
\(A_*\ell<\rho_0R_c\). The Lipschitz bound for \(w^{1/p'}\) implies
\(B_{A_*\ell}(x)\subset\Omega_t\) for every \(t_*<t<t_c\). Thus
\eqref{iii:coarea:exact-flux} and the choice of \(A_*,\epsilon\) give
\(F(t)\geq F_\infty/2\) for almost every \(t_*<t<t_c\).

By \eqref{iii:coarea:before-contact} and
\(t_c<t_{\max}<k_*L\rho_0R_c\),
\(\Omega_{t_c}\setminus\Omega_{t_*}\subset\Omega_{t_c}
\subset B_{\rho_0R_c}(x)\), where \(\xi=1\). Since each level of
\(w^{1/p'}\) has zero volume, the coarea formula and the definition of
\(F\) give
\[
 \int_{t_*}^{t_c}t^{n-1}F(t)\,dt
 =\int_{\Omega_{t_c}\setminus\Omega_{t_*}}|\D(w^{1/p'})|^p\,d\mu
 \leq L^p\operatorname{Vol}(\Omega_{t_c}).
\]
This formula uses only the locally Lipschitz function \(w^{1/p'}\);
no inverse gradient or volume derivative is needed. The possible
cut locus of the distance function does not enter this coarea step.
It follows that
\[
\begin{aligned}
 \operatorname{Vol}(B_{\rho_0R_c}(x))
 &\geq\operatorname{Vol}(\Omega_{t_c})
 \geq\frac{F_\infty}{2nL^p}(t_c^n-t_*^n)\\
 &\geq\tfrac12(1-2^{-n})\vartheta^n\rho_\ell R_c^n.
\end{aligned}
\]
Here \(F_\infty=n\rho_\ell L^{p-n}\). The separation condition
also gives \(R_c>\ell\), so Bishop--Gromov comparison at \(x\)
yields \(\operatorname{Vol}(B_{R_c}(x))\leq\rho_\ell R_c^n\).
This proves \eqref{iii:coarea:contact-volume}.

For \(y\in B_{C_yR_c}(x)\), the ball \(B_{(C_y+1)R_c}(y)\) contains
\(B_{R_c}(x)\). Relative Bishop--Gromov at \(y\), followed by
\eqref{iii:coarea:contact-volume}, gives
\[
 \operatorname{Vol}(B_s(y))\geq
 \left(\frac{s}{(C_y+1)R_c}\right)^n
 \operatorname{Vol}(B_{R_c}(x))
 \geq\frac{(1-2^{-n})\vartheta^n}{2(C_y+1)^n}\rho_\ell s^n,
\]
which proves \eqref{iii:coarea:moving-volume}. If \(zR_c\geq\ell\),
Bishop--Gromov comparison at \(x\) gives
\(\operatorname{Vol}(B_{zR_c}(x))\leq\rho_\ell(zR_c)^n\). If
\(zR_c<\ell\), monotonicity of volume gives
\(\operatorname{Vol}(B_{zR_c}(x))\leq\operatorname{Vol}(B_\ell(x))
=\rho_\ell\ell^n\). The two cases prove
\eqref{iii:coarea:pole-volume}.
\end{proof}

\section{Estimates for \texorpdfstring{$E$}{E} and a contact argument}
\label{sec:III-contact}

We will use the preceding estimates to rule out a first contact of
\(w^{(p-1)/p}\) with \(\vartheta Lr\) at \(r=R_c\), for \(\vartheta\) in a
fixed subinterval of \((0,1)\). If \(f\leq1/h\), then
\[
 \pi=hf=\frac{|\D(w^{(p-1)/p})|^p}{L^p}
             +\frac{h}{w}\leq1.
\]
Under the contact and localization hypotheses below, if $F$ and $\mathcal J$
are close to \(F_\infty\) and \(\mathcal J_\infty\), the variation of
\(\mathcal J\) over the specified interval bounds a weighted integral of
\(|E|^2\). Poincaré's inequality then bounds the mean-square oscillation
of \(\pi\) on an interior ball. Together with the
small difference $L^pF-\mathcal J$, a lower bound for $F$ shows that $\pi$ is close
to one in average on an interior ball; the second
term in the expression for $\pi$ is small when $w^{(p-1)/p}$ is large
relative to \(h^{(p-1)/p}\). Applying the weak Harnack inequality on
overlapping balls extends the estimate for \(1-\pi\). We use that estimate
to bound the right-hand side of an equation and apply the weak Harnack
inequality again.
Under the stated hypotheses on the sublevel sets and ball volumes,
a contact at radius \(R_c\) about \(o\) is excluded if
\(w(o)^{(p-1)/p}/(LR_c)\) and the deviations of \(F\) and \(\mathcal J\)
from their reference values are sufficiently small. We use this in the proof of the local
sup--inf estimate.

\begin{lemma}
\label{iii:moment-stress}
Assume all the hypotheses of \cref{iii:coarea:scalar-current},
including the radial-comparison hypotheses of
\cref{iii:core:calibration} and the hypotheses at the beginning of
\cref{iii:coarea:section}: the same $x,h$, the bound $f\leq1/h$
on a neighborhood of $\overline{B_{R_c}(x)}$, the lower bound
\(w^{(p-1)/p}\geq k_*Lr\) for \(0<r<R_c\), and the cutoff \(\xi\)
and restriction on \(t_{\max}\) in \eqref{iii:coarea:allowed-levels}. Let
$0<a<b<k_*\rho_0$, with $bLR_c<t_{\max}$, and suppose that, for almost every
$t\in[aLR_c,bLR_c]$,
\[
 |\mathcal J(t)/\mathcal J_\infty-1|\leq \mathfrak d.
\]
Choose a smooth decreasing $\psi$, equal to one below $aLR_c$
and zero above $bLR_c$, with
$|\psi'|\leq C_{a,b}/(LR_c)$.
Then
\begin{equation}\label{iii:moment-stress-bound}
 \int\xi\psi(w^{(p-1)/p})w^{1-n}|E|^2 d\mu
 \leq C_{n,p,a,b}\rho_\ell
     L^{2p-\frac p{p-1}(n-1)}
     R_c^{n-\frac p{p-1}(n-1)}\mathfrak d.
\end{equation}
If $\operatorname{Vol}(B_{R_c}(x))\geq c_v\rho_\ell R_c^n$,
then on every measurable set \(S\subset B_{\rho_0R_c}(x)\) with
$w^{(p-1)/p}\leq aLR_c$, one has, with $\pi=hf$,
\begin{equation*}
 R_c^2\int_S|\D\pi|^2 d\mu
                  \leq C_{n,p,a,b,c_v}\mathfrak d\operatorname{Vol}(B_{R_c}(x)).
\end{equation*}
The set $S$ may contain the center of the ball.
\end{lemma}

\begin{proof}
The terms with \(\D\xi\) vanish because \(\psi(w^{(p-1)/p})=0\) on
the support of \(\D\xi\), by \eqref{iii:coarea:allowed-levels}. By the definition of $I(\psi)$
and the coercivity of $\operatorname{tr}(E^2)$, the left side of
\eqref{iii:moment-stress-bound} is at most
\(\frac{1+(p-1)^2}{2(p-1)}I(\psi)\).
The second integral in \eqref{iii:coarea:scalar-formula} is
nonpositive.
Coarea and distributional integration by parts therefore give
\[
\begin{aligned}
 I(\psi)&\leq
 -\left(\frac p{p-1}\right)^{2p-3}
             \int t^{n+1-p(n-1)/(p-1)}\psi'(t)\,d\mathcal J(t)\\
 &\leq C_{n,p,a,b}(LR_c)^{n-p(n-1)/(p-1)}
        [\mathcal J(bLR_c-)-\mathcal J(aLR_c+)].
\end{aligned}
\]
The endpoint limits are taken from within \((aLR_c,bLR_c)\).
They satisfy the assumed bounds on
$\mathcal J$, so the bracket is at most $2\mathfrak d \mathcal J_\infty$.
Substituting $\mathcal J_\infty=n\rho_\ell L^{2p-n}$ gives
\eqref{iii:moment-stress-bound}.

On $S$ the cutoff is one, and \eqref{iii:prelim:gradient} gives
\[
 |\D\pi|\leq nh|E|\frac{|\D w|}{w}
 =nh|E|\frac p{p-1}\frac{|\D(w^{(p-1)/p})|}{w^{(p-1)/p}}.
\]
Since \(|\D(w^{(p-1)/p})|\leq L\), it follows that
\[
 |\D\pi|^2\leq C_{n,p}h^2L^2
 w^{n-3+2/p}w^{1-n}|E|^2.
\]
The exponent \(n-3+2/p\) is positive for \(1<p<n\).
For \(n=2\) it equals \((2-p)/p\), and for \(n\geq3\) it is at least \(2/p\).
We may therefore use $w^{(p-1)/p}\leq aLR_c$ on $S$.
Multiplying \eqref{iii:moment-stress-bound} by this upper power gives
\[
 R_c^2\int_S|\D\pi|^2 d\mu
 \leq C_{n,p,a,b}h^2L^{2p}\rho_\ell R_c^n \mathfrak d.
\]
Since $hL^p=[n(p/(p-1))^{p-1}]^{-1}$ and
$\rho_\ell R_c^n\leq\operatorname{Vol}(B_{R_c}(x))/c_v$, this proves
the second assertion. The test \(\xi\psi(w^{(p-1)/p})\) is locally
Lipschitz with compact support, so it is admissible on all of the
solution domain by \cref{iii:prelim:current}.
\end{proof}

\begin{proposition}
\label{prop:III-finite-contact}
Fix $0<\vartheta_-\leq\vartheta_+<1$ and put
\[
 c_v=\tfrac12(1-2^{-n})(\vartheta_-/4)^n.
\]
Let $1<p<n$ and let $u$ be a positive weak solution of the critical
equation. Suppose that the equation and $f\leq1/h$, for some $h>0$,
hold on a neighborhood of $\overline{B_R(o)}$. In addition, assume
that the hypotheses of \cref{iii:core:calibration} hold with the same
center $x=o$ and the same $h$, for some $T>0$: explicitly, the
equation holds on $B_{8T}(o)$, $f\leq1/h$ on $B_{2T}(o)$, and,
with $L,\ell$ as below and
$\delta=(w(o)-h)^{(p-1)/p}/L$, one has $T\geq4\ell$ and
$0\leq\delta\leq\ell$. These comparison assumptions are used when
invoking the preceding level-set lemmas. They are verified separately
in the application in \cref{sec:III-local-sup-inf}.
In this proposition and its proof, write \(B_s=B_s(o)\) when the
center is omitted. Put
\[
\begin{aligned}
 L&=\left[n\left(\frac p{p-1}\right)^{p-1}h\right]^{-1/p},
 &\ell&=h^{\frac{p-1}p}/L,\\
 \rho_\ell&=\operatorname{Vol}(B_\ell(o))/\ell^n,
 &z&=w(o)^{(p-1)/p}/(LR).
\end{aligned}
\]
Assume $R>\ell$, $V_R=\operatorname{Vol}(B_R(o))\geq c_v\rho_\ell R^n$,
and that, for some $\vartheta\in[\vartheta_-,\vartheta_+]$ and
$y_c\in\partial B_R(o)$,
\[
 w^{(p-1)/p}\geq\vartheta Lr\quad(0<r<R),\qquad
 w(y_c)^{(p-1)/p}=\vartheta LR,
 \qquad r=d(o,\cdot).
\]
Choose the cutoff \(\xi\) equal to one on $B_{R/2}$ and
zero outside $B_{3R/4}$, and let
$F_\infty=n\rho_\ell L^{p-n}$ and $\mathcal J_\infty=L^pF_\infty$.
Put $\Gamma_*=(1-\vartheta_+^2)/2$ and $\mathfrak q=2N_0+2$.
In the preceding local estimates take
\[
 k_*=\vartheta_-,\qquad \rho_0=\tfrac12,\qquad
 \rho_1=\tfrac34,\qquad t_{\max}=\tfrac38\vartheta_-LR.
\]
Then $t_{\max}<k_*L\rho_0R$, as required by
\eqref{iii:coarea:allowed-levels}, so the tests vanish on the support
of \(\D\xi\).
For every sufficiently small $\eta>0$, one can choose
$0<\alpha_1<\alpha_2<t_{\max}/(LR)$, depending only on
$n,p,\vartheta_-,\vartheta_+,\eta$, with the following property.
Suppose that $F$ and $\mathcal J$ satisfy
\begin{equation*}
 \max\{|F(s)/F_\infty-1|,|\mathcal J(s)/\mathcal J_\infty-1|\}\leq \mathfrak d
 \quad\hbox{for almost every }\alpha_1LR<s<\alpha_2LR.
\end{equation*}
There is $z_{\rm geom}>0$, depending only on
$n,p,\vartheta_-,\vartheta_+,\eta$, such that if
$z\leq z_{\rm geom}$ and $\mathfrak d+z^{p/(p-1)}\leq1$, then
\begin{equation}\label{eq:III-finite-contact}
 \Gamma_*\leq C_*
  \left[z+\eta^{2n/\mathfrak q}
         +C_\eta(\mathfrak d+z^{p/(p-1)})^{\kappa_\eta}\right]^{\theta_L}.
\end{equation}
The constants $C_*,\theta_L>0$ are independent of $\eta$;
$C_\eta,\kappa_\eta>0$ may depend on it. Consequently a fixed
choice of $\eta$ gives the interval \([\alpha_1,\alpha_2]\)
and thresholds $z_*,\mathfrak d_*>0$, all depending only on
$n,p,\vartheta_-,\vartheta_+$, such that every contact for which the
above estimates on that interval hold satisfies
\begin{equation*}
 z>z_*\quad\hbox{or}\quad \mathfrak d>\mathfrak d_*.
\end{equation*}
\end{proposition}

\begin{proof}
\emph{Step 1: An estimate for $1-\pi$ on an interior ball.}
Put $\zeta=\Gamma_*/32$ and take
$0<\eta\leq\min\{1/64,\zeta/64,\vartheta_-/64\}$.
Set $a_1=\eta/8$. Let $d_{\rm PI}\geq1$ be a fixed dilation valid
for both the local $(1,1)$ and quadratic Poincar\'e inequalities.
For the Poincar\'e ball put
$s_0=a_1/(4\max\{d_{\rm PI},2\})$ and $a_0=\vartheta_-s_0/16$.
Choose $\alpha_1=\vartheta_-^2s_0/128$ and $\alpha_2=4a_1$.
By the definition of $f$,
\begin{equation}\label{iii:pressure-decomposition}
 \pi=hf=v+\frac{h}{w},\qquad
 v=|\D(w^{(p-1)/p})|^p/L^p.
\end{equation}
Thus $0<\pi\leq1$, $|\D(w^{(p-1)/p})|\leq L$, $\ell/R\leq z$, and
$w^{(p-1)/p}\leq LR(z+r/R)$.
Choose \(0<z_{\rm geom}\leq\min\{\eta,\alpha_1/2,a_1/4\}\) so small that
\[
 \left(\frac{z_{\rm geom}}{\vartheta_-a_0/2}\right)^{p/(p-1)}\leq1/8.
\]
The comparison assumptions in the proposition, the equation and
$f\leq1/h$ near $\overline{B_R(o)}$, and the lower bound
$w^{(p-1)/p}\geq\vartheta_-Lr$ supply the hypotheses of
\cref{iii:coarea:scalar-current,iii:moment-stress} with $R_c=R$ and
the above choices of $k_*,\rho_0,\rho_1,t_{\max}$. In particular,
$\alpha_1<3a_1<4a_1=\alpha_2<t_{\max}/(LR)$.
Choose a smooth nonincreasing cutoff \(\psi\) of the level variable,
equal to one for \(t\leq3a_1LR\) and zero for \(t\geq4a_1LR\), with
\(|\psi'|\leq C_\eta/(LR)\). Its derivative is supported where the
bounds for \(\mathcal J\) apply, and \(\psi(w^{(p-1)/p})=0\) on
\(\operatorname{supp}\D\xi\). The dilation of
\(\mathscr Q=B_{s_0R}(o)\) used in Poincar\'e's inequality lies in
\(B_{a_1R/4}(o)\), where
$w^{(p-1)/p}\leq a_1LR/2$. The preceding lemma gives
\begin{equation*}
 R^2\int_{B_{a_1R/4}(o)}|\D\pi|^2 d\mu\leq C_\eta \mathfrak d V_R.
\end{equation*}
If $m=\fint_{\mathscr Q}\pi d\mu$, normalized quadratic Poincar\'e
and Bishop comparison yield
\begin{equation}\label{iii:seed-variance}
 \fint_{\mathscr Q}(\pi-m)^2 d\mu\leq C_\eta \mathfrak d.
\end{equation}
We use the region \(\mathscr U\) between two levels of \(w^{(p-1)/p}\).
\[
 \beta_1=\vartheta_-s_0/8,\qquad
 \beta_2=\vartheta_-s_0/4,\qquad
 \mathscr U=\{\beta_1LR<w^{(p-1)/p}<\beta_2LR\}\cap B_{3R/4}(o).
\]
The radial lower bound places $\mathscr U$ in $B_{s_0R/4}(o)$,
and $[\beta_1LR,\beta_2LR]$ lies inside the interval on which $F$ and $\mathcal J$ are controlled.
It suffices to consider $\mathfrak d\leq1/2$, since the result for $\mathfrak d>1/2$
follows by increasing $C_\eta$. For almost every \(t\in[\beta_1LR,\beta_2LR]\),
$F\geq F_\infty/2$.
Coarea and \eqref{iii:coarea:exact-flux} give
\[
 \int_{\mathscr U}v d\mu
 =L^{-p}\int_{\beta_1LR}^{\beta_2LR}t^{n-1}F(t)\,dt
 \geq c_\eta\rho_\ell R^n.
\]
Since $v\leq\pi\leq1$ and $V_R\leq\rho_\ell R^n$, this proves
\begin{equation*}
 \operatorname{Vol}(\mathscr U)\geq c_\eta V_R,
 \qquad m\geq c_\eta>0.
\end{equation*}
Here the second inequality follows explicitly from
\(\int_{\mathscr Q}\pi\,d\mu\geq\int_{\mathscr U}v\,d\mu\geq c_\eta\rho_\ell R^n\)
and \(\operatorname{Vol}(\mathscr Q)\leq V_R\leq\rho_\ell R^n\).
Moreover \(\operatorname{Vol}(\mathscr Q)\geq\operatorname{Vol}(\mathscr U)
 \geq c_\eta V_R\). Hence Cauchy--Schwarz
and \eqref{iii:seed-variance} give
\[
 \fint_{\mathscr U}|\pi-m|\,d\mu
 \leq C_\eta\left(\fint_{\mathscr Q}(\pi-m)^2\,d\mu\right)^{1/2}.
\]
For almost every \(t\in[\beta_1LR,\beta_2LR]\),
\(0\leq L^pF(t)-\mathcal J(t)\leq2\mathfrak d\mathcal J_\infty\), so
\[
 \int_{\mathscr U}v(1-v) d\mu
 =L^{-2p}\int_{\beta_1LR}^{\beta_2LR}
                  t^{n-1}[L^pF(t)-\mathcal J(t)]\,dt
 \leq C_\eta \mathfrak d\rho_\ell R^n.
\]
On \(\mathscr U\), \(h/w\leq(z/\beta_1)^{p/(p-1)}\)
and \(\pi(1-\pi)\leq v(1-v)+h/w\). Since $V_R\geq c_v\rho_\ell R^n$,
\begin{equation*}
 \fint_{\mathscr U}\pi(1-\pi) d\mu
                       \leq C_\eta(\mathfrak d+z^{p/(p-1)}).
\end{equation*}
The map $s\mapsto s(1-s)$ is one-Lipschitz on $[0,1]$.
Using \eqref{iii:seed-variance} and $\operatorname{Vol}(\mathscr U)\geq c_\eta V_R$,
we obtain
\[
 m(1-m)\leq\fint_{\mathscr U}\pi(1-\pi) d\mu
                   +\fint_{\mathscr U}|\pi-m| d\mu
 \leq C_\eta(\sqrt{\mathfrak d}+z^{p/(p-1)}).
\]
Since $m\geq c_\eta$, we obtain
\begin{equation}\label{iii:seed-small-deficit}
 \fint_{\mathscr Q}(1-\pi) d\mu
                  \leq C_\eta(\sqrt{\mathfrak d}+z^{p/(p-1)}).
\end{equation}

\emph{Step 2. Extending the estimate for \(1-\pi\).}
Let
\[
 U_a=\{a_0R/2<r<(1-\zeta/8)R\},\qquad
 \mathscr D=U_a\cap\{\pi>\tfrac14\}.
\]
Since \(h=(L\ell)^{p/(p-1)}\), \(\ell/R\leq z\leq z_{\rm geom}\), and
\(w^{(p-1)/p}\geq\vartheta_-Lr\), we have \(h/w\leq1/8\)
on \(U_a\). By
\eqref{iii:pressure-decomposition}, \(8^{-1/p}\leq|\D(w^{(p-1)/p})|/L\leq1\)
on \(\mathscr D\), which therefore lies in the noncritical set.
Set \(\Psi=1-\max\{\pi,\tfrac14\}\) and
\(\omega=\frac{p}{p-1}(2-n)+\frac{p-2}{p-1}\). Define on \(U_a\)
\[
 \widetilde K=
 \begin{cases}
 (w^{(p-1)/p}/(LR))^\omega (|\D(w^{(p-1)/p})|/L)^{p-2}\mathcal A_w,
       & \text{on }\mathscr D,\\
 \Id,  & \text{on }U_a\setminus\mathscr D .
 \end{cases}
\]
On \(\mathscr D\), \(\vartheta_-Lr\leq w^{(p-1)/p}\leq LR(z+r/R)\),
with \(a_0R/2<r<R\). These bounds and the gradient bounds give
\(c_\eta\Id\leq\widetilde K\leq C_\eta\Id\) on \(U_a\), with
\(c_\eta\leq1\leq C_\eta\) and constants depending only on
\(n,p,\vartheta_-,\vartheta_+,\eta\). On \(\mathscr D\),
\(\widetilde K=K/[(p/(p-1))^{p-2}(LR)^\omega L^{p-2}]\). Hence
\eqref{iii:prelim:full-flux}, \eqref{iii:prelim:current-identity} and
\(\pi=hf\) give
\[
 \Div(\widetilde K\D\pi)
 =\frac{hn(p-1)w^{1-n}[\operatorname{tr}(E^2)+\operatorname{Ric}(W,W)]}
       {(p/(p-1))^{p-2}(LR)^\omega L^{p-2}}\geq0. \tag{*}
\]
We extend the inequality across \(\{\pi=\tfrac14\}\) using cutoffs. Let \(\tau_\varepsilon\in C^1(\mathbb R)\) be
nondecreasing, equal to \(0\) on \((-\infty,\tfrac14+\varepsilon]\), and
equal to \(1\) on \([\tfrac14+2\varepsilon,\infty)\). For every
nonnegative \(\varphi\in C_0^\infty(U_a)\), the function
\(\varphi\tau_\varepsilon(\pi)\) is continuous and belongs to
\(W^{1,2}\) by the chain rule. Its support lies in the compact set
\(\operatorname{supp}\varphi\cap\{\pi\geq\tfrac14+\varepsilon\}
\subset\mathscr D\).
Approximate it by nonnegative smooth functions with common compact
support in \(\mathscr D\), uniformly and in \(W^{1,2}\), as in
\cref{iii:prelim:current}. The right-hand side of (*) is locally
integrable, and \(\widetilde K\D\pi\) is locally in \(L^2\) on
\(\mathscr D\). These convergences justify the test in (*).
The chain rule then gives
\[
 -\int_{\mathscr D}\tau_\varepsilon(\pi)
       \langle\widetilde K\D\pi,\D\varphi\rangle
 \geq\int_{\mathscr D}\varphi\tau_\varepsilon'(\pi)
       \langle\widetilde K\D\pi,\D\pi\rangle\geq0.
\]
As \(\varepsilon\downarrow0\), the cutoff tends to one on
\(\mathscr D\), and \(|\widetilde K\D\pi|\leq C_\eta|\D\pi|\) there.
Since \(\D\Psi=-\mathbf1_{\mathscr D}\D\pi\) almost everywhere on
\(U_a\), dominated convergence gives
\[
 \int_{U_a}\langle\widetilde K\D\Psi,\D\varphi\rangle\,d\mu
 =-\int_{\mathscr D}\langle\widetilde K\D\pi,\D\varphi\rangle\,d\mu\geq0.
\]
Thus \(\Div(\widetilde K\D\Psi)\leq0\) in distributions on \(U_a\),
including across \(\{\pi=\tfrac14\}\).
Since \(0\leq\pi\leq1\),
\[
 0\leq\Psi\leq1,\qquad \Psi\leq1-\pi\leq2\Psi. \tag{**}
\]

Fix an arbitrary \(y\) with \(\eta R\leq r(y)<(1-\zeta/4)R\) and
follow a unit-speed minimizing segment \(\gamma\) from \(o\) to \(y\).
Set $y_0=\gamma(s_0R/2)$ and choose
\[
b_0=\tfrac12\min\{(s_0-a_0)/32,(\eta-a_0/2)/8,\zeta/64\}.
\]
Then \(B_{8b_0R}(y_0)\subset\mathscr Q\), and every enlarged ball
used below remains in the annulus \(U_a\),
\(a_0R/2<r<(1-\zeta/8)R\).
Relative Bishop comparison gives
$\operatorname{Vol}(B_{sR}(q))\geq(s/2)^nV_R$ for $q\in B_R(o)$
and $0<s\leq2$.
With \(B_{2b_0R}(y_0)\subset\mathscr Q\), this comparison and
\(\operatorname{Vol}(\mathscr Q)\leq V_R\) give the volume ratio
\(\operatorname{Vol}(\mathscr Q)/\operatorname{Vol}(B_{2b_0R}(y_0))\leq C_{n,b_0}\).
Using this ratio in \eqref{iii:seed-small-deficit} and
\(\Psi\leq1-\pi\), we obtain
\[
 \fint_{B_{2b_0R}(y_0)}\Psi d\mu
          \leq C_\eta(\sqrt{\mathfrak d}+z^{p/(p-1)}).
\]
Divide the segment from \(y_0\) to \(y\) into
\(N=\lceil2/b_0\rceil+3\) equal pieces with endpoints
\(q_0=y_0,\ldots,q_N=y\). Since the segment has length at most \(R\),
successive centers are at distance at most \(b_0R/2\).
Apply the homogeneous weak Harnack inequality to \(\Psi\) at these
centers with radius \(b_0R\). The number of steps depends only on
\(n,\vartheta_-,\vartheta_+,\eta\). More precisely,
\[
 B_{b_0R}(q_{j+1})\subset B_{2b_0R}(q_j),\qquad
 B_{2b_0R}(q_j)\subset B_{(5/2)b_0R}(q_{j+1}),\qquad
 \frac{\Vol B_{2b_0R}(q_j)}{\Vol B_{b_0R}(q_{j+1})}\le C_n.
\]
The choice of \(b_0\) keeps every \(B_{4b_0R}(q_j)\) inside \(U_a\), so
the same ellipticity constants apply at every step.
Let \(0<\sigma_0\leq1\) be the local weak-Harnack exponent; it depends
only on \(n,p,\vartheta_-,\vartheta_+,\eta\). Set
\[
 P_j=\left(\fint_{B_{2b_0R}(q_j)}\Psi^{\sigma_0}\,d\mu\right)^{1/\sigma_0}.
\]
The first ball has \(P_0\leq C_\eta(\sqrt{\mathfrak d}+z^{p/(p-1)})\).
Indeed, Jensen's inequality for \(0<\sigma_0\leq1\) gives
\[
\left(\fint\Psi^{\sigma_0}\right)^{1/\sigma_0}
\leq\fint\Psi
\]
for the normalized integral, so the preceding \(L^1\) estimate controls
$P_0$. Weak Harnack gives
\(P_{j+1}\leq C_\eta\inf_{B_{b_0R}(q_{j+1})}\Psi\).
The inner ball is contained in the preceding averaging ball, so volume
comparison and \(0\leq\Psi\leq1\) give
\[
\inf_{B_{b_0R}(q_{j+1})}\Psi\leq
C_\eta\fint_{B_{2b_0R}(q_j)}\Psi
\leq C_\eta\fint_{B_{2b_0R}(q_j)}\Psi^{\sigma_0}
=C_\eta P_j^{\sigma_0}.
\]
After \(N\) steps,
\[
 \left(\fint_{B_{2b_0R}(q_N)}\Psi^s\,d\mu\right)^{1/s}
 \leq C_{\eta,s}
 \bigl(\sqrt{\mathfrak d}+z^{p/(p-1)}\bigr)^{\sigma_0^{N+1}/s}
\qquad(s\geq1),
\]
where \(0\leq\Psi\leq1\) and \(s\geq1\geq\sigma_0\), so
\(\Psi^s\leq\Psi^{\sigma_0}\) was used.
Since \(q_N=y\) and \(y\) was arbitrary, the estimate holds on
\(B_{2b_0R}(y)\) for every such \(y\). The choice of \(b_0\) keeps
\(B_{4b_0R}(y)\) inside \(U_a\), including at both edges of the annulus.
Choose a maximal \(b_0R\)-separated set of centers in the annulus.
Their \(b_0R\)-balls cover it, and relative volume comparison bounds
the number of centers by a constant depending only on \(n\) and \(b_0\).
Applying the preceding bound at each center, using
\(\operatorname{Vol}(B_{2b_0R}(y))\leq V_R\), and summing the
resulting finite collection gives, for $s\geq1$,
\begin{equation}\label{iii:pressure-propagation}
 \left(\frac1{V_R}\int_{\eta R<r<(1-\zeta/4)R}
               (1-\pi)^s d\mu\right)^{1/s}
 \leq C_{\eta,s}(\mathfrak d+z^{p/(p-1)})^{\sigma_0^{N+1}/(2s)}.
\end{equation}
Here $\sqrt{\mathfrak d}+z^{p/(p-1)}\leq2(\mathfrak d+z^{p/(p-1)})^{1/2}$ was used.
The constants are independent of $y$.

\emph{Step 3: Estimates for $1-\pi$ and $G$.}
On $B_R(o)$, define the vector field
\[
 G=\frac{w^{(p-1)/p}}{L^p}
        [A_p\bigl(\D(w^{(p-1)/p})\bigr)-L^{p-2}\D(w^{(p-1)/p})].
\]
Equation \eqref{iii:coarea:inverse-equation} and
the weak product rule give
\begin{equation}\label{iii:full-laplacian}
 \Delta_g\left(\frac{w^{2(p-1)/p}}{2L^2}\right)=n\pi-\Div_gG.
\end{equation}
The term involving \(1/w\) has coefficient
$(p/(p-1))^{1-p}/L^p=nh$ and is therefore included in $n\pi$. Since \(w>0\), the
weak product rule applies also at the center and at critical points.

The scalar function $|s^{p-1}-s|/(1-s^p)$ is bounded on $[0,1)$.
Using \eqref{iii:pressure-decomposition}, we obtain
\[
 |G|/R\leq C_p(z+r/R)\quad\hbox{on }B_R,
 \qquad
 |G|/R\leq C_p[1-\pi+C_\eta z^{p/(p-1)}]
                     \quad(\eta R\leq r<R).
\]
Put
\[
 \mathfrak e=
 \left(\frac1{V_R}\int_{B_{(1-\zeta/4)R}}[n(1-\pi)]^{\mathfrak q/2} d\mu\right)^{2/\mathfrak q}
 +\frac1R\left(\frac1{V_R}\int_{B_{(1-\zeta/4)R}}
                                     |G|^{\mathfrak q} d\mu\right)^{1/\mathfrak q}.
\]
Since $z\leq\eta$ and $\ell/R\leq z$, Bishop comparison at
$o$ gives $\operatorname{Vol}(B_{\eta R})\leq\rho_\ell(\eta R)^n$.
Combining this with $V_R\geq c_v\rho_\ell R^n$ gives
$\operatorname{Vol}(B_{\eta R})/V_R\leq\eta^n/c_v$.
On this small ball $n(1-\pi)\leq n$ and
$|G|/R\leq C_p(z+\eta)$.
On its complement use \eqref{iii:pressure-propagation} with
$s=\mathfrak q/2,\mathfrak q$. As $\mathfrak q>N_0$ and $\mathfrak d+z^{p/(p-1)}\leq1$, these estimates give
\begin{equation}\label{iii:whole-forcing}
 \mathfrak e\leq C[z+\eta^{2n/\mathfrak q}]
              +C_\eta(\mathfrak d+z^{p/(p-1)})^{\kappa_\eta},
 \qquad\kappa_\eta=\sigma_0^{N+1}/(2\mathfrak q)>0.
\end{equation}
Since \(\sigma_0\) and \(N\) may depend on \(\eta\), so may
\(\kappa_\eta\), in addition to the fixed parameters
\(n,p,\vartheta_-,\vartheta_+\). The constant \(C\) is independent of
\(\eta\).

\emph{Step 4. Comparison at the contact point.}
Set
\[
 \mathscr V=\frac{r^2}{2}-\frac{w^{2(p-1)/p}}{2L^2}
                 +R^2\left(z+\frac{z^2}{2}\right).
\]
Since $z\leq\eta\leq1$ and $w^{(p-1)/p}/L\leq r+zR$,
\(0\leq zR(R-r)\leq\mathscr V\leq2R^2\) and
\(\mathscr V(o)=zR^2\). Using \(|\D r|\leq1\) almost everywhere gives
\(|\D\mathscr V|\leq2r+zR\leq3R\) almost everywhere.
By \eqref{iii:core:radial-measures} with center \(o\),
\(\Delta_g(r^2/2)=n\,d\mu-r\mathcal D_o\leq n\,d\mu\)
on \(B_R(o)\), including at \(o\). Together with
\eqref{iii:full-laplacian}, this gives
\[
 \Delta_g\mathscr V\leq n(1-\pi)+\Div_gG
\]
in distributions on \(B_R(o)\). On a minimizing geodesic from \(o\) to \(y_c\),
choose the point \(y_*\) at distance \((1-\zeta)R\) from \(o\).
Apply weak Harnack on balls of radius \(b_LR\), with \(b_L=\zeta/64\),
along the segment from \(o\) to \(y_*\). The balls of radius \(4b_LR\)
with these centers are contained in \(B_{(1-\zeta/4)R}(o)\),
and at most \(\lceil2/b_L\rceil+3\) steps
are required. The inhomogeneous weak Harnack estimate bounds
the terms involving \(1-\pi\) and \(G\) on each ball by
\(C_{n,\zeta}R^2\mathfrak e\). Relative
Bishop comparison gives
\(\operatorname{Vol}(B_{4b_LR}(y))\geq c_{n,\zeta}V_R\) for every
ball in the sequence \(B_{4b_LR}(y)\subset B_{(1-\zeta/4)R}\); comparing the local
normalized integrals with the global ones therefore gives, for every
ball in the sequence,
\[
 n(b_LR)^2\|1-\pi\|_{L^{\mathfrak q/2},{\rm avg}(B_{4b_LR}(y))}
 +b_LR\|G\|_{L^{\mathfrak q},{\rm avg}(B_{4b_LR}(y))}
 \leq C_{n,\zeta}R^2\mathfrak e .
\]
Let \(0<\sigma_L\leq1\) be the local exponent in
\cref{lem:III-elliptic} for the identity coefficient. Set
\(N_L=\lceil2/b_L\rceil+4\), which depends only on \(n,\zeta\). Then
\[
 \left(\fint_{B_{2b_LR}(y_*)}(\mathscr V/R^2)^{\sigma_L} d\mu\right)^{1/\sigma_L}
 \leq C(z+\mathfrak e)^{\sigma_L^{N_L}}.
\]
Indeed, if \(\widetilde P_j\) denotes the local \(L^{\sigma_L}\) mean
of \(\mathscr V/R^2\) along the chain, the local inhomogeneous weak
Harnack inequality gives
\(\widetilde P_{j+1}\leq C(\widetilde P_j^{\sigma_L}+\mathfrak e)\).
More explicitly, the next
infimum ball is contained in the preceding averaging ball, and
\(0\leq \mathscr V/R^2\leq2\) implies
\(\inf_{\rm next}(\mathscr V/R^2)\leq C \widetilde P_j^{\sigma_L}\);
the terms controlled by \eqref{iii:whole-forcing} contribute \(C\mathfrak e\). Apply the inhomogeneous weak-Harnack estimate also to the first
ball centered at $o$. Its inner ball contains $o$, so
\(\inf_{B_{b_LR}(o)}\mathscr V\leq \mathscr V(o)=zR^2\); hence the first mean satisfies
\(\widetilde P_0\leq C(z+\mathfrak e)\). Since the chain has at most
\(N_L\) balls, iteration gives the displayed estimate for
\(z+\mathfrak e\leq1\), after enlarging \(C\). When
\(z+\mathfrak e>1\), the same estimate follows from
\(0\leq\mathscr V/R^2\leq2\).
If \(\mathscr V(y_*)>0\), the Lipschitz bound gives
\(\mathscr V\geq\mathscr V(y_*)/2\) on
\(B_{\min\{b_L,\mathscr V(y_*)/(8R^2)\}R}(y_*)\).
Relative Bishop comparison therefore bounds the last mean from
below by \(c_{n,\zeta}(\mathscr V(y_*)/R^2)^{1+n/\sigma_L}\).
With \(\theta_L=\sigma_L^{N_L+1}/(n+\sigma_L)\) this proves
\[
 \mathscr V(y_*)/R^2\leq C(z+\mathfrak e)^{\theta_L}.
\]
At contact,
\[
 \frac{\mathscr V(y_c)}{R^2}
 =\frac{1-\vartheta^2}{2}+z+\frac{z^2}{2}\geq\Gamma_*.
\]
The remaining segment has length $\zeta R$, so the Lipschitz bound gives
\(\mathscr V(y_*)/R^2\geq\Gamma_*-4\zeta\geq\Gamma_*/2\).
This and \eqref{iii:whole-forcing} prove
\eqref{eq:III-finite-contact}, after increasing the fixed constants.

Choose $\eta$ so small that the right side of
\eqref{eq:III-finite-contact}, with $z=\mathfrak d=0$, is less than
$\Gamma_*/4$. By continuity of the right-hand side, choose
$0<z_*\leq z_{\rm geom}$ and $0<\mathfrak d_*\leq1/2$ so that
$\mathfrak d_*+z_*^{p/(p-1)}\leq1$ and
\[
C_*\left[z_*+\eta^{2n/\mathfrak q}
       +C_\eta(\mathfrak d_*+z_*^{p/(p-1)})^{\kappa_\eta}\right]^{\theta_L}
<\Gamma_*/2.
\]
The right-hand side of \eqref{eq:III-finite-contact} is monotone in
$z$ and $\mathfrak d$. Hence a contact with $z\leq z_*$ and $\mathfrak d\leq \mathfrak d_*$
would imply $\Gamma_*\leq\Gamma_*/2$, which is impossible. Every
contact therefore satisfies the alternative
\[
 z>z_*\quad\hbox{or}\quad \mathfrak d>\mathfrak d_*.
\]
\end{proof}

\section{Proof of the main theorems}
\label{sec:III-local-sup-inf}
We first choose a point at which the estimate for $f$ and the
radial comparison can be applied. We then prove the local estimate
and use the integral identities to obtain the rigidity theorem.

\begin{proposition}
\label{prop:III-selection}
Let $n\geq2$, $1<p<n$ and $D>0$. Suppose that $M$ is complete and
noncompact, with $\Ric\geq0$, and that $u$ is a positive
weak solution of the critical equation on $B_{3D}(o)$. The pointwise
values below refer to the continuous representative supplied by
\cref{iii:prelim:solution-regularity}. Set
\[
 h_*=\max_{\overline B_D(o)}u,\qquad
 m_*=\min_{\overline B_{2D}(o)}u,\qquad
 \Pi=D^{n-p}h_*m_*^{p-1}.
\]
Fix \(\mathfrak K>\kappa_0=(n\left(\frac{n-p}{p-1}\right)^{p-1})^{\frac{n-p}{p(p-1)}}\) and $s\geq1$.
There are positive exponents $\gamma,\nu,\theta$, depending only on
$n,p$, and a threshold $\Pi_0=\Pi_0(n,p,\mathfrak K,s)$ such that, if
$\Pi>\Pi_0$,
there exist a point \(x\), positive parameters \(A,R,h,\ell,T\),
and a first contact radius \(R_c\), with the following properties.
As in \cref{iii:core:calibration}, $L=[n(p/(p-1))^{p-1}h]^{-1/p}$
and $\ell=h^{(p-1)/p}/L$.
The equation holds on $B_{4R}(x)$ and, with
$w_{\max}=\left(\frac{n-p}{p}\right)^{(p-1)/p}m_*^{-p/(n-p)}$,
we have $A\leq w\leq w_{\max}$ there. Moreover,
 \begin{align}
 f&\leq 1/h\quad\hbox{on }B_{R/4}(x),&
 1-C\Pi^{-\nu}\leq\frac{h}{w(x)}&\leq1,
 \notag\\
 \epsilon&\leq C\Pi^{-\theta},&
 s\ell<R_c&\leq C_{\mathfrak K}R\Pi^{-\gamma},
 \label{iii:selection:core-contact}
\end{align}
Here \(\epsilon\) is the error in
 \cref{iii:core:calibration}, with \(T=R/16\).
Writing \(r=d(x,\cdot)\), contact means
\[
 r^{\frac{n-p}{p-1}} u<\mathfrak K\,u(x)^{-1/(p-1)}\quad(0<r<R_c),\qquad
 R_c^{\frac{n-p}{p-1}} u(y_c)=\mathfrak K\,u(x)^{-1/(p-1)}
\]
at a point \(y_c\) with \(d(x,y_c)=R_c\). For each prescribed fixed
ball-dilation factor, the corresponding enlargement of $B_{R_c}(x)$
is contained in $B_{R/4}(x)$ after increasing the threshold for $\Pi$;
the threshold may depend on that factor.
\end{proposition}

\begin{proof}
With $\varepsilon\in(0,1)$ from \cref{iii:pressure:lowband}, choose
\[
 \gamma=\frac{1}{2(n-p)},\qquad \nu=\gamma \varepsilon,\qquad
 \theta=\min\left\{\frac{\nu(p-1)}p,
       \frac{n-p}{p(p-1)}\left(\gamma+\frac{p-1}{n-p}\right)\right\}>0.
\]
These exponents depend only on $n,p$; since $\varepsilon<1<p$, the two error
terms below are both bounded by a multiple of $\Pi^{-\nu}$.

Choose a Lipschitz cutoff \(0\leq\psi\leq1\) equal to one on \(B_{2D}(o)\),
compactly supported in \(B_{3D}(o)\), with \(|\nabla\psi|\leq C/D\).
Since \(u\) is positive and \(C^1\) on the support, the chain rule and
compactly supported smooth approximation justify the test \(\psi^p/u^{p-1}\).
Young's inequality gives
\[
 \left\langle A_p(\nabla u),\nabla\bigl(\psi^p/u^{p-1}\bigr)\right\rangle
 \leq p\left(\frac{\psi|\nabla u|}{u}\right)^{p-1}|\nabla\psi|
       -(p-1)\left(\frac{\psi|\nabla u|}{u}\right)^p
 \leq |\nabla\psi|^p .
\]
By the weak equation and \(u\geq m_*\) on \(B_{2D}(o)\),
\begin{equation}\label{iii:prelim:picone}
 m_*^{\frac{p^2}{n-p}}\operatorname{Vol}(B_{2D}(o))
 \leq \int u^{p^*-p}\psi^p\,d\mu
 \leq \int|\nabla\psi|^p\,d\mu
 \leq CD^{-p}\operatorname{Vol}(B_{3D}(o)).
\end{equation}
By relative doubling, \(m_*\leq CD^{-\frac{n-p}p}\), whence
\(h_*D^{\frac{n-p}p}\geq c\Pi\). Choose \(y\in\overline B_D(o)\) with
\(u(y)=h_*\), and maximize
\[
 u(z)[D/2-d(y,z)]^{n-p}
\]
on \(\overline B_{D/2}(y)\). The maximum lies in the interior.
Denote its location by \(x\) and set \(r=d(x,\cdot)\) and
\(t=D/2-d(y,x)>0\). Recall that
\(w(x)=\left(\frac{n-p}p\right)^{(p-1)/p}u(x)^{-\frac p{n-p}}\). Then
\[
 u(x)t^{n-p}\geq h_*(D/2)^{n-p},\qquad u(x)\geq h_*.
\]
For \(0<\eta<1/2\), maximality and the Lipschitz bound for
the distance function give
\[
 m_*\leq u\leq u(x)(1-\eta)^{-(n-p)}
                 \quad\hbox{on }\overline B_{\eta t}(x).
\]
This whole closed ball is strictly inside \(B_{D/2}(y)\subset B_{2D}(o)\).

Set
\[
\begin{aligned}
 \eta&=\Pi^{-\gamma},& R&=\eta t/4,& A&=w(x)(1-\eta)^p,\\
 T_0&=(u(x)/m_*)^{\frac{p-1}{n-p}},&
 w_{\max}&=\left(\frac{n-p}p\right)^{(p-1)/p}m_*^{-\frac p{n-p}}.
\end{aligned}
\]
The equation holds on $B_{4R}(x)$, where $A\leq w\leq w_{\max}$.
Moreover,
\begin{equation}\label{iii:selection:ratios}
 T_0\geq c\Pi^{\frac{p-1}{n-p}},\qquad
 \frac{R}{AT_0}\geq c\Pi^\gamma,\qquad
 \frac{R}{A}\geq c\Pi^{\gamma+\frac{p-1}{n-p}},\qquad
 \frac{w_{\max}}{A}=T_0^{\frac p{p-1}}(1-\eta)^{-p}.
\end{equation}
Indeed
\[
\begin{aligned}
 \frac{R}{w(x) T_0}
 &=\left(\frac{n-p}p\right)^{-(p-1)/p}\frac{\eta t}{4}
   u(x)^{1/(n-p)}m_*^{(p-1)/(n-p)}\\
 &\geq \left(\frac{n-p}p\right)^{-(p-1)/p}\frac{\eta}{8}\Pi^{1/(n-p)}
  =\frac{\left(\frac{n-p}p\right)^{-(p-1)/p}}{8}\Pi^\gamma,
\end{aligned}
\]
and \(A\leq w(x)\). The other lower bound uses \(u(x)/m_*\geq c\Pi\).

For sufficiently large \(\Pi\), we have \(R\geq4A\).
Apply \cref{iii:pressure:finitecap} with
\(\kappa=\tfrac{1}{2}\min(\frac{n-p}p,p-1,\varepsilon(p-1)/p)\). After multiplication by
\(A\), its two error terms satisfy
\[
 Aw_{\max}^{p-1}R^{-p}\leq C\Pi^{-p\gamma},\qquad
 A^{\varepsilon-\kappa}R^{-\varepsilon}w_{\max}^{\kappa}
 \leq C\Pi^{-\varepsilon\gamma}T_0^{\frac p{p-1}\kappa-\varepsilon}\leq C\Pi^{-\varepsilon\gamma}.
\]
Here \(T_0\geq1\). Therefore
\[
 f\leq\frac{1}{h}\quad\hbox{on }B_{R/4}(x),\qquad
 h=\frac{A}{1+C\Pi^{-\nu}}\leq A\leq w(x) .
\]
Since \(\varepsilon<1<p\), we have \(\nu<\gamma\). Combining the
definition of \(A\) with the preceding estimate yields
\[
 0\leq w(x)/h-1\leq C\Pi^{-\nu}.
\]
For the bound just obtained, define
\[
\begin{aligned}
 L&=\left[n\left(\frac p{p-1}\right)^{p-1}h\right]^{-1/p},\\
 \ell&=h^{\frac{p-1}p}/L=n^{1/p}\left(\frac p{p-1}\right)^{(p-1)/p}h,
 &\delta&=(w(x)-h)^{\frac{p-1}p}/L.
\end{aligned}
\]
Thus
\(\delta/\ell=(w(x)/h-1)^{\frac{p-1}p}\leq C\Pi^{-\nu(p-1)/p}\).
Take \(T=R/16\). The bound \(f\leq1/h\) holds on
\(B_{2T}(x)=B_{R/8}(x)\), and the equation holds on
\(B_{8T}(x)=B_{R/2}(x)\). By increasing \(\Pi\), we may arrange
\(T\geq4\ell\), \(\delta\leq\ell\), and
\(2s\ell<T\) for every prescribed fixed \(s\).
Proposition~\ref{iii:core:calibration} then gives
\[
 \epsilon
 \leq C\left[\Pi^{-\nu(p-1)/p}
 +\Pi^{-(\frac{n-p}{p(p-1)})(\gamma+\frac{p-1}{n-p})}\right]
 \leq C\Pi^{-\theta}.
\]
Both exponents are positive; the second is \((2p-1)/(2p(p-1))\).

The radial function \(V(r)\) from \eqref{iii:core:physical-constants} satisfies
\[
 r^{\frac{n-p}{p-1}} V(r)\leq\kappa_0(h/w(x))^{\frac{n-p}{p(p-1)}}u(x)^{-1/(p-1)}
     \leq\kappa_0u(x)^{-1/(p-1)}.
\]
By \cref{iii:core:values},
\(|u-V(r)|\leq C_sh^{-\frac{n-p}p}\epsilon^{1/(n+1)}\) on \(B_{s\ell}(x)\).
Multiplying by \(r^{\frac{n-p}{p-1}}\leq(s\ell)^{\frac{n-p}{p-1}}\) and using
\(\ell^{\frac{n-p}{p-1}} h^{-\frac{n-p}p}\leq Cu(x)^{-1/(p-1)}\), we obtain
\[
 r^{\frac{n-p}{p-1}} u\leq u(x)^{-1/(p-1)}
       [\kappa_0+C_s\epsilon^{1/(n+1)}]
                 \quad\hbox{on }B_{s\ell}(x).
\]
Since \(\mathfrak K>\kappa_0\), the right side is less than \(\mathfrak K\,u(x)^{-1/(p-1)}\)
when \(\Pi\) is sufficiently large.

By completeness and noncompactness, Hopf--Rinow and a diagonal limit
of minimizing segments provide a unit-speed geodesic ray from \(x\).
Choose such a ray and put
\(r_m=(\mathfrak K\,u(x)^{-1/(p-1)}/m_*)^{\frac{p-1}{n-p}}\). Then
\(r_m^{\frac{n-p}{p-1}} m_*=\mathfrak K\,u(x)^{-1/(p-1)}\), while
\eqref{iii:selection:ratios} gives
\(r_m/R\leq C_{\mathfrak K}\Pi^{-\gamma}\). Since \(R=\eta t/4\),
for large \(\Pi\) one has \(2r_m<\eta t\), so the point on the
chosen ray at distance \(2r_m\) lies in \(B_{\eta t}(x)\subset B_{2D}(o)\),
where the lower bound \(u\geq m_*\) holds. At that point,
\(r^{\frac{n-p}{p-1}} u\geq2^{\frac{n-p}{p-1}} \mathfrak K\,u(x)^{-1/(p-1)}>\mathfrak K\,u(x)^{-1/(p-1)}\). Continuity therefore
gives contact. The contact set in \(\overline B_{2r_m}(x)\) is
compact, so its least radius \(R_c\) is attained. The preceding
comparison excludes \(R_c\leq s\ell\). Along a minimizing
segment from \(x\), any value at least \(\mathfrak K\,u(x)^{-1/(p-1)}\) crosses that
level. Thus \(r^{\frac{n-p}{p-1}} u<\mathfrak K\,u(x)^{-1/(p-1)}\) throughout \(0<r<R_c\), proving
\eqref{iii:selection:core-contact}. The upper bound for $R_c$ also gives the final assertion.
\end{proof}

\begin{proof}[Proof of  \cref{thm:t2}]
Using the positive continuous representative of \(u\), put
\[
 \Pi=D^{n-p}\left(\max_{\overline{B_D(o)}}u\right)
             \left(\min_{\overline{B_{2D}(o)}}u\right)^{p-1}.
\] We fix the contact parameters, the permitted deviations of \(F\) and
\(\mathcal J\), and the radii used in the comparison before choosing
an upper bound for \(\Pi\).

With $\kappa_0$ as in  \cref{prop:III-selection}, put
\[
 \mathfrak K=2\kappa_0,\qquad\vartheta_+=2^{-\frac{p-1}{n-p}},\qquad
 \vartheta_-=2^{-1/p}\vartheta_+.
\]
Fix the interval \([\alpha_1,\alpha_2]\) and thresholds
$z_*,\mathfrak d_*$ supplied together by \cref{prop:III-finite-contact}
for this choice of \(\vartheta_-,\vartheta_+\). They depend only on \(n,p\)
and satisfy \(0<\alpha_1<\alpha_2<3\vartheta_-/8\).

Set \(\mathfrak d_0=\min\{\mathfrak d_*/2,1/4\}\).
Choose \(A_*\geq1\) large enough that, with
\[
 s_-=2(A_*+2),\qquad s_+=2s_-,
\]
one has
\[
 3C_{\mathfrak K} A_*^{-\frac p{p-1}}\leq \mathfrak d_0/4,\qquad
 C_{n,p}s_-^{-\frac p{p-1}}\leq \mathfrak d_0/4.
\]
Here \(C_{\mathfrak K}\) is the constant in \eqref{iii:coarea:source-band},
enlarged if necessary to control the error in \eqref{iii:core:source-charge}
used in Lemma~\ref{iii:core:seed}. Choose
\(A_s>(s_++2)/\vartheta_-\). The constants in that lemma are now
fixed. For \(\epsilon>0\), let \(\mathfrak d\) be given by
\eqref{eq:combined-level-error} with \(k_*=\vartheta_-\),
and \(d_F\) as in \eqref{iii:coarea:source-band}. Next choose a bound
for \(\epsilon\) so that its contributions to
\(\mathfrak d\) are small.
Take \(\epsilon_0>0\) small enough for Lemma~\ref{iii:core:seed} and so that
\[
 3C_{\mathfrak K}\epsilon_0 A_*^{p(n-p)/(p-1)}\leq \mathfrak d_0/4,\qquad
 C_{n,p,\vartheta_-,A_s}\epsilon_0^{1/(n+1)}\leq \mathfrak d_0/4,
\]
Together with the choice of \(A_*\), these bounds ensure that the
relative error in \eqref{iii:core:source-charge} at \(s=A_*\) is at
most \(1/4\) for every admissible center and scale with
\(0<\epsilon\leq\epsilon_0\). They also give \(d_F\leq1/2\).

Choose \(s_{\rm sep}>1\) larger than each of the numbers in the list
below. We use these bounds to check the hypotheses on the balls and
sublevel sets.
\begin{equation*}
 \frac{2^{\frac{p-1}p}}{z_*},\quad
 \frac{A_*+2^{\frac{p-1}p}}{\alpha_1},\quad
 \frac{s_+}{\alpha_1},\quad
 \frac{8(A_*+2^{\frac{p-1}p})}{\vartheta_-},\quad
  \frac{8s_+}{3\vartheta_-},\quad
  \frac{8A_s}{3\vartheta_-},\quad A_*,\quad A_s.
\end{equation*}
The inequalities are strict, and all constants chosen above depend
only on $n,p$.

Apply Proposition~\ref{prop:III-selection} with \(\mathfrak K\) and
\(s=s_{\rm sep}\). For sufficiently large \(\Pi\), it gives
a point \(x\), a radius \(R\),
\(h\leq w(x)\), and a first contact radius \(R_c\) with contact
point \(y_c\). Use $L,\ell$ as defined in
\cref{prop:III-selection}, and put
\[
 \delta=(w(x)-h)^{\frac{p-1}p}/L,\qquad T=R/16.
\]
We have $f\leq1/h$ on $B_{R/4}(x)$, and the equation holds
on $B_{4R}(x)$. Moreover,
\begin{equation*}
 \frac{h}{w(x)}\in[1/2,1],\qquad
 \frac{\delta}{\ell}\leq C\Pi^{-\nu(p-1)/p},\qquad
 \epsilon\leq C\Pi^{-\theta},\qquad
 s_{\rm sep}\ell<R_c\leq C_{\mathfrak K}R\Pi^{-\gamma},
\end{equation*}
where $\nu,\theta,\gamma>0$ depend only on $n,p$.
Thus the comparison hypotheses hold on
$B_{2T}(x)=B_{R/8}(x)$ and $B_{8T}(x)=B_{R/2}(x)$. Choose
\(\Pi_*\geq\Pi_0(n,p,\mathfrak K,s_{\rm sep})\) sufficiently large
to meet the preceding large-\(\Pi\) requirements and so that whenever
\(\Pi>\Pi_*\), one has \(\delta\leq\ell\), \(T\geq4\ell\),
\(2\max\{s_{\rm sep},A_*,A_s\}\ell<T\),
\(\epsilon\leq\epsilon_0\), and
\(8R_c<R/4\). The preceding bound for \(R_c/R\) gives this last
inequality, so \(B_{8R_c}(x)\) lies in \(B_{R/4}(x)\), where the equation
and \(f\leq1/h\) hold.

Write \(r=d(x,\cdot)\).
The selected contact satisfies \(R_c^{\frac{n-p}{p-1}} u(y_c)=\mathfrak K\,u(x)^{-1/(p-1)}\), while
\(r^{\frac{n-p}{p-1}} u<\mathfrak K\,u(x)^{-1/(p-1)}\) for \(0<r<R_c\). Its slope is
\begin{equation*}
 \vartheta=\frac{w(y_c)^{(p-1)/p}}{LR_c}
 =\left(\frac{\kappa_0}{\mathfrak K}\right)^{\frac{p-1}{n-p}}
                   \left(\frac{h}{w(x)}\right)^{1/p}
 \in[\vartheta_-,\vartheta_+].
\end{equation*}
It follows that $w^{(p-1)/p}\geq\vartheta Lr\geq\vartheta_-Lr$
for $0<r<R_c$. At $x$,
\begin{equation*}
 z=\frac{w(x)^{(p-1)/p}}{LR_c}
   =\left(\frac{w(x)}{h}\right)^{\frac{p-1}p}\frac{\ell}{R_c}
   <\frac{2^{\frac{p-1}p}}{s_{\rm sep}}<z_*.
\end{equation*}

Set \(t_{\max}=(3/8)\vartheta_-LR_c\). Choose the cutoff \(\xi\)
equal to one on \(B_{R_c/2}(x)\)
and zero outside \(B_{3R_c/4}(x)\).
Since \(w^{(p-1)/p}\geq\vartheta_-Lr\), cutoffs evaluated at \(w^{(p-1)/p}\)
that vanish above \(t_{\max}\) also vanish on the support of \(\D\xi\).
Thus the level sets used in Proposition~\ref{prop:III-coarea} are
localized as required by \eqref{iii:coarea:allowed-levels}. Our choice of $s_{\rm sep}$
places \(B_{A_*\ell}(x)\) inside each sublevel of the interval
\([\alpha_1LR_c,\alpha_2LR_c]\), and the interval from
Lemma~\ref{iii:core:seed} lies below \(\alpha_1LR_c\). The comparison in that lemma
is carried out in \(B_{A_s\ell}(x)\), and its upper level is below
\(t_{\max}\).
Indeed, \(w(x)^{(p-1)/p}\leq2^{(p-1)/p}L\ell\), so the lower bounds
on \(s_{\rm sep}\) give
\[
\begin{gathered}
 w(x)^{(p-1)/p}+A_*L\ell<\alpha_1LR_c,\qquad
 s_+L\ell<\alpha_1LR_c,\\
 2\bigl(w(x)^{(p-1)/p}+A_*L\ell\bigr)<(\vartheta_-/4)LR_c.
\end{gathered}
\]
Together with \(\alpha_2<3\vartheta_-/8\) and
\(2\max\{s_{\rm sep},A_*,A_s\}\ell<T\), these verify \eqref{iii:coarea:allowed-levels} and \eqref{iii:coarea:source-band-separation}
and the hypotheses of Lemma~\ref{iii:core:seed} and \cref{iii:coarea:volume}.
In particular, \((\vartheta_-/4)LR_c<t_{\max}\).

By Proposition~\ref{prop:III-coarea},
\begin{equation*}
 \mathfrak d\leq
 C_{n,p}s_-^{-\frac p{p-1}}+3C_{\mathfrak K}(\epsilon A_*^{\frac{p(n-p)}{p-1}}+A_*^{-\frac p{p-1}})
                   +C_{n,p,\vartheta_-,A_s}
                                       \epsilon^{1/(n+1)}
 \leq \mathfrak d_0.
\end{equation*}
By the choice of $\epsilon_0$, the integral of $u^{p^*-1}$ over
\(B_{A_*\ell}(x)\) is at least \(M_\infty/2\).
The preceding inequalities allow us to apply \cref{iii:coarea:volume}
at the level \((\vartheta_-/4)LR_c\), with \(k_*=\vartheta_-\).
Its proof gives
\[
 \operatorname{Vol}(B_{R_c}(x))
 \geq \frac{1-2^{-n}}2
       \left(\frac{\vartheta_-}{4}\right)^n
       \frac{\operatorname{Vol}(B_\ell(x))}{\ell^n}R_c^n,
\]
as required by the contact proposition. The radial-comparison assumptions
required by \cref{prop:III-finite-contact} have already been checked above,
with the same center $x$, parameter $h$, and $T=R/16$.

The lower bound for $\mathcal J$ and $f\leq1/h$ give, for almost every
$t\in[\alpha_1LR_c,\alpha_2LR_c]$,
\[
 \mathcal J_\infty(1+d_F-\mathfrak d)\leq \mathcal J(t)
 \leq L^pF(t)\leq \mathcal J_\infty(1+d_F).
\]
Since $\mathfrak d\geq3d_F$ by \eqref{eq:combined-level-error},
this also bounds both $|F(t)/F_\infty-1|$ and
$|\mathcal J(t)/\mathcal J_\infty-1|$ by $\mathfrak d$.
All hypotheses of \cref{prop:III-finite-contact} hold,
with $\mathfrak d\leq \mathfrak d_*/2$ and $z<z_*$. Thus, whenever
$\Pi>\Pi_*$, \cref{prop:III-finite-contact} would imply
$z>z_*$ or $\mathfrak d>\mathfrak d_*$. The displayed bounds satisfy neither
inequality, and therefore
\[
\Pi\leq \Pi_*,
\]
where $\Pi_*$ depends only on $n,p$ after the fixed parameters have
been chosen. This proves
the local sup--inf estimate in \cref{thm:t2}.
\end{proof}

\begin{proof}[Proof of  \cref{thm:t1}]
We first combine the local estimate with a radial lower bound to obtain
global boundedness and an upper bound for $f$. The local estimate and weak
Harnack then provide the integral control needed to prove $E=0$. We use
\eqref{eq:III-stress-bound} from \cref{iii:prelim:current} with cutoffs
on balls of increasing radius. Finally, we
derive the geometry and the solution explicitly from this identity.

Fix \(o\in M\) and set \(r=d(o,\cdot)\) and \(a_0=(n-p)/(p-1)>0\).
Choose \(c_u>0\) with
\[
 c_u<\min\left\{\tfrac12\min_{\partial B_1(o)}u,\,
              2^{-a_0}\min_{\overline{B_1(o)}}u\right\}.
\]
For \(T>2\), the function \(c_u(r^{-a_0}-T^{-a_0})\) is weakly
\(p\)-subharmonic on \(1<r<T\). Indeed, almost everywhere there,
\[
 A_p\bigl(\D[c_u(r^{-a_0}-T^{-a_0})]\bigr)
 =-(c_u a_0)^{p-1}r^{1-n}\D r.
\]
The product rule for the distance measure therefore gives
\[
 \Delta_p[c_u(r^{-a_0}-T^{-a_0})]
 =(c_u a_0)^{p-1}r^{1-n}
   \bigl[(n-1)r^{-1}\,d\mu-\Delta r\bigr]\geq0.
\]
The bracket is the nonnegative measure given by Laplacian comparison,
including the cut-locus contribution. The comparison function is
strictly below \(u\) on \(\partial B_1(o)\) by the choice of \(c_u\),
and it vanishes on \(\partial B_T(o)\), where \(u>0\).
By continuity on the compact closed annulus, the positive part of
the difference between the comparison function and \(u\) has compact
support in \(\{1<r<T\}\) and belongs to \(W^{1,p}_0\) there. Testing
the two weak inequalities by this positive part and using monotonicity
of \(A_p\) gives the comparison throughout the annulus. Letting
\(T\to\infty\) gives \(u\geq c_u r^{-a_0}\) for \(r>1\). Together
with the choice of \(c_u\) on \(\overline B_1(o)\), this yields
\begin{equation}\label{eq:III-fundamental-floor}
 u(y)\ge c_u(1+r(y))^{-a_0}\qquad(y\in M).
\end{equation}

Apply \cref{thm:t2} to balls centered at \(o\), at radius \(R\geq1\).
The lower bound \(\inf_{B_{2R}(o)}u\geq c_u(1+2R)^{-a_0}\)
makes the resulting bound for \(\sup_{B_R(o)}u\) independent of \(R\).
Thus \(u\) is bounded on \(M\) and \(A=\inf_M w>0\).
By \cref{iii:pressure:bounded-global} and the definition of \(f\),
\begin{equation}\label{eq:III-global-cap}
 f\leq1/A,\qquad |\D w|^p\leq\frac{p}{n(p-1)A}\,w .
\end{equation}

The supremum in \cref{thm:t2} is at least \(u(o)>0\), so
\(\inf_{B_{2R}(o)}u\leq C_u R^{-a_0}\) for \(R\geq1\). Since \(u\)
is a positive weak \(p\)-supersolution on \(B_{8R}(o)\),
\cref{lem:III-strict-WH} gives
\[
 \left(\fint_{B_R(o)}u^t\,d\mu\right)^{1/t}
 \leq C_{n,p,t}\inf_{B_{2R}(o)}u
 \qquad(0<t<n/a_0).
\]
Combining the last two bounds with
\(\operatorname{Vol}(B_R(o))\leq\omega_n R^n\) gives
\begin{equation}\label{eq:III-global-moments}
 \int_{B_R(o)}u^t\,d\mu\leq C_{u,t} R^{n-a_0t}
 \qquad(0<t<n/a_0,\ R\geq1).
\end{equation}
By \eqref{eq:III-global-cap} and the definition of \(w\),
\[
 w^{1-n}|\D w|^{2p-2}
 \leq C_{n,p,A} w^{3-n-2/p}
 \leq C_{n,p,A}u^{1+(n-2)/a_0},
\]
where \(-p(3-n-2/p)/(n-p)=1+(n-2)/a_0\).
Choose
\[
 \frac{n-2}{a_0}<t<\min\left\{\frac{n}{a_0},\,1+\frac{n-2}{a_0}\right\}.
\]
Both upper bounds exceed the lower endpoint. Since \(u\) is bounded,
\(u^{1+(n-2)/a_0}\leq C_{u,t}u^t\). Applying
\eqref{eq:III-global-moments} yields
\[
 R^{-2}\int_{B_{2R}(o)}u^{1+(n-2)/a_0}\,d\mu
 \leq C_{u,t} R^{n-2-a_0t}\longrightarrow0.
\]

Choose \(\eta_R=1\) on \(B_R(o)\), supported in \(B_{2R}(o)\),
with \(|\D\eta_R|\le C/R\). The estimate \eqref{eq:III-stress-bound} gives
\[
 \int\eta_R^2w^{1-n}|E|^2\longrightarrow0.
\]
Therefore \(E=0\) almost everywhere on every compact set.
The identity \eqref{iii:prelim:current-identity} holds across the critical set, so this
cutoff argument applies on all of $M$.

Since \(E=0\) almost everywhere, \eqref{iii:prelim:gradient} gives \(\D f=0\) almost everywhere on
\(M\setminus\Omega_{cr}\). By \cref{iii:prelim:regularity}, \(\Omega_{cr}\) has zero
volume and \(f\in W^{1,2}_{\mathrm{loc}}\cap C^0\). Hence
\(\D f=0\) weakly on \(M\), and connectedness implies that
\(f=n\lambda\) for a constant \(\lambda>0\). It follows from the
definition of \(E\) that, initially almost everywhere,
\begin{equation}\label{eq:III-homothety}
 \nabla W=\lambda\Id,\qquad
 W=|\D w|^{p-2}\D w,\qquad \lambda>0.
\end{equation}
In smooth coordinates this is the linear first-order system
\(\partial_iW^j=\lambda\delta_i^j-\Gamma^j_{ik}W^k\). Since
\(W\in W^{1,2}_{\mathrm{loc}}\) and the coefficients are smooth,
the right-hand side belongs locally to \(W^{1,2}\); thus
\(W\in W^{2,2}_{\mathrm{loc}}(TM)\). Repeating the same argument with
$W^{k,2}_{\mathrm{loc}}$ in place of $W^{1,2}_{\mathrm{loc}}$ gives
$W\in W^{k,2}_{\mathrm{loc}}$ for every $k$. Sobolev embedding then
shows that \(W\) is smooth and that \eqref{eq:III-homothety} holds
pointwise. We may therefore integrate it along geodesics.

Equation \eqref{eq:III-homothety} gives $\D|W|^2=2\lambda W$.
Along a minimizing unit-speed geodesic from a fixed point $x$,
\[
 |W(\gamma(t))|^2=|W(x)|^2
     +2\lambda t\langle W(x),\dot\gamma(0)\rangle+\lambda^2t^2.
\]
The right side is at least \((\lambda t-|W(x)|)^2\). Thus \(|W|^2\)
is proper by completeness and Hopf--Rinow, which also give a
minimum point $x_0$. At a minimum,
\[
\nabla|W|^2=2\lambda W=0,
\]
so \(W(x_0)=0\).

For every unit-speed geodesic \(\gamma\) from \(x_0\),
\eqref{eq:III-homothety} gives
\(W(\gamma(t))=\lambda t\dot\gamma(t)\). Commuting covariant derivatives
in \eqref{eq:III-homothety} yields \(R(X,Y)W=0\), hence the
radial curvature operator vanishes for \(t>0\). A radial Jacobi
field with \(J(0)=0\) and
\((\nabla_{\dot\gamma}J)(0)=v\perp\dot\gamma(0)\) is therefore \(t\)
times the parallel transport of \(v\) along \(\gamma\). For
\(v_1,v_2\perp\dot\gamma(0)\), the Jacobi fields satisfy
\(\langle J_{v_1}(t),J_{v_2}(t)\rangle
=t^2\langle v_1,v_2\rangle\), and they are orthogonal to
\(\dot\gamma(t)\). Thus \(\exp_{x_0}\) has no singular point and pulls
back the metric in polar coordinates on \(T_{x_0}M\) to
\(ds^2+s^2g_{\mathbb S^{n-1}}\), with \(s\) the radial coordinate.
Hopf--Rinow gives surjectivity. If two unit-speed geodesic segments
from \(x_0\) end at the same point \(y\), the formula for \(W(y)\)
gives equal lengths and equal terminal velocities. Uniqueness for
the geodesic equation, run backwards, makes them identical.
Consequently \(\exp_{x_0}\) is a global Euclidean isometry. This is
also a case of Tashiro's classification \cite{MR174022}.

In these Euclidean coordinates the radial coordinate is \(s=d(x_0,\cdot)\).
Since \(W(x_0)=0\) and \(f=n\lambda\), the formula for \(f\) gives
\(w(x_0)=1/(n\lambda)\). For \(s>0\), the geodesic formula for \(W\)
gives \(|\D w|^{p-2}\D w=\lambda s\D s\). Integrating along the rays
and using continuity at \(x_0\) gives
\[
 w=\frac{1}{n\lambda}+\frac{p-1}{p}\lambda^{1/(p-1)} s^{\frac p{p-1}}.
\]
Consequently
\[
 u=(a+bs^{\frac p{p-1}})^{-\frac{n-p}p},\qquad
 a=\frac{\left(\frac{n-p}p\right)^{-(p-1)/p}}{n\lambda},\qquad
 b=\frac{p-1}{p}\left(\frac{n-p}p\right)^{-(p-1)/p}\lambda^{1/(p-1)}.
\]
The coefficients satisfy
\[
 n\left(\frac{n-p}{p-1}\right)^{p-1}ab^{p-1}=1.
\]
Thus $u$ has the Aubin--Talenti form displayed in the introduction.
Conversely, differentiating this radial formula for any admissible
pair \(a,b\) gives, for \(s>0\),
\[
 A_p(\D u)=-\left(\frac{n-p}{p-1}b\right)^{p-1}
           s\left(a+bs^{\frac p{p-1}}\right)^{-\frac{n(p-1)}p}\D s.
\]
Taking the divergence gives \(-\Delta_pu=u^{p^*-1}\) away from the center.
The vector field \(A_p(\nabla u)\) is \(O(s)\) at the center, so the
integral of its normal component over the shrinking sphere tends to zero
and the weak equation holds there as well.
This proves the converse and completes the classification.
\end{proof}

\appendix
\section{Local regularity of weak solutions}
\label{app:local-regularity}

\begin{proof}[Proof of \cref{iii:prelim:solution-regularity}]
For regularity at the critical Sobolev exponent, see
\cite[Corollary~1.1]{GueddaVeron1989} for bounded Euclidean domains
and \cite[Propositions~2.3--2.5]{BenaliliMaliki2004} for compact manifolds.
For a local solution we first use absorption on a coordinate ball.

Fix a relatively compact coordinate chart. Sobolev embedding gives
\(u\in L^{p^*}_{\mathrm{loc}}\), so \(u^{p^*-p}\in L^{n/p}_{\mathrm{loc}}\)
and \(u^{p^*-1}\in L^{(p^*)'}_{\mathrm{loc}}\). In particular the weak
equation extends by density to compactly supported \(W^{1,p}\) tests.
Set \(m=p^*/p\) and fix \(L>0\). The maps
\(s\mapsto s\min(s,L)^{m-1}\) and \(s\mapsto s\min(s,L)^{p(m-1)}\)
are Lipschitz on \([0,\infty)\). By the Sobolev chain rule,
\(z_L=u\min(u,L)^{m-1}\) belongs to \(W^{1,p}_{\mathrm{loc}}\), and
\(\eta^p u\min(u,L)^{p(m-1)}\) is an admissible test for a smooth cutoff
\(0\leq\eta\leq1\) supported in a coordinate ball \(B\).
Differentiate on either side of \(u=L\), using that \(\nabla u=0\)
almost everywhere on \(\{u=L\}\). Young's inequality on the cutoff
term followed by Sobolev gives
\[
 \|\eta z_L\|_{p^*}^p
 \le C\int_B |\nabla\eta|^p z_L^p\,d\mu
 +C\|u^{p^*-p}\|_{L^{n/p}(B)}\|\eta z_L\|_{p^*}^p .
\]
Here we used H\"older on the term with \(u^{p^*-p}\). The constant is
independent of \(L\) and of the radius of \(B\) within the fixed chart,
by comparison with the Euclidean Sobolev inequality for compactly
supported functions. Shrink \(B\) about the given point so that the
last term is absorbed, using absolute continuity of the
\(L^{n/p}\) integral. Since \(z_L^p\le u^{p^*}\), we can let \(L\to\infty\)
with \(\eta=1\) on a smaller ball. There \(u\in L^{mp^*}\) and
\(u^{p^*-p}\in L^{mn/p}\), with \(mn/p>n/p\).

In coordinates the principal vector field is
\[
 \sqrt{\det g}\,(\xi^{\mathsf T}g^{-1}\xi)^{(p-2)/2}g^{-1}\xi .
\]
The metric on the chart gives \(p\)-growth and coercivity. Its
Euclidean divergence equals \(-d(x)|u|^{p-2}u\), where
\(d=\sqrt{\det g}\,u^{p^*-p}\in L^{mn/p}\). These are the conditions
of \cite[Theorem~1]{Serrin1964Local}, with the other lower-order
coefficients zero and \(n/(p-\varepsilon)<mn/p\) for some
\(0<\varepsilon<\min\{1,p\}\). Thus \(u\) is locally bounded.
The coordinate right-hand side \(\sqrt{\det g}\,u^{p^*-1}\) is then
locally bounded. For \(\xi\ne0\), the \(\xi\)-derivative of the
principal field is comparable to \(|\xi|^{p-2}\Id\) as a quadratic form,
and its spatial derivatives are bounded by \(C|\xi|^{p-1}\).
Hence \cite[Theorem~1]{MR0727034} gives \(C^{1,\alpha}_{\mathrm{loc}}\).
The local Harnack inequality \cite[Theorem~5]{Serrin1964Local} for the
same equation has zero additive term, so the continuous representative
is strictly positive since \(u>0\) almost everywhere. On the
noncritical set, local uniform ellipticity and the smoothness of the
metric and of the positive power nonlinearity give smoothness by
successive applications of interior elliptic regularity.
\end{proof}

\section{Local estimates on balls}
\label{app:ball-inequalities}

\subsection{Integral estimates for the critical equation}

\begin{lemma}
\label{iii:prelim:moments}\label{lem:III-original-moments}
Let \((M^n,g)\) be complete with \(\Ric\geq0\), let \(1<p<n\),
and fix \(x\in M\) and \(r>0\). Suppose that
\(u\in W^{1,p}_{\mathrm{loc}}(B_{2r}(x))\) is a positive weak solution
of \eqref{critical-equation} on \(B_{2r}(x)\). Write \(B_s=B_s(x)\).
Then, for every \(0\leq\sigma<p^*-1\),
\begin{equation}\label{iii:prelim:strict-moment}
 \int_{B_r}u^\sigma d\mu
 \leq C_{n,p,\sigma}r^{-\frac{n-p}p\sigma}\operatorname{Vol}(B_{2r}),
\end{equation}
and
\begin{equation}\label{eq:III-sharp-flux}
 \int_{B_r}|\D u|^{p-1} d\mu
 \leq C_{n,p}r^{-\frac{n(p-1)}p}\operatorname{Vol}(B_{2r}).
\end{equation}
The same estimate for \(u^\sigma\) holds at \(\sigma=p^*-1\) if \(u\)
is defined and is a positive weak solution on \(B_{4r}\). No absolute
lower bound on these ball volumes is needed.
\end{lemma}

\begin{proof}
Put
\[
 \kappa=\frac{n-p}p=\frac{p}{p^*-p}.
\]
Fix \(0<t<\min\{p-1,p/(n-p)\}\), and let
\[
 \sigma_t=p^*-1-t.
\]
Then \(p-1-t>0\) and
\(\sigma_t-(t+1)(p-1)=p^*-p-pt>0\). Choose a cutoff
\(0\leq\eta\leq1\) which is one on \(B_r\), has compact support in
\(B_{2r}\), and satisfies \(|\D\eta|\leq C/r\); take
\(\gamma\geq\kappa\sigma_t\).
Write \(J=\int\eta^\gamma u^{\sigma_t}\,d\mu\).
Testing the equation with \(\eta^\gamma u^{-t}\) and applying Young's
inequality to the cutoff term gives
\[
 J+\int\eta^\gamma u^{-t-1}|\D u|^p\,d\mu
 \leq C\int\eta^{\gamma-p}u^{p-1-t}|\D\eta|^p\,d\mu.
\]
The constant depends on \(n,p,t,\gamma\). H\"older's inequality,
followed by absorption, yields
\[
\begin{split}
 J+\int\eta^\gamma u^{-t-1}|\D u|^p\,d\mu
 &\leq C J^{(p-1-t)/\sigma_t}
 \left(\int\eta^{\gamma-\kappa\sigma_t}
                  |\D\eta|^{\kappa\sigma_t} d\mu\right)^{(p^*-p)/\sigma_t}\\
 &\leq C\int\eta^{\gamma-\kappa\sigma_t}
                  |\D\eta|^{\kappa\sigma_t} d\mu
 \leq Cr^{-\kappa\sigma_t}\operatorname{Vol}(B_{2r}).
\end{split}
\]
All integrals are finite: the support of \(\eta\) is compact and the
positive continuous representative of \(u\) is bounded above and
away from zero there. The negative-power test is admissible by the
Sobolev chain and product rules.

For any fixed \(0<\sigma<p^*-1\), choose \(t\) above also satisfying
\(\sigma<\sigma_t\). H\"older's inequality and \(\eta=1\) on \(B_r\)
give
\[
 \int_{B_r}u^\sigma d\mu
 \leq J^{\sigma/\sigma_t}\operatorname{Vol}(B_{2r})^{1-\sigma/\sigma_t}
 \leq Cr^{-\kappa\sigma}\operatorname{Vol}(B_{2r}).
\]
For \(\sigma=0\), use \(B_r\subset B_{2r}\). Fix \(t\) as above. Since
\((t+1)(p-1)<\sigma_t<p^*-1\), the estimate just proved applies with
\(\sigma=(t+1)(p-1)\). H\"older's inequality then yields
\[
\begin{split}
 \int_{B_r}|\D u|^{p-1} d\mu
 &\leq\left(\int_{B_r}u^{-t-1}|\D u|^p\,d\mu\right)^{(p-1)/p}
       \left(\int_{B_r}u^{(t+1)(p-1)}\,d\mu\right)^{1/p}\\
 &\leq Cr^{-\kappa(p-1)(\sigma_t+t+1)/p}
                         \operatorname{Vol}(B_{2r})
  =Cr^{-n(p-1)/p}\operatorname{Vol}(B_{2r}),
\end{split}
\]
The last estimate uses \(\eta=1\) on \(B_r\) to bound the first factor
and \(\sigma_t+t+1=p^*\), \(\kappa p^*=n\) for the exponent. This proves
\eqref{eq:III-sharp-flux}.

For the endpoint, assume that the equation holds on \(B_{4r}\).
Test it with a nonnegative cutoff equal to one on \(B_r\), supported
in \(B_{2r}\), and with gradient bounded by \(C/r\). Applying
\eqref{eq:III-sharp-flux} at radius \(2r\) gives
\[
 \int_{B_r}u^{p^*-1} d\mu
 \leq\frac Cr\int_{B_{2r}}|\D u|^{p-1} d\mu
 \leq Cr^{-1-n(p-1)/p}\operatorname{Vol}(B_{4r}).
\]
Here \(1+n(p-1)/p=\kappa(p^*-1)\). Bishop--Gromov comparison bounds
\(\operatorname{Vol}(B_{4r})\) by \(2^n\operatorname{Vol}(B_{2r})\),
which proves the endpoint estimate.
\end{proof}

\subsection{Sobolev and Harnack inequalities}

We prove the estimates using relative volume comparison. The test
functions have compact support in the solution domain. To test with a
power of a Sobolev function below, first use bounded truncations and
the Sobolev chain rule, then approximate by compactly supported
smooth functions. The energy estimates allow the truncations to be
removed.

\begin{proof}[Proof of \cref{iii:prelim:ball-tools}]
In this proof, balls with no center indicated are centered at \(x\).
For \(y\in B_r\) and \(0<s\leq r\), relative comparison gives
\[
 \frac{\operatorname{Vol}(B_s(y))}{\operatorname{Vol}(B_r)}
 \geq2^{-n}(s/r)^n\geq2^{-n}(s/r)^{N_0}.
\]
Saloff-Coste's Sobolev inequality on balls in manifolds with
nonnegative Ricci curvature \cite{MR1180389}, also used in
\cite[Section 4]{sunwang2025}, gives the quadratic estimate. In dimension two the local
\((1,1)\) Poincar\'e inequality gives a normalized Sobolev inequality
for every fixed finite exponent, with a constant depending only on that
exponent and the dimension; we choose \(2\chi=6\).

To obtain the exponent \(n/(n-1)\), let \(G\) be a smooth or Lipschitz
function compactly supported in \(B_r\), extended by zero to \(M\).
Apply the endpoint estimate (22) in
\cite[Theorem~5.1 and Section~10.1]{MR1683160} to the pair
\((G,|\nabla G|)\), with Poincar\'e exponent \(1\) and volume exponent
\(n\). Bishop--Gromov gives the doubling and relative lower-volume
conditions, the local \((1,1)\) Poincar\'e inequality gives the
required Poincar\'e condition, and gradient locality gives the truncation
property needed for the \(L^{n/(n-1)}\) estimate. The hypotheses
hold on a fixed dilate of \(B_r\), with constants depending only on \(n\).
Thus, for a fixed dilation
\(c=c_n\geq1\), the theorem gives
\[
 \left(\fint_{B_r}|G-G_{B_r}|^{n/(n-1)}\,d\mu\right)^{(n-1)/n}
 \leq C_n r\fint_{B_{cr}}|\nabla G|\,d\mu.
\]
The gradient of \(G\) vanishes almost everywhere outside \(B_r\), and
\(|G_{B_r}|\leq\fint_{B_r}|G|\,d\mu\). The preceding inequality therefore
gives the Riemannian \(W^{1,1}\) Sobolev inequality
\[
 \left(\fint_{B_r}|G|^{n/(n-1)} d\mu\right)^{(n-1)/n}
 \leq C_n\left[r\fint_{B_r}|\D G| d\mu+\fint_{B_r}|G| d\mu\right]
\]
for compactly supported smooth or Lipschitz \(G\). For
\(F\in C_0^\infty(B_r)\), apply this
to \(G=|F|^\gamma\), \(\gamma=p(n-1)/(n-p)\). H\"older gives, in the
normalized norms on the same ball,
\[
 \|F\|_{p^*}^{\gamma}
 \leq C_{n,p}\bigl[
 r\|\D F\|_p\|F\|_{p^*}^{\gamma-1}+\|F\|_\gamma^\gamma\bigr],
\]
since \((\gamma-1)p/(p-1)=p^*\). Interpolation between \(p\) and
\(p^*\), and Young's inequality, absorb the two higher-norm terms
and prove \eqref{iii:prelim:p-sobolev}. Truncation and density extend
it to \(W^{1,p}_0\). The constants depend only on the relative ball-volume ratios.
\end{proof}

We record a covering argument used in both weak Harnack proofs. Let
$B_R(x)$ be a ball, let $0<\rho\leq R/100$, and suppose that a
locally integrable function $h$ has mean oscillation at most $C_{\rm osc}$
on every ball of radius at most $8\rho$ centered in $B_{R+8\rho}(x)$.
Then, for some $\sigma>0$ and $C<\infty$ depending only on $n$,
$C_{\rm osc}$ and $R/\rho$,
\begin{equation}\label{app:log-cover-product}
 \left(\fint_{B_R(x)}e^{\sigma h}\,d\mu\right)
 \left(\fint_{B_R(x)}e^{-\sigma h}\,d\mu\right)\leq C.
\end{equation}
Indeed, the doubling covering lemma and the mean-oscillation bound give
the usual John--Nirenberg estimate on each ball of radius $4\rho$.
For completeness, in the stopping-time argument one selects maximal
subballs above a fixed threshold $C_n C_{\rm osc}$; their total measure
is at most half the parent measure and each selected mean differs from
its parent mean by at most $C'_n C_{\rm osc}$. Iterating and using
Lebesgue differentiation gives an exponential tail for the oscillation,
which yields, for sufficiently small $\sigma>0$,
\[
 \fint_Q\exp\bigl(\pm\sigma(h-h_Q)\bigr)\,d\mu\leq C_n
 \quad\text{for every }Q=B_{4\rho}(y),\quad y\in B_R(x).
\]
Choose a maximal $\rho$-separated set $\{y_i\}$ in $B_R(x)$, and set
\(Q_i=B_{4\rho}(y_i)\). The balls \(B_{2\rho}(y_i)\) cover \(B_R(x)\). The balls $B_{\rho/2}(y_i)$ are disjoint, and relative volume
comparison gives $N\leq C_n(R/\rho)^n$ for their number. Join two
indices if \(B_{2\rho}(y_i)\cap B_{2\rho}(y_j)\cap B_R(x)\ne\varnothing\). The resulting finite
graph is connected because $B_R(x)$ is connected. For adjacent indices,
\(Q_i\cup Q_j\subset B_{8\rho}(y_i)\). By doubling and
\(d(y_i,y_j)<4\rho\), the volume of this larger ball is at most
\(C_n\) times the volume of either \(Q_i\) or \(Q_j\). Subtracting
the mean on \(B_{8\rho}(y_i)\) from each \(h_{Q_i}\) and \(h_{Q_j}\)
therefore gives
\[
 |h_{Q_i}-h_{Q_j}|
 \leq C_n\fint_{B_{8\rho}(y_i)} |h-h_{B_{8\rho}(y_i)}|\,d\mu
 \leq C_n C_{\rm osc}.
\]
Connectivity and the bound for $N$ control $|h_{Q_i}-h_{Q_1}|$ in
terms of $n,C_{\rm osc}$ and $R/\rho$. Summing the two exponential
estimates over the cover, and using $Q_i\subset B_{R+4\rho}(x)$ and
volume doubling, yields
\[
 \fint_{B_R(x)}\exp\bigl(\pm\sigma(h-h_{Q_1})\bigr)\,d\mu\leq C.
\]
Multiplication proves \eqref{app:log-cover-product}. The covering
argument uses only local mean oscillation and volume comparison.

\begin{lemma}\label{lem:III-elliptic}
Let \((M^n,g)\) be complete with \(n\geq2\) and \(\Ric\geq0\).
Fix \(x\in M\) and \(r>0\). Let $\mathsf K$ be a measurable symmetric
matrix field on $B_{4r}(x)$,
with $\lambda\Id\leq\mathsf K\leq\Lambda\Id$, where
$0<\lambda\leq\Lambda<\infty$. Let
\(z\in W^{1,2}_{\mathrm{loc}}(B_{4r}(x))\) be nonnegative almost
everywhere and satisfy \(\Div(\mathsf K\D z)\geq0\) in distributions on
\(B_{4r}(x)\). Then
\begin{equation}\label{eq:III-Moser}
 \operatorname*{ess\,sup}_{B_r(x)}z\leq C_{n,\lambda,\Lambda}
                 \left(\fint_{B_{2r}(x)}z^2\, d\mu\right)^{1/2}.
\end{equation}
If \(v\in W^{1,2}_{\mathrm{loc}}(B_{4r}(x))\) is nonnegative almost
everywhere and satisfies \(\Div(\mathsf K\D v)\leq0\) in distributions on
\(B_{4r}(x)\), there are $0<\sigma\leq1$ and
$C<\infty$, depending only on $n,\lambda,\Lambda$, such that
\begin{equation}\label{eq:III-homogeneous-WH}
 \left(\fint_{B_{2r}(x)}v^\sigma\, d\mu\right)^{1/\sigma}
 \leq C\operatorname*{ess\,inf}_{B_r(x)}v.
\end{equation}
More generally, fix $t>N_0$ and let $v\geq0$ almost everywhere belong to
$W^{1,2}_{\loc}(B_{4r}(x))$. Suppose that
$g\in L^{t/2}(B_{4r}(x))$, $|\mathcal F|\in L^t(B_{4r}(x))$, and
$\Div(\mathsf K\D v)\leq g+\Div\mathcal F$ weakly on $B_{4r}(x)$.
Put
\[
 k=r^2\left(\fint_{B_{4r}(x)}|g|^{t/2}\, d\mu\right)^{2/t}
     +r\left(\fint_{B_{4r}(x)}|\mathcal F|^t\, d\mu\right)^{1/t}.
\]
Then, possibly decreasing $\sigma$ depending on $t$,
\begin{equation}\label{eq:III-inhomogeneous-WH}
 \left(\fint_{B_{2r}(x)}v^\sigma\, d\mu\right)^{1/\sigma}
 \leq C_{n,\lambda,\Lambda,t}
             \left(\operatorname*{ess\,inf}_{B_r(x)}v+k\right).
\end{equation}
Ordinary suprema and infima apply to continuous representatives.
\end{lemma}

\begin{proof}
We use Moser iteration and a logarithmic test on a ball with volume doubling
and the normalized Sobolev and Poincar\'e inequalities in
\cref{iii:prelim:ball-tools}. The constants in these inequalities depend
only on \(n\). Let
\(d_{\rm PI}\geq1\) be a fixed dilation for the local Poincar\'e inequalities.
The quantity
\(k\) is the sum of the scaled norms of \(g\) and \(\mathcal F\).
For a subsolution, test with bounded power truncations of
\(\eta^2z^{m-1}\), \(m\geq2\). The cutoffs are compactly supported
in the larger ball. The Sobolev chain rule makes these truncations
admissible, and the energy bound permits their removal. We obtain
\[
 \int|\D(\eta z^{m/2})|^2\, d\mu
 \leq C_{\lambda,\Lambda}m^2
                           \int z^m|\D\eta|^2\, d\mu.
\]
Apply \eqref{iii:prelim:sobolev} on nested balls, with
\(m_i=2\chi^i\). The iteration factors are
\([Cm_i^24^i]^{1/m_i}\), whose product is finite, and doubling
controls the normalized volume ratios. This proves
\eqref{eq:III-Moser}.

For the inhomogeneous supersolution, put
\(\bar v=v+k+\varepsilon\) with \(\varepsilon>0\). Testing with
\(\eta^2\bar v^{-b}\), \(b>0\), and applying ellipticity and
Young's inequality gives, for \(b\ne1\),
\begin{equation}\label{eq:III-negative-energy}
 \int\eta^2|\D(\bar v^{(1-b)/2})|^2\, d\mu
 \leq C_b\int \bar v^{1-b}|\D\eta|^2\, d\mu
          +C_b\int a_0\eta^2\bar v^{1-b}\, d\mu,
 \qquad
 a_0=\frac{|g|}{\bar v}+\frac{|\mathcal F|^2}{\bar v^2}.
\end{equation}
Here \(\bar v\geq\varepsilon\), so the negative-power test and its
derivative are bounded functions of \(v\) on compact sets; the Sobolev
chain rule applies. The terms with \(g\) and \(\mathcal F\) are finite
by their stated integrability and the local Sobolev inequality. For \(b>1\) bounded away from one, \(C_b\) grows at most polynomially
in \(b\), with coefficients depending on the lower bound for \(b-1\).
The definition of \(k\) gives
\(r^2\|a_0\|_{L^{t/2}(B_{4r}(x),\mathrm{avg})}\leq2\).
Let \(\varphi\) be compactly supported in a ball \(B=B_\rho(y)\)
whose required dilations lie in \(B_{4r}(x)\), with \(\rho\) a fixed
fraction of \(r\). Relative volume comparison gives
\(\rho^2\|a_0\|_{t/2,\mathrm{avg},B}\leq C\).
H\"older interpolation with \(N_0/t<1\), followed by
\eqref{iii:prelim:sobolev}, yields
\[
 \rho^2\fint_B a_0\varphi^2\, d\mu
 \leq C\|\varphi\|_{2,\mathrm{avg},B}^{2(1-N_0/t)}
           \bigl(\rho^2\|\D\varphi\|_{2,\mathrm{avg},B}^2
                         +\|\varphi\|_{2,\mathrm{avg},B}^2\bigr)^{N_0/t}.
\]
Young's inequality bounds the right side by
\(\delta\rho^2\|\D\varphi\|_{2,\mathrm{avg},B}^2+
C_\delta\|\varphi\|_{2,\mathrm{avg},B}^2\). Choose \(\delta\)
inversely proportional to \(C_b\) and absorb the first term in
\eqref{eq:III-negative-energy}. The remaining constants grow as
a fixed power of \(b\) for \(b>1\) bounded away from one.
Negative-power iteration on nested balls
whose required dilations stay in \(B_{4r}(x)\) gives
\begin{equation}\label{eq:III-negative-Moser}
 \operatorname*{ess\,sup}_{B_{\rho/2}(y)}\bar v^{-1}
 \leq C\left(\fint_{B_\rho(y)}\bar v^{-\sigma}\, d\mu\right)^{1/\sigma}
\end{equation}
for each fixed sufficiently small positive initial exponent $\sigma$.

The test at $b=1$ gives
\[
 \int\eta^2|\D\log\bar v|^2\, d\mu
 \leq C\int|\D\eta|^2\, d\mu+C\int a_0\eta^2\, d\mu.
\]
For each subball of radius \(\rho\leq r\) whose required dilation stays
in \(B_{4r}(x)\), relative volume comparison bounds
\(\fint_{B_\rho(y)}a_0\,d\mu\) by
\(C\rho^{-2}(\rho/r)^{2-2n/t}\leq C\rho^{-2}\).
Poincar\'e and Cauchy's inequality therefore give a uniform local
mean-oscillation bound for \(\log\bar v\), depending on
\(n,\lambda,\Lambda,t\). We combine the negative-power estimate with
\eqref{app:log-cover-product} with the choices of radii below.
Negative-power iteration uses only the zero-trace Sobolev inequality
on its cutoff balls. Applied on concentric balls decreasing from
\(2r\) to \(r\), it gives
\[
 \operatorname*{ess\,sup}_{B_r(x)}\bar v^{-1}
 \leq C\left(\fint_{B_{2r}(x)}\bar v^{-\sigma}\,d\mu\right)^{1/\sigma}.
\]
The interpolation used for \eqref{eq:III-negative-Moser} is uniform because all these radii are
comparable to \(r\), and doubling compares their volumes with
\(\operatorname{Vol}(B_{4r}(x))\).

For the product estimate on \(B_{2r}(x)\), set
\(\rho=r/[100(d_{\rm PI}+1)]\). If \(y\in B_{2r+8\rho}(x)\) and
\(s\leq8\rho\), the dilations and cutoffs used for the preceding
mean-oscillation estimate lie in \(B_{4r}(x)\): indeed their distance
from \(x\) is at most \(2r+8\rho+16d_{\rm PI}\rho<4r\).
Thus \eqref{app:log-cover-product} applies with \(R=2r\) and
\(h=\log\bar v\). It gives
\[
 \left(\fint_{B_{2r}(x)}\bar v^\sigma\,d\mu\right)
 \left(\fint_{B_{2r}(x)}\bar v^{-\sigma}\,d\mu\right)\leq C,
\]
where the ratio \(2r/\rho\) and the mean-oscillation bound are
controlled by \(n,\lambda,\Lambda,t\). Take $\sigma>0$ small enough for
both this product bound and the centered negative-power estimate; by
H\"older's inequality the product bound also holds at a smaller exponent.
Combining these estimates
gives
\[
 \left(\fint_{B_{2r}(x)}\bar v^\sigma\,d\mu\right)^{1/\sigma}
 \leq C\operatorname*{ess\,inf}_{B_r(x)}\bar v.
\]
Decrease \(\sigma\) to at most one and let \(\varepsilon\downarrow0\).
This proves \eqref{eq:III-inhomogeneous-WH}. The covering argument above uses only the mean-oscillation estimates
for \(\log\bar v\) and volume comparison.
Taking \(g=\mathcal F=0\) gives \eqref{eq:III-homogeneous-WH}.
\end{proof}

\begin{lemma}\label{lem:III-strict-WH}
Let \((M^n,g)\) be complete with \(\Ric\geq0\), let \(1<p<n\), and
fix \(o\in M\) and \(R>0\). Suppose that
\(z\in W^{1,p}_{\mathrm{loc}}(B_{8R}(o))\) is positive almost everywhere
and satisfies \(-\Delta_p z\geq0\) weakly on \(B_{8R}(o)\):
\[
 \int_{B_{8R}(o)}|\nabla z|^{p-2}\langle\nabla z,\nabla\varphi\rangle\,d\mu
 \geq0\qquad(0\leq\varphi\in C_0^\infty(B_{8R}(o))).
\]
Then, for every
$0<t<n(p-1)/(n-p)$,
\begin{equation}\label{eq:III-strict-WH}
 \left(\fint_{B_R(o)}z^t\,d\mu\right)^{1/t}
 \le C_{n,p,t}\operatorname*{ess\,inf}_{B_{2R}(o)}z .
\end{equation}
The ordinary infimum is used when $z$ is continuous.
\end{lemma}

\begin{proof}
We first prove the estimate for a small positive exponent, using
a logarithmic test and iteration with negative powers as in Trudinger
\cite[Theorem~1.2]{MR226198}, with constants depending only on \(n,p\).
Fix \(\varepsilon>0\) and put \(v=z+\varepsilon\). The shift preserves
the supersolution inequality. The power \(1-p\) defines a bounded
Lipschitz function on \([\varepsilon,\infty)\), so \(\eta^p v^{1-p}\) is
admissible by compactly supported Sobolev approximation. This test gives
\[
 \int\eta^p|\nabla\log v|^p\,d\mu
 \leq C_p\int|\nabla\eta|^p\,d\mu.
\]
Let \(d_{\rm PI}\geq1\) be a fixed dilation for the local
\((1,1)\) Poincar\'e inequality and put
\(\rho=R/[100(d_{\rm PI}+1)]\). For balls centered in
\(B_{4R+8\rho}(o)\) of radius at most \(8\rho\), the dilated balls and cutoffs used in the
preceding estimate are contained in \(B_{8R}(o)\). Relative volume
comparison and Poincar\'e give a uniform mean-oscillation bound for
\(\log v\) on these balls, independent of \(\varepsilon\).

Apply \eqref{app:log-cover-product} to \(h=\log v\) on
\(B_{4R}(o)\), using the radius \(\rho\) above. The required local
mean-oscillation estimates and their dilations lie in \(B_{8R}(o)\)
as just checked, and \(4R/\rho\) depends only on \(n\). Thus, for
some \(q_0=q_0(n,p)>0\),
\[
 \left(\fint_{B_{4R}(o)}v^{q_0}\,d\mu\right)
 \left(\fint_{B_{4R}(o)}v^{-q_0}\,d\mu\right)\leq C_{n,p}.
\]

For any \(q>0\), testing by \(\eta^p v^{-(q+p-1)}\) and applying
Young's inequality yields
\[
 \int\eta^p v^{-q-p}|\nabla v|^p\,d\mu
 \leq\left(\frac{p}{q+p-1}\right)^p
 \int v^{-q}|\nabla\eta|^p\,d\mu.
\]
Indeed, the coefficient of the integral on the left in the differentiated negative
power is \(q+p-1\), and H\"older controls the cutoff term. The test
is admissible since \(v\geq\varepsilon\), after the standard compact
Sobolev approximation. In the product derivative of
\(\eta v^{-q/p}\), the factor \(q/p\) is controlled by this estimate:
\(q/(q+p-1)\leq1\). Consequently the constant in
\[
 \int\left|\nabla\!\left(\eta v^{-q/p}\right)\right|^p\,d\mu
 \leq C_p\int v^{-q}|\nabla\eta|^p\,d\mu
\]
is independent of \(q\) and \(\varepsilon\).
Apply the normalized \(p\)-Sobolev inequality from
\cref{iii:prelim:ball-tools} on concentric balls decreasing from
\(B_{4R}(o)\) to \(B_{2R}(o)\), with exponents
\(q_0(n/(n-p))^j\). Relative doubling controls the normalized
volume ratios; the zero-order Sobolev term is estimated together with
the cutoff term on each larger ball. The resulting iteration gives
\[
 \operatorname*{ess\,sup}_{B_{2R}(o)}v^{-1}
 \leq C_{n,p}\left(\fint_{B_{4R}(o)}v^{-q_0}\,d\mu\right)^{1/q_0}.
\]
Combining the last two estimates gives, uniformly in \(\varepsilon\),
\[
 \left(\fint_{B_{4R}(o)}v^{q_0}\,d\mu\right)^{1/q_0}
 \leq C_0\operatorname*{ess\,inf}_{B_{2R}(o)}v.
\]
All cutoffs for this centered estimate lie in \(B_{8R}(o)\).
By H\"older's inequality we may decrease \(q_0\) so that
\(0<q_0<p-1\). We now increase the exponent by iteration.

To improve the exponent, take \(0<s<p-1\) and use the nonnegative
test \(\eta^p v^{s-p+1}\). Its exponent is negative and \(v\geq\varepsilon\),
so the same Sobolev approximation applies.
Young's inequality gives
\[
 \int\eta^p v^{s-p}|\D v|^p\,d\mu
 \le C_{p,s}\int v^s|\D\eta|^p\,d\mu .
\]
Apply normalized \(p\)-Sobolev to bounded truncations of
\(\eta v^{s/p}\) and remove the truncations using the energy
estimate. This raises \(s\) to \(ns/(n-p)\) on a smaller concentric
ball. To see that the whole strict range is reached, fix \(t<(p^*/p)(p-1)\).
Choose an integer \(m\geq1\) so large that \(t(p/p^*)^m\leq q_0\).
Use H\"older's inequality to start at \(t(p/p^*)^m\), then use the
input exponents \(t(p/p^*)^j\), \(j=m,m-1,\ldots,1\). They are all
at most \(tp/p^*<p-1\), and the last output exponent is \(t\). The finitely
many constants depend only on \(n,p,t\). Take the
intermediate radii decreasing from \(4R\) to \(R\), with all
cutoff supports inside \(B_{8R}(o)\). Hence
\[
 \left(\fint_{B_R(o)}v^t\,d\mu\right)^{1/t}
       \le C_{n,p,t}\operatorname*{ess\,inf}_{B_{2R}(o)}v.
\]
Since \(\operatorname*{ess\,inf}_{B_{2R}(o)}v=
\operatorname*{ess\,inf}_{B_{2R}(o)}z+\varepsilon\), Fatou's lemma
as \(\varepsilon\downarrow0\) gives \eqref{eq:III-strict-WH}.
\end{proof}

\noindent\textbf{AI disclosure.} The authors used AI tools to help organize their original proofs and improve
the English exposition.

\bibliographystyle{plain}
\bibliography{GEref}
\end{document}